\documentclass[11pt,a4paper]{amsart}

\usepackage[T1]{fontenc}
\usepackage[utf8]{inputenc}
\usepackage{lmodern}
\usepackage[a4paper,margin=2.8cm]{geometry}
\usepackage{microtype}
\usepackage{booktabs}
\usepackage{caption}
\usepackage{amsmath,amssymb,amsfonts,amsthm,mathtools}
\usepackage{mathrsfs}
\usepackage{enumitem}
\usepackage{tikz-cd}

\usepackage{xcolor}
\usepackage[
  colorlinks=true,
  linkcolor=blue!55!black,
  citecolor=blue!55!black,
  urlcolor=blue!55!black
]{hyperref}
\usepackage{aliascnt}
\usepackage[nameinlink,capitalize,noabbrev]{cleveref}
\crefname{namedthm}{Theorem}{Theorems}
\Crefname{namedthm}{Theorem}{Theorems}

\newtheorem{theorem}{Theorem}[section]
\newaliascnt{proposition}{theorem}
\newtheorem{proposition}[proposition]{Proposition}
\aliascntresetthe{proposition}
\newaliascnt{lemma}{theorem}
\newtheorem{lemma}[lemma]{Lemma}
\aliascntresetthe{lemma}
\newaliascnt{corollary}{theorem}
\newtheorem{corollary}[corollary]{Corollary}
\aliascntresetthe{corollary}
\newaliascnt{conjecture}{theorem}

\aliascntresetthe{conjecture}
\newaliascnt{problem}{theorem}

\aliascntresetthe{problem}

\theoremstyle{definition}
\newaliascnt{definition}{theorem}
\newtheorem{definition}[definition]{Definition}
\aliascntresetthe{definition}
\newaliascnt{construction}{theorem}

\aliascntresetthe{construction}
\newaliascnt{example}{theorem}
\newtheorem{example}[example]{Example}
\aliascntresetthe{example}

\theoremstyle{remark}
\newaliascnt{remark}{theorem}
\newtheorem{remark}[remark]{Remark}
\aliascntresetthe{remark}

\crefname{theorem}{Theorem}{Theorems}
\Crefname{theorem}{Theorem}{Theorems}
\crefname{proposition}{Proposition}{Propositions}
\Crefname{proposition}{Proposition}{Propositions}
\crefname{lemma}{Lemma}{Lemmas}
\Crefname{lemma}{Lemma}{Lemmas}
\crefname{corollary}{Corollary}{Corollaries}
\Crefname{corollary}{Corollary}{Corollaries}
\crefname{definition}{Definition}{Definitions}
\Crefname{definition}{Definition}{Definitions}
\crefname{construction}{Construction}{constructions}
\Crefname{construction}{Construction}{Constructions}
\crefname{example}{Example}{Examples}
\Crefname{example}{Example}{Examples}
\crefname{remark}{Remark}{Remarks}
\Crefname{remark}{Remark}{Remarks}
\crefname{problem}{Problem}{Problems}
\Crefname{problem}{Problem}{Problems}

\newcommand{\R}{\mathbb{R}}
\newcommand{\C}{\mathbb{C}}
\newcommand{\N}{\mathbb{N}}

\newcommand{\Cl}[1]{\mathbb{R}_{#1}}
\newcommand{\Pcal}{\mathcal{P}}
\newcommand{\Mcal}{\mathcal{M}}
\newcommand{\Hcal}{\mathcal{H}}
\newcommand{\SM}{\mathcal{SM}}
\newcommand{\AM}{\mathcal{AM}}

\newcommand{\Id}{\operatorname{Id}}
\newcommand{\Span}{\operatorname{span}}
\newcommand{\res}{\operatorname{res}}

\newcommand{\ii}{\mathrm{i}}

\newcommand{\Dxoinvq}{\partial_{x_0}^{1/q}}

\newcommand{\Dul}{\underline{D}}
\newcommand{\Dulq}{\underline{D}_q}
\newcommand{\Dq}{D_q}
\newcommand{\Dbarq}{\overline{D}_q}
\newcommand{\Lq}{\mathcal{L}_q}
\newcommand{\Fq}{\mathcal{F}_q}

\newcommand{\CK}{\operatorname{CK}}
\newcommand{\CKq}{\operatorname{CK}_q}
\newcommand{\GCK}{\operatorname{GCK}}
\newcommand{\GCKq}{\operatorname{GCK}_q}

\newcommand{\Tq}{\mathcal{T}_q}
\newcommand{\Tqunder}{\underline{\mathcal{T}}_q}
\newcommand{\Uq}{\mathcal{U}_q}
\newcommand{\Wq}{\mathcal{W}_q}

\newcommand{\Cyl}{\operatorname{Cyl}}
\newcommand{\Cylq}{\operatorname{Cyl}_q^{\mathrm{tr}}}

\newcommand{\Ftq}{\operatorname{Ft}_{q,m}^{\mathrm{tr}}}

\newcommand{\diamondq}{\mathbin{\diamond_q}}
\newcommand{\qbinom}[3][q]{\genfrac{[}{]}{0pt}{}{#2}{#3}_{#1}}

\title[Transmutation in $q$-Clifford analysis]{Transmutation and analytic extensions in $q$-Clifford analysis}

\author{Amedeo Altavilla}
\address{Dipartimento di Matematica, Universit\`a degli Studi di Bari Aldo Moro, Via Edoardo Orabona 4, 70125 Bari, Italy}
\email{amedeo.altavilla@uniba.it}

\author{Swanhild Bernstein}
\address{Faculty of Mathematics and Computer Science, Institute of Applied Analysis, Technische Universit\"at Bergakademie Freiberg, D-09596 Freiberg, Germany}
\email{swanhild.bernstein@math.tu-freiberg.de}

\author{Martha Lina Zimmermann}
\address{Faculty of Mathematics and Computer Science, Institute of Applied Analysis, Technische Universit\"at Bergakademie Freiberg, D-09596 Freiberg, Germany}
\email{martha-lina.zimmermann@math.tu-freiberg.de}

\hypersetup{
  pdftitle={Transmutation and analytic extensions in q-Clifford analysis},
  pdfauthor={Amedeo Altavilla; Swanhild Bernstein; Martha Lina Zimmermann},
  pdfsubject={q-calculus and Clifford analysis},
  pdfkeywords={q-calculus, Clifford analysis, transmutation, Jackson derivatives, q-monogenic polynomials, Cauchy--Kovalevskaya extension, Fueter--Sce mapping, Clifford--Appell polynomials}
}
\date{}

\begin{document}

\begin{abstract}
We develop a transmutation approach to anisotropic $q$-Clifford
analysis, relating classical differential operators to coordinatewise
Jackson derivatives. The transmutation induces an associative product
for which the Jackson derivatives satisfy the ordinary Leibniz rule
and yields compatible polynomial versions of the
Cauchy--Kovalevskaya extension, the Fueter--Sce mapping, and
Clifford--Appell families. In particular, it provides a replacement
for the direct substitution of complex $q$-powers by paravector
powers, which fails to preserve the Fueter--Sce property.

The passage from polynomials to convergent series requires a
distinction between the pure transmutation, which may destroy
convergence, and its Appell normalization, which preserves absolute
convergence. We establish coefficient estimates giving normal
convergence of the transported power and Appell series on cylinders
with unrestricted distinguished coordinate and spatial radius
controlled by the coefficients. This radius is sharp along the
spatial coordinate axes for the transported power series.
For analytic hyperplane data, the $q$-Cauchy--Kovalevskaya extension
exists throughout the original spatial box for every value of the
distinguished coordinate. In odd spatial dimension, the
Fueter--Sce mapping factors through the generalized
$q$-Cauchy--Kovalevskaya extension on the same cylinder.
The resulting complexifications are entire in the distinguished
variable.
\end{abstract}

\maketitle

\section{Introduction}
\label{sec:introduction}
{
The passage from differentiation to difference operators provides a natural
way of deforming classical function theory. In Jackson's $q$-calculus,
increments are multiplicative: for $0<q<1$, the Jackson derivative is
defined by
\[
  \partial_x^q f(x)
  :=\frac{f(qx)-f(x)}{(q-1)x},
  \qquad x\ne0.
\]
At $x=0$ it is understood by continuous extension whenever this exists;
in particular, $\partial_x^q f(0)=f'(0)$ when $f$ is differentiable
near the origin. Its action on monomials is
$\partial_x^q x^n=[n]_q x^{n-1}$ for $n\ge1$, where
$[n]_q=(1-q^n)/(1-q)$, so ordinary integers and factorials are naturally
replaced by their $q$-analogues. This retains much of the algebraic
structure of differential calculus while changing its analytic
behavior; see \cite{Jackson,KacCheung,Ernst}. The resulting interaction
between dilation operators, special functions, and deformed commutation
relations is also of interest in mathematical physics. In particular,
oscillator models and coherent-state representations lead naturally
to questions about $q$-analogues of holomorphic functions and Fock spaces
\cite{PashaevNalci}. A function-theoretic treatment of these questions
requires both suitable polynomial families and control of the infinite
expansions built from them.

Clifford analysis offers a corresponding framework in higher dimensions,
in which null solutions of a Dirac operator, called monogenic functions,
play the role of holomorphic functions
\cite{BrackxDelangheSommen,DelangheSommenSoucek}.
In the paravector setting used here, we write
$X=x_0+\underline x$, with
$\underline x=\sum_{j=1}^m e_jx_j$, where the generators of the real
Clifford algebra $\Cl m$ satisfy
$e_je_k+e_ke_j=-2\delta_{jk}$. The corresponding Dirac operator is
\[
  D:=\partial_{x_0}+\underline D,
  \qquad
  \underline D:=\sum_{j=1}^m e_j\partial_{x_j}.
\]
A continuously differentiable $\Cl m$-valued function $F$ is
left monogenic if $DF=0$. With
$\overline D:=\partial_{x_0}-\underline D$, one has
$D\overline D=\overline D D=\Delta_{m+1}$, so monogenic functions
are componentwise harmonic. Several classical constructions are
particularly relevant to this passage. The Cauchy--Kovalevskaya (CK)
extension reconstructs a monogenic function from analytic data on a
hyperplane. Within the axial class, the generalized CK extension
instead uses data on the real axis. The Fueter--Sce theorem connects
one-variable holomorphic function theory with monogenic function
theory: in odd spatial dimension, a suitable power of the Laplacian
turns the associated slice extension into a monogenic function
\cite{Fueter,Sce,KouQianSommen}; Qian's extension treats the
even-dimensional case through a fractional operator \cite{Qian}.
Finally, Clifford--Appell polynomials combine monogenicity with a
differentiation rule analogous to that of ordinary powers
\cite{CacaoFalcaoMalonek,PenaPena}. The relations between the generalized
CK extension, the Fueter--Sce mapping, and these Appell families are
developed in \cite{DeMartinoDikiGuzmanGCK,DeMartinoDikiGuzmanAppell}.
Together they provide a coherent system of extension maps and polynomial
bases whose deformation is the subject of this paper.

An important starting point on the complex side is the work of Pashaev
and Nalci \cite{PashaevNalci}. Their $q$-analytic functions satisfy
deformed Cauchy--Riemann equations, and complex $q$-binomials provide
explicit examples. They also construct a $q$-analytic Fock--Bargmann
representation and apply it to a quantum $q$-oscillator. Nalci Tumer and
Pashaev \cite{NalciTumerPashaev} develop this viewpoint further through
$q$-Hermite expansions, double $q$-analytic functions, and $q$-travelling
waves.

A geometric interpretation of this notion of regularity is central
to our approach in \cite{AltavillaBernsteinZimmermannFock}.
In classical complex analysis, holomorphicity can be expressed by
requiring the differential of a function to have vanishing
$(0,1)$-component. This suggests introducing suitable $q$-analogues
of differential forms and using them to identify a deformed
Cauchy--Riemann operator. Its kernel then defines the corresponding
notion of $q$-analyticity. From this perspective, the regularity
equation is tied to the underlying differential structure, while
the complex $q$-binomials provide polynomial building blocks
compatible with that structure. This geometric viewpoint motivates
our search for higher-dimensional constructions in which the
deformed differential operators, polynomial families, and extension
maps remain compatible.

Our previous work approaches related questions from complex and Clifford
analysis. In \cite{AltavillaBernsteinZimmermannFock} we construct a
$q$-Fock space from expansions in $q$-analytic monomials, study its
reproducing kernel and deformed position and momentum operators, and
relate it to a Gaussian $L^2$ realization and a $q$-Bargmann transform.
In \cite{BernsteinAltavillaZimmermannConjugate} we study conjugate
$(1/q,q)$-harmonic polynomials and their relation to $q$-monogenic
polynomials. The present paper brings these two directions together.
The power-series viewpoint of the $q$-Fock construction suggests that
one should first identify a compatible deformation of the homogeneous
polynomial building blocks, and then ask which infinite expansions
survive that deformation.

Throughout, $0<q<1$, the coordinates are real, and the distinguished
coordinate $x_0$ carries the Jackson parameter $1/q$, whereas each
spatial coordinate carries $q$. In the plane, with $z=x_0+\ii r$, the
corresponding powers are
\begin{equation}\label{eq:intro-Zqn}
 Z_{q,n}(x_0,r)=\prod_{\ell=0}^{n-1}(q^\ell x_0+\ii r),
 \qquad Z_{q,0}=1.
\end{equation}
In our previous papers, where $z_q^n=\prod_{\ell=0}^{n-1}(x+\ii q^\ell y)$,
the factors $q^\ell$ multiply the imaginary coordinate. The two
conventions are related by a quarter-turn and a constant phase factor;
the precise relation is recorded in \cref{rem:Bqn-quarter-turn}.
For paravectors $X=x_0+\underline x$, the present convention gives
$D_q=\partial_{x_0}^{1/q}+\sum_{j=1}^m e_j\partial_{x_j}^q$ and its
associated $q$-Laplacian $\mathcal L_q$.
The apparently natural substitution $\ii r\mapsto\underline x$ in
\eqref{eq:intro-Zqn} does not preserve the Fueter--Sce property:
already for $m=3$ and degree three, the resulting polynomial has a
$q$-Laplacian which is not $q$-monogenic
(\cref{ex:q-Fueter-m3-n3}). Thus compatibility with the planar powers
alone does not determine a satisfactory higher-dimensional extension.

Our approach is to construct a transmutation from the classical
polynomial theory to the prescribed Jackson theory. Here
\emph{transmutation} means an operator intertwining the classical
and Jackson derivatives; this usage is distinct from Majid's
transmutation of quantum groups into braided groups
\cite{MajidTransmutation}. It follows the
operator-theoretic philosophy of umbral calculus
\cite{RotaKahanerOdlyzko,RomanRota}: polynomial bases and lowering
operators are studied together, and suitable changes of basis
transfer identities between different realizations of the calculus.
This viewpoint has applications well beyond $q$-deformations.
For example, classical umbral methods yield identities for Bernoulli
numbers and results on Kummer congruences \cite{GesselUmbral}, while
operator-based umbral correspondences provide discretizations of
linear differential equations that preserve their symmetry algebras,
including applications to the Schr\"odinger equation
\cite{LeviTempestaWinternitz}.
The $q$-versions of this framework are developed in
\cite{IhrigIsmail,RomanqUmbral}, and related applications to Clifford
analysis appear in \cite{Faustino,FaustinoRen}.
Related operator and matrix methods have also been developed for
Appell polynomial systems. Aceto, Malonek, and Tomaz
\cite{AcetoMalonekTomazAppell} describe classical Appell sequences
through a nilpotent differentiation matrix and transfer matrices
acting on the monomial basis, and extend this approach to monogenic
Appell polynomials in arbitrary dimension
\cite{AcetoMalonekTomazHypercomplex}.
Operational constructions of monogenic special polynomials also
appear in \cite{CacaoFalcaoMalonek}.
These works provide a related perspective on the joint role of
polynomial bases and differentiation operators. Here we use an
explicit intertwining map to pass from the classical Clifford
operators to the prescribed anisotropic Jackson operators.
We use this approach to select a deformation compatible with
the classical Clifford extension maps and their polynomial families.
We require the map to
\begin{enumerate}[label=(\roman*),nosep]
\item fix Clifford constants and act diagonally on Cartesian monomials,
thus preserving each homogeneous degree;
\item intertwine ordinary differentiation with the assigned Jackson
derivative in every coordinate;
\item recover the identity on polynomials as $q\to1^-$.\end{enumerate}
The first two requirements determine a unique invertible linear map
$\Tq$, explicitly given by
\[
  \Tq(x^\alpha A)
  =
  \frac{\alpha_0!}{[\alpha_0]_{1/q}!}
  \prod_{j=1}^m\frac{\alpha_j!}{[\alpha_j]_q!}\,
  x^\alpha A,
  \qquad
  \alpha\in\N_0^{m+1},\quad A\in\Cl m,
\]
where $x^\alpha=x_0^{\alpha_0}\cdots x_m^{\alpha_m}$ and
$[k]_p!=\prod_{\ell=1}^k(1-p^\ell)/(1-p)$, with $[0]_p!=1$.
These multipliers tend to $1$ as $q\to1^-$, giving the third
requirement; see \cref{thm:Tp-characterization}. The coordinatewise
intertwining simultaneously transports the Dirac and Laplace operators,
their polynomial null spaces, and the CK construction
(\cref{thm:polynomial-transmutation,thm:Tp-characterization}).
A degreewise normalization,
$\mathcal U_{q,n}=([n]_q!/n!)\Tq|_{\Pcal_n}$, changes an ordinary
Appell lowering coefficient $n$ into $[n]_q$ and reproduces
\eqref{eq:intro-Zqn} from $(x_0+\ii r)^n$.

The same transmutation also identifies a product adapted to this
differential structure. Namely,
\[
 F\diamondq G:=\Tq\bigl((\Tq^{-1}F)(\Tq^{-1}G)\bigr)
\]
is associative and satisfies the ordinary Leibniz rule for each
coordinate Jackson derivative. Thus the shift occurring in the usual
Jackson product rule is absorbed into the choice of multiplication.
For Clifford-valued polynomials the order of factors is retained;
the derivation statement concerns the coordinate derivatives.
This product, together with the transported multiplication operators
and scalar coproduct, makes the algebraic relations explicit. It also
provides a symmetrized description of the polynomial $q$-monogenic
basis obtained by CK extension. In this way the principal polynomial
constructions considered here follow from one compatible set of maps.

For example, transmuting $X^n$ and the classical Clifford--Appell
polynomial $P_n^{(m)}$ by $\mathcal U_{q,n}$ gives
$C_{q,n}^{\mathrm{tr}}$ and $P_{q,n}^{(m)}$, respectively, see section~\ref{subsec:q-slice-Appell-family}. For odd
$m\ge3$ they satisfy
\begin{equation}\label{eq:intro-q-Fueter-Appell}
 \mathcal L_q^{(m-1)/2}C_{q,n}^{\mathrm{tr}}
 =\gamma_m\frac{[n]_q!}{[n-m+1]_q!}\,
 P_{q,n-m+1}^{(m)},\qquad n\ge m-1,
\end{equation}
and the lower degrees are annihilated. Here $\gamma_m$ is the
classical dimensional constant specified in
\cref{subsec:classical-axial-GCK-Appell}. The target polynomials form a
$q$-monogenic Appell family. Their span is the transported axial
module, and its elements are reconstructed from their real-axis data
by a generalized $q$-CK map. The Fueter mapping factors through this
extension and the one-variable operator
$\gamma_m(\partial_{x_0}^{1/q})^{m-1}$
(\cref{thm:transmuted-q-Fueter,thm:q-Fueter-GCK-factorization}).
The word ``transported'' matters: Cartesian transmutation does not
generally preserve the usual rotational form of axial functions
(\cref{rem:transported-axiality}).

This construction is tied to the chosen operators rather than to a
unique notion of $q$-regularity. Different deformation principles lead
to different, generally inequivalent notions of $q$-analyticity or
$q$-monogenicity; compare, for instance,
\cite{PashaevNalci,CoulembierSommenHermite,CoulembierSommenOperator,
ZimmermannBernsteinSchneider}. Discrete CK and Fueter constructions
provide further related settings
\cite{DeRidderDeSchepperSommenCK,DeRidderDeSchepperSommenFueter,
DeRidderSommenFueter}. Our point of view is to specify the elementary
intertwining properties first and then transport the structures that
make the classical results compatible. The polynomial identities are
therefore consequences of the construction; their extension to
convergent series is a separate analytic problem.

The passage from polynomial identities to convergent expansions
also has an established history within umbral calculus.
Grabiner \cite{GrabinerUmbral} studied continuous extensions of
Sheffer operators to suitable Banach and Fr\'echet spaces of entire
functions. Under appropriate hypotheses, these extensions yield
convergent polynomial expansions and topological isomorphisms.
Finkelshtein, Kondratiev, Lytvynov, Oliveira, and Streit
\cite{FinkelshteinEtAlSheffer} developed this direction further
in several variables and in infinite-dimensional analysis.
In the present setting, the analytic problem is to determine how
the prescribed Jackson parameters and the normalization of the
transmutation affect convergence, and to identify domains on which
the Clifford extension formulas remain valid.

Indeed, a formal transmutation need not preserve convergence. The pure
map $\Tq$ sends the convergent spatial geometric series
$\sum_{n\ge0}x_1^n$ to
$\sum_{n\ge0}(n!/[n]_q!)x_1^n$, which has radius zero.
The Appell normalization behaves differently. On a monomial $x^\alpha$
of total degree $n$ its multiplier is
\[
 u_q(\alpha)=q^{\binom{\alpha_0}{2}}
 \frac{[n]_q!/\prod_{\mu=0}^m[\alpha_\mu]_q!}
 {n!/\prod_{\mu=0}^m\alpha_\mu!},\qquad 0<u_q(\alpha)\le1.
\]
Consequently, $\Uq$ extends coefficientwise to absolutely convergent
power series without shrinking their domains of convergence
(\cref{thm:analytic-Appell-transmutation}). Its inverse does not have
this property in general, so the polynomial isomorphism does not by
itself give an isomorphism of analytic function spaces.

For the distinguished polynomial families we obtain stronger
conclusions. If $(a_n)\subset\Cl m$ has coefficient radius
$R_a=(\limsup_n\|a_n\|^{1/n})^{-1}>0$, both series
$\sum_n C_{q,n}^{\mathrm{tr}}(x)a_n$ and
$\sum_n P_{q,n}^{(m)}(x)a_n$ converge normally on compact subsets of
\[
 \mathcal C(R_a)=\R\times(-R_a,R_a)^m.
\]
The second is $q$-monogenic throughout this cylinder
(\cref{thm:analytic-q-GCK}). The key estimate retains the factor
$q^{\binom{\alpha_0}{2}}$ and bounds the remaining Gaussian
multinomial coefficients uniformly in the degree. Summing separately
over the distinguished and spatial indices gives an infinite radius
in $x_0$, while retaining the spatial coefficient radius $R_a$.
In particular, the real-axis series
$g_q(x_0)=\sum_n q^{\binom n2}x_0^na_n$ has infinite radius even
when $R_a$ is finite. For the transported slice series, the spatial
radius is sharp on every coordinate axis
(\cref{rem:cylinder-axis}). In the planar model the analogous domain
is the strip $|r|<R_a$, with divergence outside it and an explicit
criterion on its boundary lines
(\cref{thm:complex-series-convergence,cor:q-power-boundary}).

The codimension-one CK extension admits a complementary result for
ordinary analytic initial data. If $g(\underline x)$ is represented
by an absolutely convergent power series on
$\mathbb D_R=\prod_{j=1}^m(-R_j,R_j)$, then
\[
 \CKq[g](x_0,\underline x)
 =\sum_{r\ge0}\frac{(-x_0)^r}{[r]_{1/q}!}\,
 \Dulq^{\,r}g(\underline x)
\]
converges normally on compact subsets of
$\R\times\mathbb D_R$, is $q$-monogenic, and has initial value $g$.
It is unique within the analytic power-series class specified in
\cref{thm:analytic-q-CK}. The proof estimates the iterated spatial
Jackson derivatives directly: their geometric growth is dominated
by the factor $q^{\binom r2}$ in $[r]_{1/q}!^{-1}$.
No restriction on $x_0$ and no shrinkage of the spatial box are
needed. This result complements the Jackson--Clifford CK construction
of \cite{ZimmermannBernsteinSchneider}; related convergence questions
for other $q$-difference--differential Cauchy problems are studied in
\cite{IchinobeMichalik,CaceresLastraMichalikSuwinska}.

Finally, the Fueter--GCK factorization extends to the same cylinder:
\[
 \mathcal L_q^{(m-1)/2}
 \sum_{n\ge0}C_{q,n}^{\mathrm{tr}}a_n
 =\GCKq\!\left[\gamma_m(\partial_{x_0}^{1/q})^{m-1}g_q\right].
\]
Normal convergence justifies the Jackson operations, and the finite
products of $q$-numbers arising from the lowering identities are
bounded independently of the degree. The factorization therefore
holds without loss of the coefficient radius
(\cref{thm:analytic-q-Fueter-GCK}). All these Clifford statements are
formulated over real coordinates. Their holomorphic complexifications,
including entire dependence on the distinguished complex coordinate,
are collected in \cref{rem:analytic-complexification}.

We expect this approach to be useful beyond the particular
$(1/q,q)$-calculus considered here. Other choices of lowering operators
and polynomial bases suggest analogous transmutations, for which
algebraic compatibility and analytic extension can again be studied
separately. In future work we intend to develop this program in
the complex setting, using the $q$-Fock framework to investigate
$q$-deformed versions of classical problems in quantum mechanics,
and in the hypercomplex setting, through further extension problems
and operator constructions. The results here provide a concrete
model in which both the polynomial transport and its analytic scope
can be determined explicitly.

After the preliminaries, Section~\ref{sec:transmutation} develops the
transmutation, its transported algebraic structures, and its
normalizations. Section~\ref{sec:transmuted-CK} treats the polynomial
$q$-CK extension and the symmetrized Fueter basis.
Section~\ref{sec:q-Fueter-Appell} proves
\eqref{eq:intro-q-Fueter-Appell}, identifies the kernel and range of
the polynomial Fueter map, and constructs a distinguished right inverse.
Section~\ref{sec:power-series} establishes the formal and analytic
extensions. The tables in the relevant sections and the final
dictionary collect the normalizations and maps.
}

\section{Preliminaries and the \texorpdfstring{$(1/q,q)$}{(1/q,q)} convention}
\label{sec:preliminaries}

Throughout the paper, the deformation parameter satisfies $0<q<1$.

We write $\N_0=\{0,1,2,\ldots\}$.
 The
coordinate $x_0$ is always treated with the Jackson parameter $1/q$, while
every spatial coordinate is treated with parameter $q$. This convention is
fixed once and for all.

\subsection{Jackson calculus}
\label{subsec:Jackson-calculus}

For $p>0$, $p\ne1$, let $M_p^x$ denote dilation, $(M_p^xf)(x):=f(px)$, and set
\[
  \partial_x^pf(x)
  :=\frac{f(px)-f(x)}{(p-1)x}
  =\frac{M_p^x-\Id}{(p-1)x}f(x).
\]
At $x=0$ the operator is understood through its continuous extension or,
on polynomials, through its action on monomials. We use in particular
\[
  \partial_x^qf(x)=\frac{f(qx)-f(x)}{(q-1)x},
  \qquad
  \partial_x^{1/q}f(x)=\frac{f(q^{-1}x)-f(x)}{(q^{-1}-1)x}.
\]
The basic numbers, factorials, and Gaussian binomial coefficients are
\[
  [n]_q:=\frac{1-q^n}{1-q},
  \qquad
  [0]_q!:=1,
  \qquad
  [n]_q!:=[n]_q[n-1]_q\cdots[1]_q,
\]
\[
  \qbinom{n}{k}:=\frac{[n]_q!}{[k]_q![n-k]_q!}\ \ (0\le k\le n),
\]
set to $0$ outside this range.

\begin{lemma}\label{lem:q-inverse-q-factorial}
For every $n\ge0$,
\[
  [n]_{1/q}=q^{1-n}[n]_q,
  \qquad
  [n]_{1/q}!=q^{-n(n-1)/2}[n]_q!.
\]
\end{lemma}
\begin{proof}
Immediate from $\dfrac{1-q^{-j}}{1-q^{-1}}=q^{1-j}\dfrac{1-q^j}{1-q}$, multiplied over $1\le j\le n$.
\end{proof}

The Gaussian binomials satisfy the two Pascal relations
\[
  \qbinom nk=\qbinom{n-1}{k}+q^{n-k}\qbinom{n-1}{k-1}
  =q^k\qbinom{n-1}{k}+\qbinom{n-1}{k-1}.
\]
We repeatedly use the following finite $q$-binomial identity.

\begin{lemma}[Finite $q$-binomial identity]
\label{lem:finite-q-binomial}
For commuting elements $a,b$ of an algebra and $n\ge0$,
\[
  \prod_{\ell=0}^{n-1}(q^\ell a+b)
  =\sum_{k=0}^nq^{(n-k)(n-k-1)/2}\qbinom nk a^{n-k}b^k.
\]
\end{lemma}
\begin{proof}
The case $n=0$ is trivial. Assume the formula holds for some $n\ge0$, and
multiply both sides by $q^na+b$:
\[
  \prod_{\ell=0}^{n}(q^\ell a+b)
  =\sum_{k=0}^nq^{(n-k)(n-k-1)/2}\qbinom nk a^{n-k}b^k\,(q^na+b).
\]
Expanding the right-hand side and collecting the coefficient of each
$a^{n+1-k}b^k$ gives exactly the second Pascal relation for $\qbinom{n+1}k$,
which proves the formula for $n+1$.
\end{proof}
\begin{proposition}
\label{prop:elementary-Jackson}
For $n\ge1$, $\partial_x^p(x^n)=[n]_px^{n-1}$. For suitable $f,g$,
\[
  \partial_x^p(fg)=(\partial_x^pf)g+(M_p^xf)(\partial_x^pg)
  =(\partial_x^pf)(M_p^xg)+f(\partial_x^pg),
\]
and, writing $M_x$ for multiplication by $x$,
$\partial_x^pM_x-pM_x\partial_x^p=\Id$.
\end{proposition}

On formal power series, $\partial_x^p$ has the canonical right inverse
$I_p\bigl(\sum a_nx^n\bigr):=\sum \frac{a_n}{[n+1]_p}x^{n+1}$, satisfying
$\partial_x^pI_pf=f$ and $I_p\partial_x^pf=f-f(0)$ (no Jackson integration
theory is needed in this paper).

For several real variables, $M_p^{x_j}$ and $\partial_{x_j}^p$ act only on
$x_j$, and operators attached to different coordinates commute. For a
multi-index $\alpha=(\alpha_0,\ldots,\alpha_m)$ we write
$|\alpha|:=\alpha_0+\cdots+\alpha_m$, $x^\alpha:=x_0^{\alpha_0}\cdots x_m^{\alpha_m}$.

\subsection{The complex \texorpdfstring{$(1/q,q)$}{(1/q,q)} model}
\label{subsec:complex-model}

Before passing to the Clifford setting, it is convenient to fix ideas in
one spatial variable, where the $(1/q,q)$ convention already appeared in
our previous work
\cite{BernsteinAltavillaZimmermannConjugate,AltavillaBernsteinZimmermannFock}
and proved to be the right choice for compatibility with Jackson
integration and with the associated Fock-space structure. The
anisotropic Clifford theory developed in this paper is the direct
extension of this complex model, obtained by applying the same
construction independently in each spatial coordinate.

Write $z=x_0+\ii r$ and set
\[
  \overline\partial_{1/q,q}:=\tfrac12\bigl(\partial_{x_0}^{1/q}+\ii\partial_r^q\bigr),
  \qquad
  \partial_{1/q,q}:=\tfrac12\bigl(\partial_{x_0}^{1/q}-\ii\partial_r^q\bigr).
\]
Since coordinate operators commute,
$4\partial_{1/q,q}\overline\partial_{1/q,q}
=4\overline\partial_{1/q,q}\partial_{1/q,q}
=(\partial_{x_0}^{1/q})^2+(\partial_r^q)^2$.
A polynomial with $\overline\partial_{1/q,q}F=0$ is \emph{$(1/q,q)$-analytic}
— the complex prototype of $q$-monogenicity below.

Define the $q$-powers
\[
  Z_{q,n}(x_0,r):=\prod_{\ell=0}^{n-1}(q^\ell x_0+\ii r),
  \qquad Z_{q,0}:=1.
\]

\begin{remark}\label{rem:Bqn-quarter-turn}
For real $x,y$, the polynomials used in our earlier papers are
\[
 z_q^n=\prod_{\ell=0}^{n-1}(x+\ii q^\ell y),\qquad z=x+\ii y,
 \qquad z_q^0=1.
\]
To keep the coordinate change explicit, denote this same polynomial by
$B_{q,n}(x,y)$. Then
\[
 Z_{q,n}(x_0,r)=(-\ii)^n B_{q,n}(-r,x_0),
\]
since $(-\ii)(-r+\ii q^\ell x_0)=q^\ell x_0+\ii r$.
Thus the quarter-turn $(x,y)=(-r,x_0)$ and the constant phase
$(-\ii)^n$ relate the two families. This converts the assignment of
Jackson parameters $q$ on $x$ and $1/q$ on $y$ into $1/q$ on $x_0$
and $q$ on $r$.
See \cite{PashaevNalci,BernsteinAltavillaZimmermannConjugate,AltavillaBernsteinZimmermannFock}
for the earlier convention.
\end{remark}

By \cref{lem:finite-q-binomial},
$Z_{q,n}=\sum_{k=0}^nq^{(n-k)(n-k-1)/2}\qbinom nk x_0^{n-k}(\ii r)^k$.

\begin{proposition}\label{prop:complex-q-powers}
For $n\ge1$,
\[
  \partial_{x_0}^{1/q}Z_{q,n}=[n]_qZ_{q,n-1},
  \qquad
  \partial_r^qZ_{q,n}=\ii[n]_qZ_{q,n-1},
\]
hence $\overline\partial_{1/q,q}Z_{q,n}=0$ and
$\partial_{1/q,q}Z_{q,n}=[n]_qZ_{q,n-1}$. Moreover
$Z_{q,n}(x_0,0)=q^{n(n-1)/2}x_0^n$ and $Z_{q,n}(0,r)=(\ii r)^n$.
\end{proposition}
\begin{proof}
Differentiate the $q$-binomial expansion termwise. With $a=n-k$,
\cref{lem:q-inverse-q-factorial} gives
$q^{a(a-1)/2}[a]_{1/q}=q^{(a-1)(a-2)/2}[a]_q$; combined with
$[n-k]_q\qbinom nk=[n]_q\qbinom{n-1}{k}$ this gives the first identity, and
$[k]_q\qbinom nk=[n]_q\qbinom{n-1}{k-1}$ gives the second. The remaining
statements follow at once.
\end{proof}

\begin{example}\label{ex:complex-q-powers}
$Z_{q,0}=1$, $Z_{q,1}=x_0+\ii r$,
\[
  Z_{q,2}=(x_0+\ii r)(qx_0+\ii r)=qx_0^2+[2]_q\ii x_0r-r^2,
\]
\[
  Z_{q,3}=(x_0+\ii r)(qx_0+\ii r)(q^2x_0+\ii r)
  =q^3x_0^3+q[3]_q\ii x_0^2r-[3]_qx_0r^2-\ii r^3,
\]
and in general $Z_{q,k}=\prod_{\ell=0}^{k-1}(q^\ell x_0+\ii r)$, as in
\cref{prop:complex-q-powers}.
\end{example}

\subsection{Clifford algebras, paravectors, and \texorpdfstring{$q$}{q}-Dirac operators}
\label{subsec:Clifford-operators}

Let $\Cl m$ be the real Clifford algebra generated by $e_1,\ldots,e_m$,
$e_ie_j+e_je_i=-2\delta_{ij}$. For $A=\{j_1<\cdots<j_k\}$ put
$e_A=e_{j_1}\cdots e_{j_k}$, $e_\varnothing=1$; the $e_A$ form a basis of
$\Cl m$. 
For $a=\sum_Aa_Ae_A$ we use the coefficient norm
$\|a\|=\|a\|_1:=\sum_A|a_A|$, also for complex coefficients in
$\Cl m\otimes_{\R}\C$. This norm is submultiplicative, and left
multiplication by a Clifford basis element preserves it. Since the
coefficient space is finite-dimensional, the coefficient radii and
absolute or normal convergence domains considered below are independent
of the choice of norm.
 Clifford
conjugation is the anti-involution $\overline{e_j}=-e_j$,
$\overline{ab}=\overline b\,\overline a$. Identify
$\R^{m+1}=\R\oplus\R^m\subset\Cl m$ and write
$x=x_0+\underline x$, $\underline x=\sum_je_jx_j$, $\overline
x=x_0-\underline x$, so $x\overline x=\overline xx=x_0^2+|\underline x|^2$.

The spatial Dirac operator and the paravector Dirac operators are
\[
  \Dul:=\sum_{j=1}^me_j\partial_{x_j},
  \qquad
  D:=\partial_{x_0}+\Dul,
  \qquad
  \overline D:=\partial_{x_0}-\Dul,
  \qquad
  D\overline D=\overline DD=\Delta_{m+1}:=\partial_{x_0}^2+\sum_{j=1}^m\partial_{x_j}^2.
\]
A differentiable $F$ with $DF=0$ is called \emph{monogenic}; we always mean
left monogenicity, with Clifford coefficients written on the right. Set
\[
  \Pcal:=\R[x_0,\ldots,x_m]\otimes\Cl m,
  \qquad
  \Pcal_n:=\{P\in\Pcal:P(tx)=t^nP(x)\},
  \qquad
  \Pcal=\bigoplus_{n\ge0}\Pcal_n,
\]
\[
  \Mcal_n:=\ker D\cap\Pcal_n,
  \qquad
  \Hcal_n:=\ker\Delta_{m+1}\cap\Pcal_n.
\]
For monogenic $F$, $\tfrac12\overline DF=\partial_{x_0}F$ plays the role of
the hypercomplex derivative \cite{BrackxDelangheSommen,DelangheSommenSoucek}.

The anisotropic $q$-Dirac operators are
\[
  \Dulq:=\sum_{j=1}^me_j\partial_{x_j}^q,
  \qquad
  \Dq:=\Dxoinvq+\Dulq,
  \qquad
  \Dbarq:=\Dxoinvq-\Dulq,
\]
and, since coordinate Jackson derivatives commute and Clifford relations
give $e_je_k+e_ke_j=-2\delta_{jk}$,
\[
  \Lq:=\Dq\Dbarq=\Dbarq\Dq=(\Dxoinvq)^2+\sum_{j=1}^m(\partial_{x_j}^q)^2.
\]
A polynomial is \emph{$q$-monogenic} if $\Dq F=0$ and \emph{$q$-harmonic} if
$\Lq F=0$; every $q$-monogenic polynomial is $q$-harmonic.

This Cartesian model should be distinguished from Coulembier and Sommen's
radially organized $q$-deformed harmonic/Clifford analysis
\cite{CoulembierSommenHermite,CoulembierSommenOperator}: the present
$(1/q,q)$ theory uses explicit coordinatewise Jackson derivatives, and we
make no identification between the two deformations.

\subsection{Classical Cauchy--Kovalevskaya, Fueter variables, and homogeneous monogenics}
\label{subsec:classical-CK-fueter}

For a Clifford-valued polynomial $g(\underline x)$, set
$\CK[g](x_0,\underline x):=\sum_{k\ge0}\frac{(-x_0)^k}{k!}\Dul^kg(\underline x)$
(finite, since $\Dul$ lowers degree).

\begin{theorem}[Classical CK extension]\label{thm:classical-CK}
$\CK[g]$ is the unique monogenic polynomial with $\CK[g](0,\underline
x)=g(\underline x)$. Moreover $\partial_{x_0}\CK[g]=-\CK[\Dul g]$, and $\CK[g]$
is homogeneous of degree $n$ whenever $g$ is.
\end{theorem}
\begin{proof}
Termwise differentiation gives $\partial_{x_0}\CK[g]=-\Dul\CK[g]$, proving
monogenicity and the derivative identity; the initial value is immediate.
Conversely, writing a polynomial solution as $F=\sum_kx_0^kf_k(\underline
x)$, the equation $DF=0$ gives $(k+1)f_{k+1}=-\Dul f_k$, which, starting
from $f_0=g$, uniquely determines $f_k=(-1)^k\Dul^kg/k!$, i.e.\ $F=\CK[g]$.
Homogeneity is clear since $x_0^k\Dul^kg$ has degree $k+(n-k)=n$.
\end{proof}

This is a codimension-one extension from the hyperplane $x_0=0$, not to be
confused with the generalized CK extension from the real axis recalled in
\cref{subsec:classical-axial-GCK-Appell}.

\subsubsection*{Fueter variables and the symmetrized Fueter basis}

The use of Fueter variables and symmetrized products as models for
homogeneous monogenics is classical (see
\cite{BrackxDelangheSommen,DelangheSommenSoucek}); we fix the normalization
explicitly since several conventions coexist in the literature. 

Define
$\zeta_j:=x_j-x_0e_j$, $j=1,\ldots,m$. The following lemma is immediate.

\begin{lemma}\label{lem:fueter-variables-monogenic}
$D\zeta_j=0$ for every $j$.
\end{lemma}

For $\alpha=(\alpha_1,\ldots,\alpha_m)\in\N_0^m$, $|\alpha|=n$, fix a reference
list $(i_1,\ldots,i_n)\in\{1,\ldots,m\}^n$ containing $\alpha_j$ copies of
each $j$, and set
\[
  \operatorname{Sym}(\zeta^\alpha)
  :=\frac1{n!}\sum_{\sigma\in S_n}\zeta_{i_{\sigma(1)}}\cdots\zeta_{i_{\sigma(n)}},
\]
$S_n$ being the set of all permutations on $n$ elements. Clearly $\operatorname{Sym}(\zeta^\alpha)(0,\underline x)=x^\alpha$.

Ordinary products of monogenic polynomials need not be monogenic, so the
monogenicity of $\operatorname{Sym}(\zeta^\alpha)$ cannot be inferred
factorwise; the next theorem proves it directly, identifying the
symmetrization with the CK extension of $x^\alpha$.

\begin{theorem}\label{thm:CK-equals-sym}
For every $\alpha\in\N_0^m$, $\CK(x^\alpha)=\operatorname{Sym}(\zeta^\alpha)$.
\end{theorem}
\begin{proof}
Let $|\alpha|=n$. Introduce commuting scalars $t_1,\ldots,t_m$ and set
$L_t:=\sum_jt_jx_j\in\R[\underline x]$, $E_t:=\sum_jt_je_j\in\Cl m$ (constant).

\emph{Step 1: $\Dul^rL_t^n=\frac{n!}{(n-r)!}E_t^rL_t^{n-r}$, $0\le r\le n$.}

In fact, this is trivial for $r=0$; if it holds for $r<n$, then, since $E_t^r$ is constant,
\[
  \Dul(E_t^rL_t^{n-r})
  =\sum_je_j\partial_{x_j}(E_t^rL_t^{n-r})
  =(n-r)\Bigl(\sum_jt_je_j\Bigr)E_t^rL_t^{n-r-1}
  =(n-r)E_t^{r+1}L_t^{n-r-1},
\]
proving the step by induction.

\emph{Step 2: $\CK[L_t^n]=(L_t-x_0E_t)^n$.} By Step 1,
$\CK[L_t^n]=\sum_r\binom nr(-x_0)^rE_t^rL_t^{n-r}$, and since $L_t,x_0$ are
real scalars commuting with $E_t$, this is the ordinary binomial expansion
of $(L_t-x_0E_t)^n=\bigl(\sum_jt_j\zeta_j\bigr)^n$.

\emph{Step 3: comparison of coefficients.} By the multinomial theorem,
$L_t^n=\sum_{|\alpha|=n}\frac{n!}{\alpha!}t^\alpha x^\alpha$, so
$\CK[L_t^n]=\sum_\alpha\frac{n!}{\alpha!}t^\alpha\CK(x^\alpha)$. On the
other hand, expanding $(\sum_jt_j\zeta_j)^n$ over ordered $n$-tuples and
grouping by content $\alpha$: there are $n!/\alpha!$ tuples of content
$\alpha$, and, as $\sigma$ ranges over $S_n$, each of these $n!/\alpha!$
rearrangements is hit exactly $\alpha!$ times, so
$\sum_{\text{content }\alpha}\zeta_{i_1}\cdots\zeta_{i_n}
=\frac{n!}{\alpha!}\operatorname{Sym}(\zeta^\alpha)$. Matching coefficients
of $t^\alpha$ with Step~2 gives the claim.
\end{proof}

\subsubsection*{A basis theorem for homogeneous monogenic polynomials}

Let $\Pcal_n^{\mathrm{sp}}:=\{g\in\R[\underline x]\otimes\Cl m:
g(t\underline x)=t^ng(\underline x)\}$ denote the spatial homogeneous
polynomials of degree $n$, i.e.\ those depending only on
$\underline x=(x_1,\ldots,x_m)$; it is a free
right $\Cl m$-module with basis $\{x^\alpha:|\alpha|=n\}$. The following lemma is immediate.

\begin{lemma}\label{lem:CK-right-linear}
$\CK[gA]=\CK[g]A$ for $g\in\Pcal_n^{\mathrm{sp}}$, $A\in\Cl m$.
\end{lemma}

\begin{theorem}[Basis theorem for homogeneous monogenics]\label{thm:basis-monogenics}
$\CK:\Pcal_n^{\mathrm{sp}}\to\Mcal_n$ is an isomorphism of right $\Cl
m$-modules, with inverse $F\mapsto F(0,\underline x)$. Consequently,
setting $$\boxed{V_\alpha:=\CK(x^\alpha)=\operatorname{Sym}(\zeta^\alpha),\qquad|\alpha|=n,}$$
 $\{V_\alpha:|\alpha|=n\}$ is a right $\Cl m$-basis of
$\Mcal_n$, with
\[
  \operatorname{rank}_{\Cl m}\Mcal_n=\binom{n+m-1}{m-1},
  \qquad
  \dim_\R\Mcal_n=2^m\binom{n+m-1}{m-1}.
\]
\end{theorem}
\begin{proof}
By \cref{thm:classical-CK}, $\CK$ maps $\Pcal_n^{\mathrm{sp}}$ into
$\Mcal_n$, injectively (since $F\mapsto F(0,\underline x)$ recovers $g$)
and surjectively (every $F\in\Mcal_n$ equals $\CK[F(0,\underline x)]$ by
uniqueness), and right $\Cl m$-linearly by
\cref{lem:CK-right-linear}. The rank and dimension follow since
$\Pcal_n^{\mathrm{sp}}$ has rank $\binom{n+m-1}{m-1}$ and $\dim_\R\Cl m=2^m$.
\end{proof}

\subsection{Axial monogenicity, generalized CK, Clifford--Appell polynomials, and Fueter--Sce}
\label{subsec:classical-axial-GCK-Appell}

We recall, without proof, the classical statements that will be transported in
\cref{sec:q-Fueter-Appell}; see
\cite{CacaoFalcaoMalonek,DeMartinoDikiGuzmanGCK,DeMartinoDikiGuzmanAppell}.

Let us use the following notation
$$\boxed{X:=x_0+\underline x.}$$ A Clifford-valued polynomial is of \emph{axial
type} if it can be written as $A(x_0,r)+\omega B(x_0,r)$, $r:=|\underline x|$,
$\omega:=\underline x/r$ ($r>0$), with the usual parity across the real
axis; $\AM_{\mathrm{pol}}$ denotes the right $\Cl m$-module of axial
monogenic polynomials.

The following polynomial formulation combines the generalized CK
isomorphism with the Clifford--Appell normalization in
\cite[Theorem~2.11 and equations~(3.1)--(3.5)]
{DeMartinoDikiGuzmanAppell}.
The monogenic Appell systems recalled here belong to a broader
program of constructing hypercomplex polynomial families through
their differentiation laws, generating functions, and coefficient
structure. Operational constructions are developed in
\cite{CacaoFalcaoMalonek}, while matrix representations and
generalized Appell families are studied in
\cite{AcetoMalonekTomazHypercomplex}.
The coefficients of the homogeneous family, viewed as
dimension-dependent analogues of binomial coefficients, are examined
in \cite{FalcaoMalonekTriangles}.
Our subsequent construction takes this classical family as its
starting point and transports it through the degreewise
normalization $\Uq$.

\begin{theorem}[Classical Clifford--Appell system and generalized CK extension]
\label{thm:classical-Clifford-Appell}
For every $n\ge0$ there is a unique axial monogenic $P_n^{(m)}$,
homogeneous of degree $n$, with
\[
  DP_n^{(m)}=0,
  \qquad
  \partial_{x_0}P_n^{(m)}=\tfrac12\overline DP_n^{(m)}=nP_{n-1}^{(m)}\ (n\ge1),
  \qquad
  P_n^{(m)}(x_0,0)=x_0^n.
\]
Every axial monogenic polynomial is determined by its restriction to the
real axis, giving a right-linear isomorphism
$$\GCK:\R[x_0]\otimes\Cl m\to\AM_{\mathrm{pol}},$$ $\GCK[x_0^n]=P_n^{(m)}$,
extended $\Cl m$-linearly. Thus $\GCK$ is a codimension-$m$ extension from
the real axis, as opposed to the codimension-one extension $\CK$ from
$x_0=0$.
\end{theorem}

The \emph{classical slice cylindrization} of $x_0^n$ is 
$$\boxed{\Cyl[x_0^n]:=X^n,}$$
extended $\Cl m$-linearly. Slice polynomials of this form need not be
monogenic; the Fueter--Sce theorem produces a monogenic polynomial by
applying a power of the Laplacian. Whenever the Fueter--Sce operator is
used we assume $m\ge3$ odd and set $s:=(m-1)/2$ and
\[
  \gamma_m:=\frac{(-1)^{(m-1)/2}2^{m-1}}{(m-1)!}\,\Gamma\!\left(\frac{m+1}2\right)^{\!2}.
\]

With the above normalization, the Fueter--Sce formula and its
Fueter--GCK factorization are given in
\cite[Theorem~2.15, Theorem~3.1, and Corollary~3.3]
{DeMartinoDikiGuzmanAppell}.
\begin{theorem}[Classical Fueter--Sce formula and Fueter--GCK factorization]
\label{thm:classical-Fueter-Sce}
For every $n\ge0$,
\[
  \Delta_{m+1}^{(m-1)/2}X^n
  =\begin{cases}
    0,&0\le n<m-1,\\[1mm]
    \gamma_m\dfrac{n!}{(n-m+1)!}\,P_{n-m+1}^{(m)},&n\ge m-1,
  \end{cases}
\]
equivalently, for $f_0(x_0)=\sum_{n=0}^Nx_0^na_n$,
\[
  \Delta_{m+1}^{(m-1)/2}\Cyl[f_0]=\GCK\bigl[\gamma_m\partial_{x_0}^{m-1}f_0\bigr].
\]
\end{theorem}

This is the polynomial Fueter--Sce--GCK diagram
\cite{Fueter,Sce,Qian,KouQianSommen,DeMartinoDikiGuzmanGCK,DeMartinoDikiGuzmanAppell}:
\[
\begin{tikzcd}[column sep=huge,row sep=large]
\R[x_0]\otimes\Cl m
  \arrow[r,"\Cyl"]
  \arrow[d,"\gamma_m\partial_{x_0}^{m-1}"']
&
\SM_{\mathrm{pol}}
  \arrow[d,"\Delta_{m+1}^{(m-1)/2}"]
\\
\R[x_0]\otimes\Cl m
  \arrow[r,"\GCK"']
&
\AM_{\mathrm{pol}},
\end{tikzcd}
\]
where $\SM_{\mathrm{pol}}:=\Cyl(\R[x_0]\otimes\Cl m)$: the one-variable
operator $\gamma_m\partial_{x_0}^{m-1}$ governs the action of
$\Delta_{m+1}^{(m-1)/2}$ on slice polynomials once source and target are
identified, via $\Cyl$ and $\GCK$, with their real-axis data. This is
exactly the diagram transported degreewise in \cref{subsec:unified-diagram}.

\section{Umbral and bialgebraic structure of the anisotropic \texorpdfstring{$(1/q,q)$}{(1/q,q)}-transmutation}
\label{sec:transmutation}

The Jackson derivative $\partial^p_x$ lowers $x^n$ with coefficient $[n]_p$ instead of $n$. 
Following the umbral calculus
\cite{RomanRota,RomanqUmbral}, a diagonal rescaling of the monomials removes this mismatch: $\partial_x$ is adapted to the divided powers $x^n/n!$, $\partial^p_x$ to $x^n/[n]_p!$, and the transmutation $\mathcal T_p$ carries one family onto the other. Since $\mathcal T_p$ is a linear isomorphism, it also transports the product and the coproduct of $\mathbb K[x]$; the transported coproduct carries Gaussian binomial coefficients, and the transported pair is again a bialgebra isomorphic to the classical one.

Two algebraic pictures coexist throughout, and it is important not to
confuse them. On the \emph{native Jackson side} we keep the ordinary
pointwise product and replace ordinary derivatives by Jackson derivatives,
which then satisfy their native twisted Leibniz rules and $q$-Weyl
relations. On the \emph{transported side} we instead carry the classical
polynomial structures — product, coproduct, multiplication operators —
through the transmutation, while differentiation takes the conjugated
form $A_\mu=\Tq\,\partial_\mu\,\Tq^{-1}$. These are two descriptions of the
same linear space, organized algebraically in different ways; we keep
them separate throughout, especially when products of transported Fueter
variables and creation operators are considered. In particular, the
transported coproduct introduced below is paired with the transported
product. A different interpretation of Gaussian-binomial coproducts
uses the ordinary polynomial product together with a braided tensor
product, as in \cite{KempfMajid}; the distinction is made explicit in
\cref{rem:transported-versus-braided}.

We use \emph{transmutation} for the intertwining maps and the method,
and \emph{transported} for structures obtained from classical ones
through these maps or their degreewise normalizations. The superscript
$\mathrm{tr}$ distinguishes transported objects from competing
constructions where needed. We retain the notation $\CKq$ and $\GCKq$
for the two $q$-CK extensions, whose transport formulas are given below.

We take $K=\R$ throughout. In one variable the scalar polynomial algebra
is $K[x]$. In several variables we use
$\Pcal=\R[x_0,\ldots,x_m]\otimes\Cl m$.
For $p\in\{q,q^{-1}\}$ we use the notation of \cref{sec:preliminaries},
so that $\partial_x^p x^n=[n]_p x^{n-1}$ for $n\ge1$.

\subsection{The one-variable transmutation and divided powers}
\label{subsec:transmutation-onevar}

\begin{definition}\label{def:Tp}
For $p\in\{q,q^{-1}\}$, the \emph{transmutation}
$\mathcal T_p$ is the diagonal operator on $K[x]$ defined on monomials by
\[
  \boxed{\ 
  \mathcal T_p(x^n)=\frac{n!}{[n]_p!}\,x^n,
  \qquad n\in\mathbb N_0.
  \ }
\]
\end{definition}
\begin{remark}\label{rem:Tp-well-defined}
Since $p\in\{q,q^{-1}\}$ and $0<q<1$, one has
\[
  [n]_p=1+p+\cdots+p^{n-1}>0
  \qquad (n\in\mathbb N).
\]
Thus all the coefficients defining $\mathcal T_p$ are well defined and
nonzero, and $\mathcal T_p$ is a linear automorphism of $K[x]$.

The index $n$ in \cref{def:Tp} ranges over $\mathbb N_0$. In particular,
using the empty-product convention $[0]_p!=0!=1$, one has
\[
  \mathcal T_p(1)=1.
\]
\end{remark}

Writing $e_n(x):=x^n/n!$ and $e_n^{(p)}(x):=x^n/[n]_p!$ for the classical
and $p$-divided powers — so that $\partial_xe_n=e_{n-1}$ and
$\partial_x^pe_n^{(p)}=e_{n-1}^{(p)}$ — we have
$\mathcal T_p(e_n)=e_n^{(p)}$.

\begin{theorem}\label{thm:Tp-characterization}
The transmutation $\mathcal T_p$ has the following properties.
\begin{enumerate}
\item[(i)] It carries the ordinary divided-power basis onto the
$p$-divided-power basis, $\mathcal T_p(e_n)=e_n^{(p)}$ for every $n\ge0$.
\item[(ii)] It intertwines the ordinary and Jackson derivatives,
\[
  \partial_x^p\,\mathcal T_p=\mathcal T_p\,\partial_x,
  \qquad\text{equivalently}\qquad
  \partial_x^p=\mathcal T_p\,\partial_x\,\mathcal T_p^{-1}:
\]
\[
\begin{tikzcd}[column sep=large]
K[x] \arrow[r,"\partial_x"] \arrow[d,"\mathcal T_p"'] & K[x] \arrow[d,"\mathcal T_p"] \\
K[x] \arrow[r,"\partial_x^p"'] & K[x].
\end{tikzcd}
\]
\item[(iii)] It is the unique diagonal linear operator $S$ on $K[x]$ with
$S(1)=1$ satisfying the intertwining relation $\partial_x^pS=S\partial_x$.
\end{enumerate}
\end{theorem}
\begin{proof}
(i) $\mathcal T_p(e_n)=\frac1{n!}\mathcal T_p(x^n)=x^n/[n]_p!=e_n^{(p)}$;
since both $\{e_n\}$ and $\{e_n^{(p)}\}$ are bases of $K[x]$, this already
determines $\mathcal T_p$ uniquely as a linear isomorphism carrying one
onto the other.

(ii) It suffices to check the identity on monomials. For $n\ge1$,
$\partial_x^p\mathcal T_p(x^n)=\frac{n!}{[n-1]_p!}x^{n-1}
=\mathcal T_p\partial_x(x^n)$; the case $n=0$ is immediate.

(iii) Write $S(x^n)=c_nx^n$, $c_0=1$. Evaluating $\partial_x^pS=S\partial_x$
on $x^n$ gives $c_n[n]_p=nc_{n-1}$, hence $c_n=n!/[n]_p!$ by induction,
i.e.\ $S=\mathcal T_p$.
\end{proof}

\begin{remark}\label{rem:Tp-Roman}
This is an instance of Roman's generalized umbral calculus
\cite{RomanqUmbral}: an admissible sequence $\mathbf c=(c_n)$, $c_n\ne0$,
determines a lowering operator $t_{\mathbf c}x^n=(c_n/c_{n-1})x^{n-1}$, and
$c_n^{\mathrm{cl}}=n!$, $c_n^{(p)}=[n]_p!$ give
$t_{\mathbf c^{\mathrm{cl}}}=\partial_x$, $t_{\mathbf c^{(p)}}=\partial_x^p$;
$\mathcal T_p$ is exactly the diagonal change of normalization between the
two. Since $\partial_x^p$ is not shift-invariant, however, neither
$\partial_x^p$ nor $\mathcal T_p$ is a classical Rota--Sheffer delta or
umbral operator in the sense of \cite{RomanRota}: $\mathcal T_p$ realizes
the passage between the two admissible sequences, nothing more.
\end{remark}

\subsection{The transported product and the Ihrig--Ismail starring map}
\label{subsec:transmutation-product}

Having transported differentiation, it is natural to ask what
$\mathcal T_p$ does to multiplication. Declaring $\mathcal T_p$ an algebra
isomorphism forces a new product on $K[x]$, distinct from the ordinary
one, which turns out to be a classical object in disguise: the star
product associated with a polynomial sequence in the sense of Ihrig and
Ismail.

\begin{definition}\label{def:diamond-p}
The \emph{transported product} is defined as
\[
  \boxed{\ F\diamond_pG:=\mathcal T_p\bigl(\mathcal T_p^{-1}F\cdot\mathcal T_p^{-1}G\bigr),\ }
\]
so that $\mathcal T_p:(K[x],\cdot)\to(K[x],\diamond_p)$ is an algebra isomorphism.
\end{definition}

\begin{proposition}\label{prop:diamond-p-formula}
For $m,n\ge0$,
\[
  x^m\diamond_px^n=\frac{\binom{m+n}m}{\qbinom[p]{m+n}{m}}\,x^{m+n}.
\]
\end{proposition}
\begin{proof}
Since $\mathcal T_p^{-1}(x^k)=([k]_p!/k!)x^k$, the definition gives
$x^m\diamond_px^n=\frac{[m]_p![n]_p!}{m!n!}\frac{(m+n)!}{[m+n]_p!}x^{m+n}$,
which is the stated formula.
\end{proof}

\begin{example}
$x\diamond_px=\frac2{[2]_p}x^2$. With $\varpi_n:=\mathcal T_p(x^n)$, one gets
$\varpi_1\diamond_p\varpi_2=\varpi_3$: in the basis $(\varpi_n)$,
multiplication simply adds indices.
\end{example}

This identifies $\diamond_p$ as the Ihrig--Ismail star product
\cite{IhrigIsmail} associated with the sequence $\varpi_n:=\mathcal
T_p(x^n)$: a star product for $(p_n)_{n\ge0}$, $p_0=1$, $\deg p_n=n$, is
one satisfying $p_m*p_n=p_{m+n}$, and indeed
$\varpi_m\diamond_p\varpi_n=\mathcal T_p(x^{m+n})=\varpi_{m+n}$; the map
$x^n\mapsto\varpi_n$ is the corresponding starring map, realized here by
$\mathcal T_p$ itself.

\subsection{The transported coproduct and the bialgebra theorem}
\label{subsec:transmutation-coproduct}

The ordinary coproduct $\Delta(x)=x\otimes1+1\otimes x$, extended
multiplicatively, encodes the binomial expansion under $x\mapsto
x\otimes1+1\otimes x$:
$\Delta(x^n)=\sum_{k=0}^n\binom nkx^k\otimes x^{n-k}$.

\begin{definition}\label{def:Delta-tr}
The \emph{transported coproduct} is
\[
  \boxed{\ \Delta_p^{\mathrm{tr}}:=(\mathcal T_p\otimes\mathcal T_p)\,\Delta\,\mathcal T_p^{-1}.\ }
\]
\end{definition}

\begin{proposition}\label{prop:Delta-tr-formula}
For $n\ge0$,
$\Delta_p^{\mathrm{tr}}(x^n)=\sum_{k=0}^n\qbinom[p] nk\,x^k\otimes x^{n-k}$,
equivalently $\Delta_p^{\mathrm{tr}}(\varpi_n)=\sum_{k=0}^n\binom
nk\varpi_k\otimes\varpi_{n-k}$.
\end{proposition}
\begin{proof}
Using $\mathcal T_p^{-1}(x^n)=([n]_p!/n!)x^n$,
\[
  \Delta_p^{\mathrm{tr}}(x^n)
  =\frac{[n]_p!}{n!}\sum_{k=0}^n\binom nk\frac{k!}{[k]_p!}\frac{(n-k)!}{[n-k]_p!}x^k\otimes x^{n-k}
  =\sum_{k=0}^n\qbinom[p] nk\,x^k\otimes x^{n-k}.
\]
The transported-basis formula follows directly from
$\Delta_p^{\mathrm{tr}}(\varpi_n)=(\mathcal T_p\otimes\mathcal T_p)\Delta(x^n)$.
\end{proof}

\begin{remark}[Transported and braided coproducts]
\label{rem:transported-versus-braided}
The Gaussian-binomial formula in \cref{prop:Delta-tr-formula} does
not make $\Delta_p^{\mathrm{tr}}$ multiplicative for the ordinary
polynomial and tensor-product multiplications. Indeed,
\[
 \Delta_p^{\mathrm{tr}}(x^2)
 =x^2\otimes1+(1+p)x\otimes x+1\otimes x^2,
\]
whereas $(\Delta_p^{\mathrm{tr}}x)^2$ has middle coefficient $2$
under ordinary tensor-product multiplication. In the braided-line
construction of \cite{KempfMajid}, the tensor factors instead obey
\[
 (1\otimes x)(x\otimes1)=p(x\otimes1)(1\otimes x),
\]
which yields the Gaussian-binomial coefficients while retaining
the ordinary product in each copy of $K[x]$.
Here we use the usual tensor product of vector spaces and transport
both the product and the coproduct. The resulting bialgebra is
isomorphic to the classical polynomial bialgebra, as stated next.
This algebraic isomorphism does not imply preservation of
convergent power series; that question is addressed separately in
\cref{sec:power-series}.
\end{remark}

Package $K[x]$ as the bialgebra $H=(K[x],\mu,\eta,\Delta,\varepsilon)$,
with $\mu$ ordinary multiplication, $\eta(c)=c\cdot1$, and
$\varepsilon(F)=F(0)$. Transporting each structure map through $\mathcal
T_p$ in the appropriate tensor power gives
$\mu_p(F\otimes G):=F\diamond_pG$, $\Delta_p^{\mathrm{tr}}$ as above, and
$\eta_p=\eta$, $\varepsilon_p=\varepsilon$ since $\mathcal T_p$ fixes the
unit and the constant term.

\begin{theorem}\label{thm:transported-bialgebra}
$\mathcal T_p:(K[x],\mu,\eta,\Delta,\varepsilon)\to(K[x],\mu_p,\eta,\Delta_p^{\mathrm{tr}},\varepsilon)$
is an isomorphism of bialgebras.
\end{theorem}
\begin{proof}
Every defining identity — associativity of $\mu_p$, coassociativity of
$\Delta_p^{\mathrm{tr}}$, multiplicativity of the coproduct — is obtained
by conjugating the corresponding classical identity with $\mathcal
T_p^{\otimes\bullet}$; e.g.\ $\Delta(fg)=\Delta(f)\Delta(g)$ conjugated by
$\mathcal T_p\otimes\mathcal T_p$ gives
$\Delta_p^{\mathrm{tr}}(F\diamond_pG)=\Delta_p^{\mathrm{tr}}(F)\diamond_p^{\otimes}\Delta_p^{\mathrm{tr}}(G)$.
Only $\eta_p=\eta$ and $\varepsilon_p=\varepsilon$ need direct
verification, done above.
\end{proof}

\begin{remark}[Ordinary versus transported coproduct]
\label{rem:ordinary-vs-transported-coproduct}
Since $\mathcal T_p(x)=x$, $\Delta$ and $\Delta_p^{\mathrm{tr}}$ agree on
the generator but not beyond: already
$\Delta_p^{\mathrm{tr}}(x^2)=x^2\otimes1+[2]_px\otimes x+1\otimes x^2\ne\Delta(x^2)$
for $p\ne1$. By the Ihrig--Ismail criterion \cite{IhrigIsmail}, the two
coproducts coincide exactly when $(\varpi_n)$ is of ordinary binomial
type; here this already fails at $n=2$, since
$\varpi_2(x+y)=\frac2{[2]_p}(x+y)^2$ forces $4/[2]_p=2$, i.e.\ $p=1$. We
reserve $\Delta_p^{\mathrm{tr}}$ for the transported coproduct and do not
introduce a separate ``native Jackson coproduct.''
\end{remark}

\subsection{The anisotropic multivariable transmutation}
\label{subsec:transmutation-anisotropic}

We now assemble the one-variable transmutations coordinatewise on
$\Pcal=\R[x_0,\ldots,x_m]\otimes\Cl m$, with the fixed anisotropic
parameters $p_0=1/q$, $p_j=q$ ($j=1,\ldots,m$), and write Clifford
coefficients to the right, $x^\alpha A$.

\begin{definition}[Anisotropic transmutation]\label{def:anisotropic-transmutation}
For $\alpha=(\alpha_0,\ldots,\alpha_m)\in\N_0^{m+1}$, set
$$\tau_q(\alpha):=\prod_{\mu=0}^m\alpha_\mu!/[\alpha_\mu]_{p_\mu}!.$$ 
The
\emph{anisotropic transmutation} is
\[
  \boxed{\ \Tq(x^\alpha A):=\tau_q(\alpha)\,x^\alpha A,\qquad A\in\Cl m,\ }
\]
extended linearly; equivalently
$\Tq=\mathcal T_{1/q}^{(x_0)}\mathcal T_q^{(x_1)}\cdots\mathcal
T_q^{(x_m)}\otimes\operatorname{id}_{\Cl m}$.
\end{definition}

Since every $\tau_q(\alpha)\ne0$, $\Tq$ is a linear automorphism of
$\Pcal$, diagonal on the monomial-times-Clifford-number basis, preserving
each $\Pcal_n$ and fixing the Clifford constants; its inverse is
$\Tq^{-1}(x^\alpha A)=\tau_q(\alpha)^{-1}x^\alpha A$.

We also record the \emph{spatial restriction}
\[
  \boxed{\ \Tqunder(\underline x^{\underline\alpha}A):=
  \left(\prod_{j=1}^m\frac{\alpha_j!}{[\alpha_j]_q!}\right)\underline x^{\underline\alpha}A,\ }
\]
i.e.\ the same construction applied only to $\R[x_1,\ldots,x_m]\otimes\Cl
m$ with parameter $q$ throughout, leaving $x_0$ untouched (this is
exactly the operator needed for the conjugation identity
$\Tq\,\mathrm{CK}=\mathrm{CK}_q\,\Tqunder$ of \cref{sec:transmuted-CK}).

\begin{theorem}[Polynomial transmutation principle]\label{thm:polynomial-transmutation}
Let $A_\mu:=\partial_{x_\mu}^{p_\mu}$, and let $\Dq,\Dbarq,\Lq$ be built
from the $A_\mu$ exactly as $D,\overline D,\Delta_{m+1}$ are built from the
$\partial_{x_\mu}$. Then
\[
  \partial_{x_0}^{1/q}\Tq=\Tq\partial_{x_0},
  \qquad
  \partial_{x_j}^q\Tq=\Tq\partial_{x_j}\ (j=1,\ldots,m),
\]
\[
  \Dq\Tq=\Tq D,
  \qquad
  \Dbarq\Tq=\Tq\overline D,
  \qquad
  \Lq\Tq=\Tq\Delta_{m+1}:
\]
\[
\begin{tikzcd}[column sep=large]
\Pcal \arrow[r,"D"] \arrow[d,"\Tq"'] & \Pcal \arrow[d,"\Tq"] \\
\Pcal \arrow[r,"\Dq"'] & \Pcal
\end{tikzcd}
\qquad\text{and likewise for }\overline D/\Dbarq,\ \Delta_{m+1}/\Lq.
\]
Moreover $\Tq$ is the unique diagonal operator on $\Pcal$ fixing the
Clifford constants and satisfying $A_\mu\Tq=\Tq\partial_{x_\mu}$ for every
$\mu$ simultaneously.
\end{theorem}
\begin{proof}
The coordinate identities are \cref{thm:Tp-characterization} applied in the
$\mu$-th coordinate and tensored with $\operatorname{id}_{\Cl m}$, since
$\Tq$ acts diagonally and $\tau_q(\alpha)$ factors over $\mu$. The Dirac
identities follow by taking the same fixed left Clifford-linear
combinations, since $\Tq$ commutes with left multiplication by constant
Clifford coefficients; the Laplace identity follows by iterating. For
uniqueness, if $S(x^\alpha A)=c_\alpha x^\alpha A$ satisfies
$A_\mu S=S\partial_{x_\mu}$ for every $\mu$, comparing on $x^\alpha A$
gives $c_\alpha[\alpha_\mu]_{p_\mu}=\alpha_\mu c_{\alpha-e_\mu}$ whenever
$\alpha_\mu\ge1$; iterating over all coordinates yields
$c_\alpha=\tau_q(\alpha)$, independently of the reduction order.
\end{proof}

\begin{corollary}\label{cor:iterated-Laplacian-transport}
$\Lq^{\,s}\Tq=\Tq\,\Delta_{m+1}^{\,s}$ for every $s\in\N_0$.
\end{corollary}

\begin{corollary}[Homogeneous $q$-harmonic polynomials]
\label{cor:q-harmonic-transmutation}
For every $n\in\N_0$, let $\Hcal_{q,n}:=\ker\Lq\cap\Pcal_n$.
Then $\Hcal_{q,n}=\Tq(\Hcal_n)$.
\end{corollary}
\begin{proof}
This follows from $\Lq\Tq=\Tq\Delta_{m+1}$ and the invertibility
of $\Tq$ on each homogeneous degree.
\end{proof}

\subsection{The transported product on Clifford-valued polynomials}
\label{subsec:transmutation-clifford-product}

\begin{definition}\label{def:transported-product}
For monomials $x^\alpha A,x^\beta B\in\Pcal$,
\[
  \boxed{\ (x^\alpha A)\diamondq(x^\beta B)
  :=\Tq\bigl(\Tq^{-1}(x^\alpha A)\cdot\Tq^{-1}(x^\beta B)\bigr),\ }
\]
the product on the right being the ordinary product on $\Pcal$, extended
$\R$-bilinearly to all of $\Pcal$.
\end{definition}

From \cref{def:anisotropic-transmutation} and the one-variable
computation of \cref{prop:diamond-p-formula} applied coordinatewise, we obtain the following result.

\begin{lemma}\label{lem:transported-product}
For $\alpha,\beta\in\N_0^{m+1}$,
\[
  (x^\alpha A)\diamond_q(x^\beta B)
  =\frac{\tau_q(\alpha+\beta)}{\tau_q(\alpha)\tau_q(\beta)}\,x^{\alpha+\beta}AB
  =\left[\prod_{\mu=0}^m\frac{\binom{\alpha_\mu+\beta_\mu}{\alpha_\mu}}
  {\qbinom[p_\mu]{\alpha_\mu+\beta_\mu}{\alpha_\mu}}\right]x^{\alpha+\beta}AB.
\]
\end{lemma}

On the scalar polynomial algebra $\R[x_0,\ldots,x_m]$, let $\Delta$ be
the standard coproduct determined by
\(\Delta(x_\mu)=x_\mu\otimes1+1\otimes x_\mu\),
for \(\mu=0,\ldots,m\),
and set
\(\Delta_q^{\mathrm{tr}}=(\Tq\otimes\Tq)\Delta\Tq^{-1}\).

\begin{proposition}[Coordinatewise bialgebra transport]
\label{prop:anisotropic-bialgebra}
For every $\alpha\in\N_0^{m+1}$,
\[
  \Delta_q^{\mathrm{tr}}(x^\alpha)
  =
  \sum_{\beta\le\alpha}
  q^{-\beta_0(\alpha_0-\beta_0)}
  \left[\prod_{\mu=0}^m
  \qbinom{\alpha_\mu}{\beta_\mu}\right]
  x^\beta\otimes x^{\alpha-\beta}.
\]
Moreover,
\[
  \Tq:
  \bigl(\R[x_0,\ldots,x_m],\cdot,\Delta\bigr)
  \longrightarrow
  \bigl(\R[x_0,\ldots,x_m],\diamondq,
        \Delta_q^{\mathrm{tr}}\bigr)
\]
is an isomorphism of bialgebras, with the same unit and counit.
\end{proposition}

\begin{proof}
Both statements follow coordinatewise from
\cref{prop:Delta-tr-formula,thm:transported-bialgebra}, using
$\qbinom[1/q]{n}{k}=q^{-k(n-k)}\qbinom{n}{k}$.
\end{proof}

\subsection{Transported differential operators and the Weyl pair}
\label{subsec:transmutation-operators}

Since $A_\mu=\Tq\partial_{x_\mu}\Tq^{-1}$, transporting multiplication
by $x_\mu$ through the same map gives a pair satisfying the classical
Weyl commutator. For comparison, the creation and annihilation
operators of \cite{AltavillaBernsteinZimmermannFock} act on
\[
 z_q^n=\prod_{\ell=0}^{n-1}(x+\ii q^\ell y),\qquad z=x+\ii y,
\]
and their commutator satisfies $[a,a^\dagger]z_q^n=q^nz_q^n$.
The coordinate relation with $Z_{q,n}$ is given in
\cref{rem:Bqn-quarter-turn}. Here both operators in the Weyl pair
are conjugated through $\Tq$, so their commutator is the identity.
The native Jackson relation with ordinary multiplication is recalled
in \cref{rem:native-transmuted-Weyl}.

\begin{remark}[Leibniz rule for $\diamondq$]
Each $A_\mu$ is a derivation of $\diamondq$:
$$A_\mu(F\diamondq G)=(A_\mu F)\diamondq G+F\diamondq(A_\mu G),$$ obtained by
conjugating the ordinary Leibniz rule through $\Tq$.
\end{remark}

\begin{definition}[Transported creation operator]\label{def:transmuted-creation}
For $\mu=0,\ldots,m$, with $M_{x_\mu}F:=x_\mu F$,
\[
  \boxed{\ X_{\mu,q}:=\Tq\,M_{x_\mu}\,\Tq^{-1}.\ }
\]
\end{definition}

\begin{proposition}\label{prop:transmuted-creation}
$X_{\mu,q}F=x_\mu\diamond_qF$; explicitly,
\[
  X_{\mu,q}(x^\alpha A)=\frac{\alpha_\mu+1}{[\alpha_\mu+1]_{p_\mu}}\,x^{\alpha+e_\mu}A.
\]
\end{proposition}
\begin{proof}
Since $\Tq(x_\mu)=x_\mu$, $x_\mu\diamond_qF=\Tq(\Tq^{-1}(x_\mu)\Tq^{-1}F)
=\Tq M_{x_\mu}\Tq^{-1}F=X_{\mu,q}F$; apply the monomial formula for
$\diamond_q$ with $\beta=e_\mu$.
\end{proof}

Conjugating the classical commutation relations through $\Tq$ gives
$[A_\mu,A_\nu]=0$, $[X_{\mu,q},X_{\nu,q}]=0$, and, as announced above,
\[
  [A_\mu,X_{\nu,q}]=\delta_{\mu\nu}\,\Id.
\]

\begin{remark}[Native versus transported Weyl relation]
\label{rem:native-transmuted-Weyl}
Compare with the \emph{native} $q$-Weyl relation, obtained directly from
the twisted Leibniz rule of $A_\mu$ with respect to ordinary multiplication:
$A_\mu M_{x_\mu}-p_\mu M_{x_\mu}A_\mu=\Id$. The transported relation above
is exact; the native one is $p_\mu$-twisted. The two pictures thus give
opposite answers to the same question — whether the Weyl relation
deforms — depending on which side of $\Tq$ one asks it on.
\end{remark}
\subsection{Pure, Appell, and Hilbert/Fock normalizations}
\label{subsec:transmutation-normalizations}

The pure transmutation $\Tq$ gives exact conjugation regardless of degree.
It is often convenient to rescale it degree by degree, so that an ordinary
Appell lowering law with coefficient $n$ becomes its $q$-analogue with
coefficient $[n]_q$.

For a constant-coefficient classical operator $\Theta$ lowering degree by
one, set $\Theta_q:=\Tq\,\Theta\,\Tq^{-1}$. If a homogeneous sequence
$p_n\in\Pcal_n$ satisfies the ordinary Appell relation $\Theta p_n=np_{n-1}$,
define, on $\Pcal_n$,
\[
  \boxed{\ \mathcal U_{q,n}:=\frac{[n]_q!}{n!}\,\Tq\big|_{\Pcal_n},\ }
\]
and let $\Uq$ denote the corresponding degreewise operator.

\begin{example}\label{ex:basic-Appell-normalizations}
For a spatial coordinate $x_j$ ($j\ge1$), $p_n=x_j^n$, $\Theta=\partial_{x_j}$:
since $\Theta_q=\partial_{x_j}^q$ and $\mathcal U_{q,n}(x_j^n)=x_j^n$,
$\partial_{x_j}^q\mathcal U_{q,n}(x_j^n)=[n]_qx_j^{n-1}
=[n]_q\mathcal U_{q,n-1}(x_j^{n-1})$. For the distinguished direction,
$p_n=x_0^n$, $\Theta=\partial_{x_0}$: now $\Theta_q=\partial_{x_0}^{1/q}$
and $\mathcal U_{q,n}(x_0^n)=q^{\binom n2}x_0^n$ (by
\cref{lem:q-inverse-q-factorial}), giving again
$\partial_{x_0}^{1/q}\mathcal U_{q,n}(x_0^n)=[n]_q\mathcal
U_{q,n-1}(x_0^{n-1})$. Thus the same classical Appell law
$\Theta p_n=np_{n-1}$ becomes a $q$-Appell law with coefficient $[n]_q$ in
both directions, although the normalized polynomials differ because of the
anisotropic choice $p_0=1/q$, $p_j=q$.
\end{example}

\begin{proposition}[Appell lowering under transmutation]\label{prop:appell-transmutation}
For $n\ge1$, we have that
$$\Theta_q\,\mathcal U_{q,n}p_n=[n]_q\,\mathcal U_{q,n-1}p_{n-1}.$$
\end{proposition}
\begin{proof}
Using $\Theta_q\Tq=\Tq\Theta$,
$\Theta_q\mathcal U_{q,n}p_n=\frac{[n]_q!}{n!}\Tq(\Theta p_n)
=\frac{[n]_q!}{(n-1)!}\Tq(p_{n-1})=[n]_q\mathcal U_{q,n-1}p_{n-1}$.
\end{proof}

\begin{remark}[Exact conjugation versus Appell renormalization]
Although $\Uq$ is a linear automorphism of the graded polynomial space,
it does not conjugate $\Theta$ to $\Theta_q$ without a degree factor.
More precisely, on $\Pcal_n$ with $n\ge1$,
\[
  \bigl(\Uq\Theta\Uq^{-1}\bigr)\big|_{\Pcal_n}
  =\frac{n}{[n]_q}\,\Theta_q\big|_{\Pcal_n}.
\]
Thus exact degree-independent conjugation belongs to $\Tq$, whereas
$\Uq$ is the normalization that converts the Appell coefficient $n$
into $[n]_q$.
\end{remark}

By \cref{lem:q-inverse-q-factorial}, $\mathcal U_{q,n}(x_0^n)=q^{\binom
n2}x_0^n$ while $\mathcal U_{q,n}(x_j^n)=x_j^n$ for every spatial $x_j$:
the Appell normalization leaves pure spatial powers unchanged, while in
the distinguished direction it produces the factor $q^{\binom n2}$. In the
one-dimensional complex model of \cref{subsec:complex-model}, with $m=1$,
$e_1\leftrightarrow\ii$, $z=x_0+\ii r$, this gives
$\mathcal U_{q,n}(z^n)=Z_{q,n}(x_0,r)$: the complex $(1/q,q)$-powers arise
naturally from the Appell normalization of $z^n$.

\begin{remark}[Prior, unstructured use of $\Uq$]\label{rem:Uq-prior-use}
The degreewise rescaling $\Uq$ is not new to the present paper: it is
exactly the mechanism used, without being named or set inside any umbral
framework, in \cite{BernsteinAltavillaZimmermannConjugate} to pass from
ordinary harmonic polynomials to their $(1/q,q)$-harmonic counterparts,
and in \cite{AltavillaBernsteinZimmermannFock} to define the $q$-analytic
monomials $z_q^n$ underlying the $q$-Fock space. In both cases the
construction was carried out degree by degree, term by term, with no
reference to a transmutation $\Tq$ or to an umbral calculus behind it. One
outcome established there, which we will use again in
\cref{subsec:analytic-Appell}, is that this rescaling is analytically
harmless: it sends an absolutely convergent power series to an absolutely
convergent power series, with the same or a larger domain of convergence.
Identifying $\Uq$ as the Appell normalization of the pure transmutation
$\Tq$ is what allows this convergence property, and every other property
of $\Uq$, to be derived once and for all rather than checked case by case.
\end{remark}

\begin{remark}
A third, Hilbert-space normalization is given, on the complex Fock sector, by
\[
\ \mathcal W_q(z^n):=\sqrt{\frac{[n]_q!}{n!}}\,\Tq(z^n)
  \quad\Bigl(\text{equivalently }\mathcal
  W_q\bigl(z^n/\sqrt{n!}\bigr)=Z_{q,n}/\sqrt{[n]_q!}\Bigr).\ 
\]
This matches the classical and $q$-deformed orthonormal monomial bases and
is unitary for the corresponding Fock-space structures; it is used here
only for comparison, with no multivariate Clifford extension introduced.
\end{remark}

\begin{remark}[Three normalizations]\label{rem:three-normalizations}
The pure transmutation $\Tq$ gives exact, degree-independent conjugation
and determines the transported product, coproduct, and creation
operators. The Appell normalization $\Uq$ rescales each degree so that
ordinary Appell coefficients $n$ become $[n]_q$. The Hilbert/Fock
normalization $\mathcal W_q$ matches orthonormal bases in the complex Fock
sector. The three should not be identified with one another; their
analytic behavior is contrasted in \cref{subsec:power-series-examples}.
\end{remark}

\section{The \texorpdfstring{$q$}{q}-Cauchy--Kovalevskaya extension and homogeneous \texorpdfstring{$q$}{q}-monogenics}
\label{sec:transmuted-CK}

The classical CK extension of \cref{subsec:classical-CK-fueter} identifies
data on the hyperplane $x_0=0$ with monogenic functions in one further
variable. Rather than deforming this construction from scratch, we obtain
its anisotropic $q$-analogue by transporting $\CK$ through the polynomial
transmutation $\Tq$ of \cref{sec:transmutation}. This produces both the
explicit Jackson series and the initial-value theorem in one stroke, with
no further normalization. Everything in this section stays at the
polynomial level.

Jackson--Clifford CK extensions and homogeneous $q$-monogenic bases have
appeared before: Zimmermann, Bernstein, and Schneider build a $q$-CK
extension in the isotropic Jackson model and observe that the classical
Fueter variables remain $q$-monogenic \cite{ZimmermannBernsteinSchneider};
in discrete Clifford analysis, analogous CK extensions and Fueter bases
appear in \cite{DeRidderDeSchepperSommenCK,DeRidderDeSchepperSommenFueter}.
Our aim is to identify the present
anisotropic $(1/q,q)$ objects as exact transported images of the classical
theory, with an explicit $\diamondq$-symmetrization structure attached.

\subsection{Definition, exact conjugation, and the polynomial initial-value problem}
\label{subsec:qCK-definition}
We write
\[
  \Pcal(\R^m,\Cl m):=\R[\underline x]\otimes\Cl m=\bigoplus_{n\ge0}\Pcal_n^{\mathrm{sp}}
\]
for the algebra of all spatial Clifford-valued polynomials (any degree),
and $\Pcal(\R^{m+1},\Cl m):=\Pcal$ when we want to stress that both $x_0$
and $\underline x$ are present. Likewise, alongside $\Mcal_q:=\ker\Dq\cap\Pcal$
below, recall the classical monogenic module
\[
  \Mcal:=\ker D\cap\Pcal=\bigoplus_{n\in\mathbb{N}_0}\Mcal_n
\]
of \cref{sec:preliminaries}.
\begin{definition}\label{def:transmuted-CK}
For $g\in\Pcal(\R^m,\Cl m)$, the $q$-\emph{deformed Cauchy--Kovalevskaya
extension} of $g$ is
\[
  \boxed{\ \CKq[g](x_0,\underline x):=\sum_{r\ge0}\frac{(-x_0)^r}{[r]_{1/q}!}\,\Dulq^rg(\underline x).\ }
\]
\end{definition}

The sum in the previous definition terminates at $r=n$ when $g$ has total degree $n$, and $\CKq[g]$
is homogeneous of degree $n$ whenever $g$ is.
\begin{theorem}[Exact CK conjugation on polynomials]\label{thm:transmuted-CK}
On spatial Clifford-valued polynomials,
\[
  \Tq\circ\CK=\CKq\circ\Tqunder,
  \qquad
  \CKq=\Tq\circ\CK\circ\Tqunder^{-1}:
\]
\[
\begin{tikzcd}[column sep=large]
\Pcal(\R^m,\Cl m) \arrow[r,"\CK"] \arrow[d,"\Tqunder"'] & \Mcal \arrow[d,"\Tq"] \\
\Pcal(\R^m,\Cl m) \arrow[r,"\CKq"'] & \Mcal_q.
\end{tikzcd}
\]
\end{theorem}
\begin{proof}
Since the full transmutation is the tensor product of its $x_0$-part and
spatial part, $\Tq(x_0^kh(\underline x))=\frac{k!}{[k]_{1/q}!}x_0^k\Tqunder
h(\underline x)$, and $\Tqunder\Dul^k=\Dulq^k\Tqunder$. Applying $\Tq$
termwise to the classical CK series gives
\[
  \Tq\CK[g]=\sum_{k\ge0}\frac{(-1)^k}{k!}\Tq(x_0^k\Dul^kg)
  =\sum_{k\ge0}\frac{(-x_0)^k}{[k]_{1/q}!}\Dulq^k\Tqunder g
  =\CKq[\Tqunder g].
\]
The second identity follows since $\Tqunder$ is invertible.
\end{proof}

Set $$\boxed{\Mcal_q:=\ker\Dq\cap\Pcal,\qquad\Mcal_{q,n}:=\Mcal_q\cap\Pcal_n},$$
and
$\res_0F:=F(0,\underline x)$.

\begin{theorem}[$q$-CK theorem]\label{thm:q-CK-uniqueness}
For $g\in\Pcal(\R^m,\Cl m)$, $\CKq[g]$ is the unique polynomial solution of $\Dq
F=0$, $F(0,\underline x)=g(\underline x)$. Consequently
$\CKq:\Pcal(\R^m,\Cl m)\to\Mcal_q$ is a linear isomorphism with inverse
$\res_0$, restricting for every $n\ge0$ to an isomorphism
$\CKq:\Pcal_n^{\mathrm{sp}}\to\Mcal_{q,n}$.
\end{theorem}
\begin{proof}
By \cref{thm:transmuted-CK} and the Dirac intertwining,
$\Dq\CKq[g]=\Tq D\CK[\Tqunder^{-1}g]=0$, and restriction to $x_0=0$
removes the $x_0$-part of the transmutation, giving
$\CKq[g](0,\underline x)=g(\underline x)$. Conversely, if $F\in\Pcal$ satisfies the same conditions, $f:=\Tq^{-1}F$ is classically monogenic with initial
data $\Tqunder^{-1}g$, so $f=\CK[\Tqunder^{-1}g]$ by
\cref{thm:classical-CK}, i.e.\ $F=\CKq[g]$.
\end{proof}

Equivalently, writing $F=\sum_{k=0}^Nx_0^kf_k(\underline x)$, the condition
$\Dq F=0$ is the recurrence $[k+1]_{1/q}f_{k+1}=-\Dulq f_k$, which from
$f_0=g$ gives $f_k=(-1)^k[k]_{1/q}!^{-1}\Dulq^kg$, recovering
\cref{def:transmuted-CK}.

\begin{remark}
\label{rem:q-periodicity-uniqueness}
The uniqueness in \cref{thm:q-CK-uniqueness} is asserted in the
polynomial class. This qualification matters in Jackson calculus:
away from zero, the equation $\partial_x^q h=0$ means
$h(qx)=h(x)$ and admits nonconstant solutions, for example
\[
 h(x)=\sin\!\left(2\pi\frac{\log|x|}{\log q}\right),
 \qquad x\ne0.
\]
The same function satisfies $\partial_x^{1/q}h=0$.
Such functions are excluded from the polynomial and power-series
classes used here. Indeed, for $p\in\{q,q^{-1}\}$,
\[
 \partial_x^p\Bigl(\sum_{n\ge0}x^na_n\Bigr)=0
 \quad\Longrightarrow\quad
 [n]_p a_n=0\quad(n\ge1),
\]
so the kernel on formal power series consists precisely of constants.

For functions on a domain containing zero and stable under
$x\mapsto qx$, continuity at zero also forces a $q$-periodic
function to be constant, since $h(x)=h(q^nx)\to h(0)$.
Continuity of the Jackson difference quotient at zero alone
does not have this consequence.
The formal and analytic CK uniqueness results below are therefore
stated in their respective power-series classes, rather than
for arbitrary functions satisfying the Jackson equation.
\end{remark}

\begin{corollary}\label{cor:q-CK-derivative}
$\Dxoinvq\CKq=-\CKq\Dulq$, and more generally
$(\Dxoinvq)^r\CKq=(-1)^r\CKq\Dulq^r$ for every $r\ge0$.
\end{corollary}
\begin{proof}
Using $\partial_{x_0}\CK=-\CK\Dul$ and \cref{thm:transmuted-CK}, we have the following chain of equalities:
$\Dxoinvq\CKq=\Dxoinvq\Tq\CK\Tqunder^{-1}=-\Tq\CK\Dul\Tqunder^{-1}=-\CKq\Dulq$.
\end{proof}

\begin{remark}
$\CKq$ is a codimension-one extension, parametrizing all polynomial null
solutions of $\Dq$ by their hyperplane data at $x_0=0$; it must not be
confused with the generalized extension $\GCKq$ of \cref{sec:q-Fueter-Appell},
which starts from real-axis data and parametrizes a distinguished
rank-one-per-degree transported submodule of $q$-monogenic polynomials.
Because the coordinatewise Jackson transmutation does not preserve
ordinary rotational covariance, the word \emph{axial} on the transported
side will always be understood in this restricted sense, not in the
classical $O(m)$-invariant sense. Everything here is stated for
polynomials; the formal and analytic extensions are postponed to
\cref{sec:power-series}.
\end{remark}

\begin{example}[A first genuinely Clifford computation, $m=3$]
\label{ex:qCK-m3-first}
Let $m=3$ and write $Q:=|\underline x|^2=x_1^2+x_2^2+x_3^2$. Applying
\cref{def:transmuted-CK} directly to the two lowest-degree spatial data
$\underline x$ and $Q$ gives
\[
  \CKq[\underline x]=\underline x+3x_0,
  \qquad
  \CKq[Q]=Q-[2]_qx_0\underline x-3qx_0^2,
\]
where $[2]_q=1+q$. One checks directly that $\Dq\CKq[\underline x]=0$
and $\Dq\CKq[Q]=0$, and that both reduce to their classical counterparts
as $q\to1$.
\end{example}

\begin{theorem}\label{thm:Mqn-transport}
We have that
$\Mcal_{q,n}=\Tq(\Mcal_n)$.
\end{theorem}
\begin{proof}
$\Tq$ preserves homogeneity and $\Dq\Tq=\Tq D$; if $P\in\Mcal_n$ then
$\Dq\Tq P=\Tq DP=0$, so $\Tq P\in\Mcal_{q,n}$, and conversely
$D(\Tq^{-1}Q)=\Tq^{-1}\Dq Q=0$ for $Q\in\Mcal_{q,n}$.
\end{proof}

For $\alpha\in\N_0^m$, $|\alpha|=n$, recall the classical Fueter polynomial
$V_\alpha:=\CK(x^\alpha)\in\Mcal_n$ of \cref{thm:basis-monogenics}. Two
different $q$-analogues of $V_\alpha$ are natural, depending on which of
the two equal routes in the diagram below one rescales:
\[
\begin{tikzcd}[column sep=huge,row sep=large]
x^\alpha
  \arrow[r,"\CK"]
  \arrow[d,"\Tqunder"']
&
V_\alpha
  \arrow[d,"\Tq"]
\\
\Tqunder(x^\alpha)
  \arrow[r,"\CKq"']
&
V_{\alpha,q}^{\mathrm{tr}}
\end{tikzcd}
\qquad\text{versus}\qquad
x^\alpha\ \xmapsto{\ \CKq\ }\ V_{\alpha,q}.
\]
The square commutes by \cref{thm:transmuted-CK}: applying $\Tq$ to
$V_\alpha$ along the top-right path, or applying $\CKq$ to the rescaled
input $\Tqunder(x^\alpha)$ along the left-bottom path, give the same
polynomial. This is the \emph{pure transported} version,
\[
  V_{\alpha,q}^{\mathrm{tr}}:=\Tq(V_\alpha).
\]
The \emph{CK-normalized} $q$-analogue, by contrast, is obtained by feeding
the \emph{un}rescaled monomial $x^\alpha$ directly into $\CKq$:
\[
  V_{\alpha,q}:=\CKq(x^\alpha).
\]
Since $\Tqunder(x^\alpha)=\frac{\alpha!}{[\alpha]_q!}x^\alpha$
(with $[\alpha]_q!:=\prod_j[\alpha_j]_q!$), the two are proportional:
\[
  \boxed{\
  V_{\alpha,q}^{\mathrm{tr}}=\frac{\alpha!}{[\alpha]_q!}V_{\alpha,q},
  \qquad
  V_{\alpha,q}=\frac{[\alpha]_q!}{\alpha!}V_{\alpha,q}^{\mathrm{tr}}.\ }
\]

\begin{center}
\begin{tabular}{lll}
\toprule
& $V_{\alpha,q}^{\mathrm{tr}}$ (pure transported) & $V_{\alpha,q}$ (CK-normalized) \\
\midrule
definition & $\Tq(V_\alpha)$ & $\CKq(x^\alpha)$ \\
restriction at $x_0=0$ & $\dfrac{\alpha!}{[\alpha]_q!}\,x^\alpha$ & $x^\alpha$ \\
role & natural image of $\Tq$ & canonical basis of $\Mcal_{q,n}$ \\
\bottomrule
\end{tabular}
\end{center}

Only $V_{\alpha,q}$ restricts to the canonical monomial $x^\alpha$ itself
on the hyperplane $x_0=0$; this is why $V_{\alpha,q}$, not
$V_{\alpha,q}^{\mathrm{tr}}$, is the basis used as the canonical one
throughout the paper.

\begin{theorem}[Basis theorem for homogeneous $q$-monogenics]\label{thm:basis-q-monogenics}
For $n\ge0$, $\{V_{\alpha,q}:|\alpha|=n\}$ is a right $\Cl m$-basis of
$\Mcal_{q,n}$, with $\operatorname{rank}_{\Cl m}\Mcal_{q,n}=\binom{n+m-1}{m-1}$.
\end{theorem}
\begin{proof}
By \cref{thm:q-CK-uniqueness}, $\CKq$ restricts to an isomorphism
$\Pcal_n^{\mathrm{sp}}\to\Mcal_{q,n}$ with inverse $\res_0$; as in
\cref{lem:CK-right-linear}, $\CKq[gA]=\CKq[g]A$, so this isomorphism is
right $\Cl m$-linear and carries $\{x^\alpha\}$ to $\{V_{\alpha,q}\}$, with
the rank count of \cref{thm:basis-monogenics} applying verbatim.
\end{proof}

\subsection{Transported Fueter symmetrization}
\label{subsec:qCK-symmetrization}

Since $\alpha!/[\alpha]_q!=1$ for $|\alpha|=1$, $\Tq$ fixes every
degree-one monomial, so $\Tq(\zeta_j)=\zeta_j$; in particular
$\Dq\zeta_j=\Dq\Tq\zeta_j=\Tq D\zeta_j=0$, recovering
\cref{lem:fueter-variables-monogenic} directly.

Recall the transported product $\diamondq$, satisfying
$\Tq(FG)=\Tq(F)\diamondq\Tq(G)$, and hence, by associativity, its
iteration to any number of factors. For $\alpha\in\N_0^m$, $|\alpha|=n$, and
the reference list $(i_1,\ldots,i_n)$ of \cref{subsec:classical-CK-fueter}, set
\[
  \operatorname{Sym}_{\diamondq}(\zeta^\alpha)
  :=\frac1{n!}\sum_{\sigma\in S_n}\zeta_{i_{\sigma(1)}}\diamondq\cdots\diamondq\zeta_{i_{\sigma(n)}},
\]
with the same convention as before on repeated indices.

\begin{proposition}\label{prop:diamond-q-symmetrization}
It holds that

\[
  \operatorname{Sym}_{\diamondq}(\zeta^\alpha)=\Tq\bigl(\operatorname{Sym}(\zeta^\alpha)\bigr)=V_{\alpha,q}^{\mathrm{tr}},
  \qquad\text{hence}\qquad
  \boxed{\ V_{\alpha,q}=\frac{[\alpha]_q!}{\alpha!}\operatorname{Sym}_{\diamondq}(\zeta^\alpha).\ }
\]
\end{proposition}
\begin{proof}
Since $\Tq(FG)=\Tq(F)\diamondq\Tq(G)$ and $\Tq(\zeta_j)=\zeta_j$ for every
$j$, iterating over the $n$ factors of each summand gives
$\zeta_{i_{\sigma(1)}}\diamondq\cdots\diamondq\zeta_{i_{\sigma(n)}}
=\Tq(\zeta_{i_{\sigma(1)}}\cdots\zeta_{i_{\sigma(n)}})$ for every
$\sigma\in S_n$; averaging over $\sigma$ and using linearity of $\Tq$
gives $\operatorname{Sym}_{\diamondq}(\zeta^\alpha)
=\Tq(\operatorname{Sym}(\zeta^\alpha))=\Tq(V_\alpha)=V_{\alpha,q}^{\mathrm{tr}}$;
the boxed identity follows from the computations in the previous subsection.
\end{proof}

\begin{corollary}\label{cor:q-CK-multiindex-derivative}
For $\alpha\in\N_0^m$ and $j\in\{1,\ldots,m\}$ with $\alpha_j\ge1$,
$\partial_{x_j}^qV_{\alpha,q}=[\alpha_j]_qV_{\alpha-\varepsilon_j,q}$
(and $0$ if $\alpha_j=0$), where $\varepsilon_j$ is the $j$-th standard
basis vector of $\N_0^m$. Consequently,
\[
  \Dxoinvq V_{\alpha,q}=-\sum_{\substack{1\le j\le m\\\alpha_j\ge1}}[\alpha_j]_qV_{\alpha-\varepsilon_j,q}\,e_j.
\]
\end{corollary}
\begin{proof}
Coordinate Jackson derivatives commute with $\Dulq$ and hence with the
whole series defining $\CKq$, termwise in $x_0$, so
$\partial_{x_j}^qV_{\alpha,q}=\CKq(\partial_{x_j}^qx^\alpha)
=\CKq([\alpha_j]_qx^{\alpha-\varepsilon_j})=[\alpha_j]_qV_{\alpha-\varepsilon_j,q}$.
The second identity follows from \cref{cor:q-CK-derivative} and the right
$\Cl m$-linearity of $\CKq$.
\end{proof}

\subsection{Even/odd reduction and computational rules}
\label{subsec:qCK-computational}

Computing $V_{\alpha,q}$ from \cref{def:transmuted-CK} requires
differentiating $x^\alpha$ repeatedly by $\Dulq$. When some spatial
variable occurs with multiplicity greater than one, this is best organized
through the parity of $\Dulq^r$, which reduces to the \emph{spatial}
$q$-Laplacian
\[
  \Delta_q^{\mathrm{sp}}:=\sum_{j=1}^m(\partial_{x_j}^q)^2.
\]
This is not the full $q$-Laplacian $\Lq$ of \cref{sec:preliminaries}, but
only its spatial part: $\Lq=(\Dxoinvq)^2+\Delta_q^{\mathrm{sp}}$.

Since $\Dulq^2=-\Delta_q^{\mathrm{sp}}$, the next theorem treats even and odd iterates separately.

\begin{theorem}[Parity reduction for $\Dulq$]\label{thm:qCK-parity-reduction}
With the above notation,
$\Dulq^2=-\Delta_q^{\mathrm{sp}}$, and consequently, for every
$k\ge0$ and $\alpha\in\N_0^m$,
\[
  \Dulq^{2k}x^\alpha
  =(-1)^k\sum_{\substack{\beta\in\N_0^m\\|\beta|=k\\2\beta\le\alpha}}
  \frac{k!}{\beta!}\frac{[\alpha]_q!}{[\alpha-2\beta]_q!}\,x^{\alpha-2\beta},
\]
\[
  \Dulq^{2k+1}x^\alpha
  =(-1)^k\sum_{\substack{|\beta|=k\\2\beta\le\alpha}}
  \frac{k!}{\beta!}\sum_{\substack{1\le j\le m\\2\beta+\varepsilon_j\le\alpha}}
  \frac{[\alpha]_q!}{[\alpha-2\beta-\varepsilon_j]_q!}\,x^{\alpha-2\beta-\varepsilon_j}e_j.
\]
\end{theorem}
\begin{proof}
Since coordinate Jackson derivatives in distinct variables commute,
\[
  \Dulq^2=\sum_{j,\ell}e_je_\ell\partial_{x_j}^q\partial_{x_\ell}^q
  =-\sum_j(\partial_{x_j}^q)^2+\sum_{j<\ell}(e_je_\ell+e_\ell e_j)\partial_{x_j}^q\partial_{x_\ell}^q
  =-\Delta_q^{\mathrm{sp}},
\]
using $e_j^2=-1$ and $e_je_\ell+e_\ell e_j=0$ for $j\ne\ell$; iterating gives
$\Dulq^{2k}=(-1)^k(\Delta_q^{\mathrm{sp}})^k$ and
$\Dulq^{2k+1}=(-1)^k\Dulq(\Delta_q^{\mathrm{sp}})^k$.

For the even formula, expand $(\Delta_q^{\mathrm{sp}})^k
=\bigl(\sum_j(\partial_{x_j}^q)^2\bigr)^k$ via the multinomial theorem
over $\beta\in\N_0^m$, $|\beta|=k$, and use
$\prod_j(\partial_{x_j}^q)^{2\beta_j}x^\alpha
=\frac{[\alpha]_q!}{[\alpha-2\beta]_q!}x^{\alpha-2\beta}$, zero unless
$2\beta\le\alpha$.

For the odd formula, apply $\Dulq=\sum_je_j\partial_{x_j}^q$ to the even
case, using
$\partial_{x_j}^qx^{\alpha-2\beta}=[\alpha_j-2\beta_j]_qx^{\alpha-2\beta-\varepsilon_j}$,
which combines with the even-order factor to give
$[\alpha]_q!/[\alpha-2\beta-\varepsilon_j]_q!$.
\end{proof}

Substituting \cref{thm:qCK-parity-reduction} into the series of
\cref{def:transmuted-CK}, split into even and odd powers of $x_0$, gives
$V_{\alpha,q}$ fully expanded as a polynomial in $x_0$; the general
formula is not needed in the main text, and we only use it case by case
in the low-degree examples below.

Altogether, four routes to $V_{\alpha,q}$ are available, of equal
theoretical standing but very different practical cost.

\begin{center}
\begin{tabular}{@{}llp{6.5cm}@{}}
\toprule
\textbf{A.} Transported symmetric product
& $V_{\alpha,q}=\dfrac{[\alpha]_q!}{\alpha!}\operatorname{Sym}_{\diamondq}(\zeta^\alpha)$
 \\[1.5em]
\textbf{B.} Classical, then transmute
& $V_{\alpha,q}=\dfrac{[\alpha]_q!}{\alpha!}\Tq(V_\alpha)$
\\[1em]
\textbf{C.} Direct $q$-CK
& $V_{\alpha,q}=\displaystyle\sum_{r=0}^{|\alpha|}\frac{(-x_0)^r}{[r]_{1/q}!}\Dulq^rx^\alpha$
 \\[1em]
\textbf{D.} Even/odd $q$-Laplacian reduction
& via \cref{thm:qCK-parity-reduction}
\\
\bottomrule
\end{tabular}
\end{center}

\subsection{Explicit examples}
\label{subsec:qCK-examples}

\begin{example}\label{ex:q-CK-xj}
Fix $j\in\{1,\ldots,m\}$; since every polynomial below lies in the
commutative subalgebra $\R\oplus\R e_j\simeq\C$, one-coordinate $q$-CK
polynomials compare directly with the complex $q$-powers $Z_{q,k}$. For
$k=1$, $V_{e_j,q}=x_j-x_0e_j=\zeta_j$; for $k=2$,
\[
  V_{2e_j,q}=x_j^2-[2]_qx_0x_je_j-qx_0^2=(x_j-x_0e_j)(x_j-qx_0e_j),
\]
and in general, for $k\ge1$,
\[
  V_{ke_j,q}=\sum_{r=0}^k(-1)^rq^{\binom r2}\qbinom kr x_0^rx_j^{k-r}e_j^r
  =\prod_{\ell=0}^{k-1}\bigl(x_j-q^\ell x_0e_j\bigr).
\]
Identifying $e_j$ with $\ii$, since $Z_{q,k}(x_0,x_j)=\prod_{\ell=0}^{k-1}(q^\ell
x_0+e_jx_j)$ and $x_j-q^\ell x_0e_j=(-e_j)(q^\ell x_0+e_jx_j)$,
\[
  \boxed{\ V_{ke_j,q}(x_0,x_j)=(-e_j)^kZ_{q,k}(x_0,x_j).\ }
\]
E.g.\ for $k=3$,
$V_{3e_j,q}=x_j^3-[3]_qx_0x_j^2e_j-q[3]_qx_0^2x_j+q^3x_0^3e_j=(-e_j)^3Z_{q,3}(x_0,x_j)$,
and as $q\to1$, $V_{ke_j,q}\to(x_j-x_0e_j)^k=\zeta_j^k$, consistently with
$Z_{q,k}\to(x_0+e_jx_j)^k$.
\end{example}

\begin{example}\label{ex:q-CK-mixed}
For $j\ne k$,
\[
  V_{e_j+e_k,q}=x_jx_k-x_0(x_je_k+x_ke_j)
  =\tfrac12\bigl(\zeta_j\diamondq\zeta_k+\zeta_k\diamondq\zeta_j\bigr).
\]
This squarefree quadratic case is independent of $q$: the deformation
first appears at multiplicity greater than one. The individual products
$\zeta_j\diamondq\zeta_k$ and $\zeta_k\diamondq\zeta_j$ each carry a
$q$-dependent term proportional to $x_0^2e_je_k$, resp.\ $x_0^2e_ke_j$;
these cancel in the symmetrization because $e_je_k+e_ke_j=0$, so the
$q$-independence of $V_{e_j+e_k,q}$ is a property of the symmetrized sum,
not of its individual summands.
\end{example}

\begin{example}[The multi-index $\alpha=(2,3)$, and Strategy D at work]
\label{ex:q-CK-2-3}
We now illustrate Strategy D of \cref{subsec:qCK-computational} on a
multi-index with a repeated variable, and compare the result with
Strategies A and B.

Let $m=2$, $g=x_1^2x_2^3$. Repeated application of $\Dulq$ gives
\[
  \Dulq g=[2]_qx_1x_2^3e_1+[3]_qx_1^2x_2^2e_2,
  \qquad
  \Dulq^2g=-[2]_qx_2^3-[2]_q[3]_qx_1^2x_2,
\]
\[
  \Dulq^3g=-[2]_q^2[3]_qx_1x_2e_1-[2]_q[3]_q(x_1^2+x_2^2)e_2,
  \qquad
  \Dulq^4g=2[2]_q^2[3]_qx_2,
\]
\[
  \Dulq^5g=2[2]_q^2[3]_qe_2,
  \qquad
  \Dulq^6g=0,
\]
in agreement with \cref{thm:qCK-parity-reduction} for $k=0,1,2$.
Substituting into \cref{def:transmuted-CK} and using
$[r]_{1/q}!^{-1}=q^{r(r-1)/2}/[r]_q!$ gives
\[
  \boxed{
  \begin{aligned}
  V_{(2,3),q}
  ={}&x_1^2x_2^3-[2]_qx_0x_1x_2^3e_1-[3]_qx_0x_1^2x_2^2e_2
  -qx_0^2x_2^3-q[3]_qx_0^2x_1^2x_2\\
  &+q^3[2]_qx_0^3x_1x_2e_1+q^3x_0^3(x_1^2+x_2^2)e_2
  +\frac{2q^6[2]_q}{[4]_q}x_0^4x_2-\frac{2q^{10}[2]_q}{[4]_q[5]_q}x_0^5e_2.
  \end{aligned}}
\]
One checks directly that $\Dq V_{(2,3),q}=0$, and that $q\to1$ recovers
the classical $V_{(2,3)}$ of \cref{thm:CK-equals-sym}.

\emph{Cross-check against Strategy B.} Since
$\Tqunder(x_1^2x_2^3)=\frac{12}{[2]_q^2[3]_q}x_1^2x_2^3$,
\[
  \Tq(V_{(2,3)})=\frac{12}{[2]_q^2[3]_q}V_{(2,3),q}
  =\operatorname{Sym}_{\diamondq}(\zeta_1^2\zeta_2^3).
\]

\emph{Contrast with Strategy A.} Computing the right-hand side directly
would require expanding $\operatorname{Sym}_{\diamondq}(\zeta_1^2\zeta_2^3)$,
which already involves $5!=120$ summands (equivalently, the average of
the $\binom53=10$ distinct ordered words) — against the handful of terms
produced above via Strategy D. This is exactly the cost contrast
anticipated in \cref{subsec:qCK-computational}, and confirms D as the
method of choice once a variable repeats.

\emph{Reduction to one-variable blocks.} The relation with the
one-variable $q$-powers can be made explicit. Writing
$Z_{q,r}^{(j)}:=Z_{q,r}(x_0,x_j)$ (identifying $\ii$ with $e_j$) and using
$\zeta_j^{\diamond_qr}:=\Tq(\zeta_j^r)=\frac{r!}{[r]_q!}V_{re_j,q}$
together with \cref{ex:q-CK-xj},
\[
  \boxed{\ \zeta_j^{\diamond_qr}=\frac{r!}{[r]_q!}(-e_j)^rZ_{q,r}^{(j)}.\ }
\]
So every block of consecutive equal Fueter variables in the transported
symmetrization can be replaced by a single $q$-power $Z_{q,r}^{(j)}$: the
word $11222$, for instance, factors as
$\zeta_1^{\diamond_q2}\diamondq\zeta_2^{\diamond_q3}$, while an interlaced
word such as $12122$ collapses only its final block,
$\zeta_1\diamondq\zeta_2\diamondq\zeta_1\diamondq\zeta_2^{\diamond_q2}$.
Thus $V_{(2,3),q}$ is naturally a symmetrized $\diamond_q$-combination of
one-variable $q$-power blocks, not a single product
$Z_{q,2}^{(1)}Z_{q,3}^{(2)}$ — the obstruction being exactly the
interaction between the Clifford directions $e_1$ and $e_2$.
\end{example}

\section{The transported \texorpdfstring{$q$}{q}-Fueter--Sce and \texorpdfstring{$q$}{q}-Clifford--Appell theories}
\label{sec:q-Fueter-Appell}

\cref{sec:transmuted-CK} produced, in every degree $n$, a complete right
$\Cl m$-basis $\{V_{\alpha,q}:|\alpha|=n\}$ of the \emph{entire}
$q$-monogenic module $\Mcal_{q,n}$, parametrized by data on the whole
hyperplane $x_0=0$. This section studies a different, complementary
object: a \emph{single} distinguished $q$-monogenic polynomial
$P_{q,n}^{(m)}$ in each degree, parametrized by data on the real axis
alone. It is obtained by transporting the classical Fueter--Sce map and
the classical Clifford--Appell polynomials of
\cref{subsec:classical-axial-GCK-Appell} through the Appell normalization
$\Uq$ of \cref{subsec:transmutation-normalizations}. The exact operator
conjugation is supplied by $\Tq$, while $\Uq$ adds a degreewise Appell
renormalization: an ordinary lowering coefficient $n$ is thereby changed
into $[n]_q$. Consequently, homogeneous classical Fueter--Sce/Appell
identities transport systematically, with the degree factors converted
into $q$-factorials. What would otherwise be a long list of $q$-deformed
formulas to verify one by one becomes a single controlled translation.

Before introducing anything, we fix
the bookkeeping of which degreewise rescaling underlies which object in
\cref{tab:q-Fueter-dictionary}.

\begin{center}
\begin{tabular}{@{}lll@{}}
\toprule
Classical object & Role & $q$-analogue \\
\midrule
$x_0^n$ & real-axis basis & $\xi_{q,n}:=q^{\binom n2}x_0^n$ \\
$X^n$ & slice power & $C_{q,n}^{\mathrm{tr}}:=\Uq(X^n)$ \\
$\Cyl$ & real axis $\to$ slice/transported-slice module & $S_{q,m}^{\mathrm{tr}}$ \\
$P_n^{(m)}$ & Clifford--Appell polynomial & $P_{q,n}^{(m)}:=\Uq(P_n^{(m)})$ \\
$\GCK$ & real axis $\to$ axial/transported-axial module & $\GCKq$ \\
$\Delta_{m+1}^{(m-1)/2}$ & Fueter--Sce operator & $\Fq:=\Lq^{(m-1)/2}$ \\
$\gamma_m\partial_{x_0}^{m-1}$ & one-variable reduction & $\mathcal D_{q,m}:=\gamma_m(\Dxoinvq)^{m-1}$ \\
\bottomrule
\end{tabular}
\captionof{table}{Classical objects and their $q$-analogues used in this section.}
\label{tab:q-Fueter-dictionary}
\end{center}

Generic $q$-Appell sequences go back to Al-Salam \cite{AlSalam};
Clifford--Appell sequences and their Fueter-type connections are
classical, see \cite{PenaPena,DeMartinoDikiGuzmanGCK,DeMartinoDikiGuzmanAppell},
and nonclassical Fueter theorems also occur in discrete Clifford analysis
\cite{DeRidderSommenFueter}. We construct the transported Clifford--Appell
family and identify its exact interaction with both $q$-CK extensions and
with the transported Fueter--Sce operator.

\subsection{Transported slice powers and the \texorpdfstring{$q$}{q}-Clifford--Appell family}
\label{subsec:q-slice-Appell-family}

Recall from \cref{subsec:classical-axial-GCK-Appell} that classical
cylindrization sends the complex monomial $z^n$ to the paravector power
$X^n=(x_0+\underline x)^n$; this is the first
step of the classical Fueter--Sce construction, the second being
application of a power of the Laplacian. We now transport the first step
through $\Uq$. Recall $Z_{q,n}=\mathcal U_{q,n}(z^n)$ from
\cref{subsec:transmutation-normalizations}, and set
\[
  \Pcal_q^Z(\C;\Cl m):=\Span_{\Cl m}\{Z_{q,n}:n\ge0\},
\]
the right $\Cl m$-linear span of the complex $q$-powers, viewed as a
submodule of $(\Cl m\otimes_{\R}\C)[x_0,r]$. Here $'\ii'$ belongs to the
scalar complexification and commutes with Clifford coefficients.
The maps $\Cylq$ below and $\rho_q$ in
\cref{subsec:unified-diagram} are right $\Cl m$-linear maps defined on
the indicated bases; they are not asserted to be homomorphisms for
ordinary polynomial multiplication.

\begin{definition}\label{def:transmuted-q-cylindrization}
The \emph{transported $q$-cylindrization} of $Z_{q,n}$ is
\[
  \boxed{\ C_{q,n}^{\mathrm{tr}}:=\mathcal U_{q,n}(X^n)=\frac{[n]_q!}{n!}\Tq(X^n).\ }
\]
The corresponding right $\Cl m$-linear \emph{cylindrization map} is
\[
  \Cylq:\Pcal_q^Z(\C;\Cl m)\longrightarrow\Pcal(\R^{m+1},\Cl m),
  \qquad
  \Cylq(Z_{q,n}):=C_{q,n}^{\mathrm{tr}},
\]
with range $\SM_{q,\mathrm{pol}}^{\mathrm{tr}}:=\Span_{\Cl m}\{C_{q,n}^{\mathrm{tr}}:n\ge0\}$:
\[
\begin{tikzcd}[column sep=huge,row sep=large]
z^n
  \arrow[r,mapsto,"\Cyl"]
  \arrow[d,"\mathcal U_{q,n}"']
&
X^n
  \arrow[d,"\mathcal U_{q,n}"]
\\
Z_{q,n}
  \arrow[r,mapsto,"\Cylq"']
&
C_{q,n}^{\mathrm{tr}}.
\end{tikzcd}
\]
\end{definition}

Transporting the classical Clifford--Appell polynomials
$P_n^{(m)}$ of \cref{thm:classical-Clifford-Appell} the same way:

\begin{definition}\label{def:q-Clifford-Appell}
The \emph{$q$-Clifford--Appell polynomial of degree $n$} is
\[
  \boxed{\ P_{q,n}^{(m)}:=\mathcal U_{q,n}\bigl(P_n^{(m)}\bigr)=\frac{[n]_q!}{n!}\Tq\bigl(P_n^{(m)}\bigr).\ }
\]
The family $\{P_{q,n}^{(m)}\}_{n\ge0}$ is linearly independent, since each
$\mathcal U_{q,n}$ is invertible on $\Pcal_n$; its span, the
\emph{transported Clifford--Appell module},
\[
  \AM_{q,\mathrm{pol}}^{\mathrm{tr}}:=\Span_{\Cl m}\{P_{q,n}^{(m)}:n\ge0\}=\Uq(\AM_{\mathrm{pol}}),
\]
is the transport of the classical axial monogenic module.
\end{definition}

\begin{remark}[Transported versus ordinary axiality]
\label{rem:transported-axiality}
The notation $\AM_{q,\mathrm{pol}}^{\mathrm{tr}}$ records the transport of
the classical axial module; it does not assert ordinary rotational
covariance of its elements. In fact, the Cartesian transmutation
generally destroys $O(m)$-axiality. For example, as follows from
\cref{ex:q-Appell-low-degree}, when $m=3$,
\[
  P_{q,3}^{(3)}(0,\underline x)
  =-\frac15\sum_{j=1}^3e_jx_j^3
   -\frac{[3]_q}{15}\sum_{\substack{j,k=1\\j\ne k}}^3e_jx_jx_k^2.
\]
An ordinary axial vector-valued cubic would be a multiple of
$\underline x|\underline x|^2$ and would therefore have equal diagonal
and mixed coefficients. Here this happens only in the classical limit
$q=1$. Thus \emph{axial} below always means \emph{transported axial}
unless explicitly stated otherwise.
\end{remark}

Both $C_{q,n}^{\mathrm{tr}}$ and $P_{q,n}^{(m)}$ are built by applying the
\emph{same} operator $\Uq$ to a classical object; recalling
$\xi_{q,n}(x_0):=q^{\binom n2}x_0^n$ from \cref{tab:q-Fueter-dictionary},
this shared origin is exactly why they share the same restriction to the
real axis, established next.

\begin{proposition}\label{prop:q-slice-Appell}
$C_{q,n}^{\mathrm{tr}}$ is homogeneous of degree $n$, with
\[
  C_{q,n}^{\mathrm{tr}}(x_0,0)=\xi_{q,n}(x_0),
  \qquad
  \Dxoinvq C_{q,n}^{\mathrm{tr}}=[n]_qC_{q,n-1}^{\mathrm{tr}}\ (n\ge1),
  \qquad
  \lim_{q\to1^-}C_{q,n}^{\mathrm{tr}}=X^n.
\]
\end{proposition}
\begin{proof}
Homogeneity holds since $\Tq$ preserves each $\Pcal_n$. Using
$X(x_0,0)=x_0$ and \cref{lem:q-inverse-q-factorial},
\[
  C_{q,n}^{\mathrm{tr}}(x_0,0)=\frac{[n]_q!}{n!}\Tq(x_0^n)
  =\frac{[n]_q!}{[n]_{1/q}!}x_0^n=q^{\binom n2}x_0^n.
\]
Using $\partial_{x_0}X^n=nX^{n-1}$ and the coordinate intertwining,
$\Dxoinvq C_{q,n}^{\mathrm{tr}}=\frac{[n]_q!}{(n-1)!}\Tq(X^{n-1})=[n]_qC_{q,n-1}^{\mathrm{tr}}$.
The classical limit follows from $\mathcal U_{q,n}\to\Id$ on $\Pcal_n$.
\end{proof}

\begin{remark}\label{rem:transmuted-not-naive-slice}
In the complex model, $Z_{q,n}(x_0,r)=\prod_{\ell=0}^{n-1}(q^\ell x_0+\ii r)$
factors as a product. For $m>1$, $C_{q,n}^{\mathrm{tr}}$ is \emph{not} the
formal substitution $\ii r\mapsto\underline x$ into this product, since
$\Tqunder$ acts on the Cartesian multi-index of each spatial monomial
rather than on $\underline x$ as one scalar variable. The first
discrepancy occurs in degree three; see \cref{ex:q-Fueter-m3-n3}.
\end{remark}

\begin{theorem}[q-Clifford--Appell property]\label{thm:q-Clifford-Appell}
For every $n\ge0$, $\Dq P_{q,n}^{(m)}=0$, and for $n\ge1$,
\[
  \tfrac12\Dbarq P_{q,n}^{(m)}=\Dxoinvq P_{q,n}^{(m)}=-\Dulq P_{q,n}^{(m)}=[n]_qP_{q,n-1}^{(m)},
  \qquad
  P_{q,n}^{(m)}(x_0,0)=\xi_{q,n}(x_0).
\]
\end{theorem}
\begin{proof}
By intertwining, $\Dq P_{q,n}^{(m)}=\frac{[n]_q!}{n!}\Tq(DP_n^{(m)})=0$,
and $\partial_{x_0}P_n^{(m)}=\frac12\overline DP_n^{(m)}=nP_{n-1}^{(m)}$
transports to
$\Dxoinvq P_{q,n}^{(m)}=\frac{[n]_q!}{(n-1)!}\Tq(P_{n-1}^{(m)})=[n]_qP_{q,n-1}^{(m)}$,
with the same coefficient for $\frac12\Dbarq P_{q,n}^{(m)}$;
$\Dxoinvq P_{q,n}^{(m)}=-\Dulq P_{q,n}^{(m)}$ follows from
$\Dq P_{q,n}^{(m)}=0$. The real-axis value is
$\mathcal U_{q,n}(x_0^n)=q^{\binom n2}x_0^n=\xi_{q,n}(x_0)$ as in
\cref{prop:q-slice-Appell}.
\end{proof}

By \cref{thm:basis-q-monogenics}, $\{V_{\alpha,q}:|\alpha|=n\}$ is a full
basis of $\Mcal_{q,n}$, of rank $\binom{n+m-1}{m-1}$; $P_{q,n}^{(m)}$ is
not a competing classification of the same module, but a single
distinguished element of $\Mcal_{q,n}$ in every degree, so
\[
  \AM_{q,\mathrm{pol}}^{\mathrm{tr}}=\bigoplus_{n\ge0}P_{q,n}^{(m)}\Cl m\ \subseteq\ \Mcal_q:=\bigoplus_{n\ge0}\Mcal_{q,n}.
\]

The inclusion in each homogeneous degree $n\ge1$ is strict for $m>1$, since
 $\operatorname{rank}_{\Cl m}\Mcal_{q,n}=\binom{n+m-1}{m-1}>1$.
The rest of this section develops precisely this rank-one-per-degree
subtheory: $\GCKq$ (\cref{subsec:q-GCK}) parametrizes
$\AM_{q,\mathrm{pol}}^{\mathrm{tr}}$ by real-axis data, while the
codimension-one $\CKq$ of \cref{sec:transmuted-CK} parametrizes all of
$\Mcal_q$ by hyperplane data.

\subsection{Exact transmutation of the Fueter--Sce operator}
\label{subsec:q-Fueter}
Let $m\ge 3$ be odd and $s=(m-1)/2$ as in Section~\ref{subsec:classical-axial-GCK-Appell}, and put
$\Fq:=\Lq^{\,s}$. By Corollary~\ref{cor:iterated-Laplacian-transport},
$\Fq\Tq=\Tq\Delta_{m+1}^{\,s}$.

\begin{definition}\label{def:Ftq}
The \emph{polynomial transported $q$-Fueter map} is
\[
  \Ftq:=\Fq\circ\Cylq:\ \mathcal P^Z_q(\mathbb C;\Cl m)\longrightarrow
  \mathcal P(\R^{m+1},\Cl m).
\]
\end{definition}

\begin{theorem}[Transported $q$-Fueter--Sce formula]\label{thm:transmuted-q-Fueter}
For $n\ge0$, $\Fq C_{q,n}^{\mathrm{tr}}=\frac{[n]_q!}{n!}\Tq(\Delta_{m+1}^s X^n)$.
With $d:=n-m+1$, this vanishes for $n<m-1$, and for $n\ge m-1$,
\[
  \Fq C_{q,n}^{\mathrm{tr}}=\gamma_m\frac{[n]_q!}{[d]_q!}P_{q,d}^{(m)}
  =\gamma_m[m-1]_q!\qbinom{n}{m-1}P_{q,d}^{(m)}.
\]
\end{theorem}
\begin{proof}
$\Fq C_{q,n}^{\mathrm{tr}}=\frac{[n]_q!}{n!}\Fq\Tq(X^n)=\frac{[n]_q!}{n!}\Tq\Delta_{m+1}^s(X^n)$
by the transport relation. By \cref{thm:classical-Fueter-Sce},
$\Delta_{m+1}^s(X^n)=0$ for $n<m-1$, and $=\gamma_m(n!/d!)P_d^{(m)}$ for
$n\ge m-1$; substituting and using
$\Tq(P_d^{(m)})=\frac{d!}{[d]_q!}P_{q,d}^{(m)}$ from
\cref{def:q-Clifford-Appell} gives
$\Fq C_{q,n}^{\mathrm{tr}}=\gamma_m\frac{[n]_q!}{[d]_q!}P_{q,d}^{(m)}$; the
$q$-binomial form follows from $[n]_q!/[d]_q!=[m-1]_q!\qbinom{n}{m-1}$.
\end{proof}

This is exact conjugation, not merely a $q\to1$-consistent deformation:
every $q$-factorial arises from $\Uq$, and the dimensional constant
$\gamma_m$ is unchanged; the $q$-monogenicity of $\Fq C_{q,n}^{\mathrm{tr}}$
is already visible in the formula together with \cref{thm:q-Clifford-Appell}.

We illustrate the theorem in the lowest odd dimension $m=3$, where
$s=1$, $\Fq=\Lq$, and $\gamma_3=-2$. With $Q:=|\underline x|^2$ as in
\cref{ex:qCK-m3-first}, the transported cylindrizations of degree $\le3$ are
\[
  C_{q,0}^{\mathrm{tr}}=1,
  \qquad
  C_{q,1}^{\mathrm{tr}}=X,
  \qquad
  C_{q,2}^{\mathrm{tr}}=qx_0^2+[2]_qx_0\underline x-Q,
\]
\[
  C_{q,3}^{\mathrm{tr}}
  =q^3x_0^3+q[3]_qx_0^2\underline x-[3]_qx_0Q
  -\sum_{j=1}^3e_jx_j^3
  -\frac{[3]_q}3\sum_{\substack{j,k=1\\j\ne k}}^3e_jx_jx_k^2.
\]

\begin{example}\label{ex:q-Fueter-m3-n2}
Since $\gamma_3=-2$, the degree-two formula above satisfies
$\Lq C_{q,2}^{\mathrm{tr}}=-2[2]_q=\gamma_3[2]_q!\,P_{q,0}^{(3)}$, and
$\Lq C_{q,0}^{\mathrm{tr}}=\Lq C_{q,1}^{\mathrm{tr}}=0$, in agreement
with \cref{thm:transmuted-q-Fueter}: $C_{q,0}^{\mathrm{tr}}$ and
$C_{q,1}^{\mathrm{tr}}$ belong to $\ker(\Fq|_{\SM_{q,\mathrm{pol}}^{\mathrm{tr}}})$,
equivalently $Z_{q,0},Z_{q,1}\in\ker\Ftq$.
\end{example}

\begin{example}\label{ex:q-Fueter-m3-n3}
The degree-three cylindrization above differs from the \emph{naive}
one-vector $q$-power
$\prod_{\ell=0}^2(q^\ell x_0+\underline x)
=q^3x_0^3+q[3]_qx_0^2\underline x-[3]_qx_0Q+\underline x^3$,
obtained by the formal substitution $\ii r\mapsto\underline x$ in the
complex product formula of \cref{subsec:complex-model}. Since
$\underline x^3=-\sum_je_jx_j^3-\sum_{j\ne k}e_jx_jx_k^2$,
\[
  C_{q,3}^{\mathrm{tr}}-\prod_{\ell=0}^2(q^\ell x_0+\underline x)
  =\Bigl(1-\frac{[3]_q}3\Bigr)\sum_{\substack{j,k=1\\j\ne k}}^3e_jx_jx_k^2,
\]
where the difference vanishes as $q\to1^-$. To see its effect on
the Fueter image, put
\[
 N_{q,3}:=\prod_{\ell=0}^{2}(q^\ell x_0+\underline x),\qquad
 H:=\sum_{j\ne k}e_jx_jx_k^2,\qquad
 \delta_q:=1-\frac{[3]_q}{3}.
\]
The identity above reads $C_{q,3}^{\mathrm{tr}}-N_{q,3}=\delta_q H$.
In each summand of $H$ only the second derivative in $x_k$ survives.
For each $j$ there are two choices of $k$, whence
\[
 \Lq H=2[2]_q\underline x,\qquad
 \Dq\Lq H=-6[2]_q.
\]
By \cref{thm:transmuted-q-Fueter},
$\Lq C_{q,3}^{\mathrm{tr}}=-2[3]_q!(x_0+\tfrac13\underline x)$
is $q$-monogenic. Subtracting $\delta_q\Dq\Lq H$ gives
\[
 \boxed{\ \Dq\Lq N_{q,3}
     =6[2]_q\left(1-\frac{[3]_q}{3}\right)>0
       \qquad(0<q<1).\ }
\]
Thus direct substitution already fails the Fueter--Sce property in
degree three, whereas the transported cubic satisfies it.
\end{example}

\subsection{Generalized \texorpdfstring{$q$}{q}-CK extension and the two CK descriptions}
\label{subsec:q-GCK}

Set $\Pcal_q(\R):=\Span_{\Cl m}\{\xi_{q,n}:n\ge0\}$. This basis is itself
$q$-Appell, $\Dxoinvq\xi_{q,n}=[n]_q\xi_{q,n-1}$ ($n\ge1$), by
\cref{prop:appell-transmutation} applied to $\partial_{x_0}$ on the real
axis. Write $\mathcal U_q^{\R}$ for the one-variable Appell transmutation,
$\mathcal U_q^{\R}(x_0^n):=\xi_{q,n}$.

\begin{definition}\label{def:GCKq}
The \emph{generalized $q$-CK extension} is the right $\Cl m$-linear map
\[
  \boxed{\ \GCKq:=\mathcal U_q\circ\GCK\circ(\mathcal U_q^{\R})^{-1}:
  \Pcal_q(\R)\longrightarrow\AM_{q,\mathrm{pol}}^{\mathrm{tr}},
  \qquad
  \GCKq(\xi_{q,n}):=P_{q,n}^{(m)}.\ }
\]
\end{definition}

\[
\begin{tikzcd}[column sep=large]
\R[x_0]\otimes\Cl m \arrow[r,"\GCK"] \arrow[d,"\mathcal U_q^{\R}"'] & \AM_{\mathrm{pol}} \arrow[d,"\Uq"] \\
\Pcal_q(\R) \arrow[r,"\GCKq"'] & \AM_{q,\mathrm{pol}}^{\mathrm{tr}}.
\end{tikzcd}
\]

\begin{proposition}\label{prop:GCKq-isomorphism}
$\GCKq$ is an isomorphism of right $\Cl m$-modules onto
$\AM_{q,\mathrm{pol}}^{\mathrm{tr}}$; every $F\in\AM_{q,\mathrm{pol}}^{\mathrm{tr}}$
is the unique element with $F(x_0,0)=f(x_0)$ for its real-axis restriction
$f\in\Pcal_q(\R)$, i.e.\ $F=\GCKq[f]$, and
\[
  \tfrac12\Dbarq\GCKq[f]=\GCKq[\Dxoinvq f].
\]
\end{proposition}
\begin{proof}
$\mathcal U_q,\mathcal U_q^{\R}$ are invertible and $\GCK$ is an
isomorphism onto $\AM_{\mathrm{pol}}$ by
\cref{thm:classical-Clifford-Appell}, so $\GCKq$ is an isomorphism onto
$\Uq(\AM_{\mathrm{pol}})=\AM_{q,\mathrm{pol}}^{\mathrm{tr}}$. Any
$F=\sum_nP_{q,n}^{(m)}a_n$ has real-axis restriction
$\sum_n\xi_{q,n}(x_0)a_n$, determining all $a_n$ by linear independence of
$\{\xi_{q,n}\}$ — the stated bijection; this uniqueness is specific to
$\AM_{q,\mathrm{pol}}^{\mathrm{tr}}$, in contrast with
\cref{thm:q-CK-uniqueness}, where the natural uniqueness data for
\emph{all} of $\Mcal_q$ live on the hyperplane, not the real axis. The
intertwining identity holds on the basis,
$\frac12\Dbarq\GCKq[\xi_{q,n}]=[n]_qP_{q,n-1}^{(m)}=\GCKq[\Dxoinvq\xi_{q,n}]$,
and extends by linearity.
\end{proof}

\begin{remark}[Real-axis data do not characterize the Appell family]
\label{rem:q-Appell-nonuniqueness}
For $m>1$, the uniqueness in \cref{prop:GCKq-isomorphism} is specific
to the transported axial module. Indeed, set
\[
 Q_{q,n}(x_0,\underline x):=
 \prod_{\ell=0}^{n-1}(q^\ell x_0+e_1x_1),\qquad Q_{q,0}=1.
\]
These homogeneous polynomials depend only on $x_0,x_1$. Applying
\cref{prop:complex-q-powers} in the commutative subalgebra
$\Span_{\R}\{1,e_1\}$ gives, for $n\ge1$,
\[
 \Dxoinvq Q_{q,n}=[n]_qQ_{q,n-1},\qquad
 \partial_{x_1}^q Q_{q,n}=e_1[n]_qQ_{q,n-1}.
\]
Thus $D_qQ_{q,n}=0$, and the entire family satisfies the same
$q$-Appell law and real-axis normalization as $P_{q,n}^{(m)}$.
Nevertheless,
\[
 Q_{q,1}=x_0+e_1x_1\ne x_0+\frac1m\underline x=P_{q,1}^{(m)}.
\]
Consequently, these conditions alone do not determine the transported
Clifford--Appell family among all homogeneous $q$-monogenic families.
\end{remark}

For spatial homogeneous polynomials of degree $n$, set
$\underline{\mathcal U}_{q,n}:=\frac{[n]_q!}{n!}\Tqunder$, the spatial
counterpart of $\mathcal U_{q,n}$.

\begin{corollary}\label{cor:q-CK-Appell-conjugation}
$\mathcal U_{q,n}\circ\CK=\CKq\circ\underline{\mathcal U}_{q,n}$ on
spatial homogeneous polynomials of degree $n$.
\end{corollary}
\begin{proof}
Multiply \cref{thm:transmuted-CK} by $[n]_q!/n!$, using that classical CK
preserves homogeneity.
\end{proof}

Recall the classical Cartesian expansion {\cite{CacaoFalcaoMalonek,DeMartinoDikiGuzmanAppell}}
$P_n^{(m)}=\sum_{j=0}^n\binom nj c_j^{(m)}x_0^{n-j}\underline x^j$, with
$c_0^{(m)}=1$, $c_j^{(m)}=(j/\beta_j^{(m)})c_{j-1}^{(m)}$,
$\beta_j^{(m)}=j$ ($j$ even) or $m+j-1$ ($j$ odd).

\begin{theorem}\label{thm:q-Appell-Cartesian-formula}
For $n\ge0$,
\[
  P_{q,n}^{(m)}=\sum_{j=0}^nq^{\binom{n-j}2}\qbinom nj c_j^{(m)}x_0^{n-j}\underline{\mathcal U}_{q,j}(\underline x^j),
\]
so $P_{q,n}^{(m)}(0,\underline x)=c_n^{(m)}\underline{\mathcal U}_{q,n}(\underline x^n)$, and hence
\[
  \boxed{\ P_{q,n}^{(m)}=\GCKq[\xi_{q,n}]=\CKq\bigl[c_n^{(m)}\underline{\mathcal U}_{q,n}(\underline x^n)\bigr].\ }
\]
\end{theorem}
\begin{proof}
For $a+j=n$ and $h_j$ spatially homogeneous of degree $j$, a direct
computation with $\tau_q$ and
$1/[a]_{1/q}!=q^{\binom a2}/[a]_q!$ gives
$\mathcal U_{q,n}(x_0^ah_j)=q^{\binom a2}\frac{\qbinom nj}{\binom nj}x_0^a\underline{\mathcal U}_{q,j}(h_j)$;
applying this termwise to the classical expansion with $a=n-j$ gives the
displayed formula, and setting $x_0=0$ leaves only $j=n$. Finally
$\GCKq[\xi_{q,n}]=P_{q,n}^{(m)}$ by definition, and
$P_{q,n}^{(m)}$ is $q$-monogenic with hyperplane data
$c_n^{(m)}\underline{\mathcal U}_{q,n}(\underline x^n)$, so
\cref{thm:q-CK-uniqueness} identifies it with $\CKq$ of that data.
\end{proof}

This last identity is the bridge announced in \cref{tab:q-Fueter-dictionary}:
$\CKq$ (codimension-one, from the hyperplane) and $\GCKq$
(codimension-$m$, from the real axis) meet exactly on $P_{q,n}^{(m)}$ —
the same polynomial, seen through two different restrictions.

\subsection{The \texorpdfstring{$q$}{q}-Fueter--GCK--Appell reduction diagram}
\label{subsec:unified-diagram}

By \cref{prop:q-slice-Appell,thm:q-Clifford-Appell}, both
$C_{q,n}^{\mathrm{tr}}$ and $P_{q,n}^{(m)}$ restrict to
$\xi_{q,n}(x_0)=q^{\binom n2}x_0^n$ on the real axis. This shared
parametrization organizes
\cref{subsec:q-slice-Appell-family,subsec:q-Fueter,subsec:q-GCK} into a
single commutative square.

Let $\rho_q:\Pcal_q^Z(\C;\Cl m)\to\Pcal_q(\R)$, $\rho_q(Z_{q,n}):=\xi_{q,n}$,
be the coefficient identification matching the two bases termwise. Let
\[
  S_{q,m}^{\mathrm{tr}}:\Pcal_q(\R)\to\SM_{q,\mathrm{pol}}^{\mathrm{tr}},\qquad
  \xi_{q,n}\mapsto C_{q,n}^{\mathrm{tr}},
\]
be the transported slice extension, and
$\mathcal D_{q,m}:=\gamma_m(\Dxoinvq)^{m-1}$ (\cref{tab:q-Fueter-dictionary}).

\begin{theorem}[q-Fueter--GCK--Appell factorization]\label{thm:q-Fueter-GCK-factorization}
The following square of right $\Cl m$-linear maps commutes:
\[
\begin{tikzcd}[column sep=large,row sep=large]
\Pcal_q(\R)
  \arrow[r,"S_{q,m}^{\mathrm{tr}}"]
  \arrow[d,"\mathcal D_{q,m}"']
&
\SM_{q,\mathrm{pol}}^{\mathrm{tr}}
  \arrow[d,"\Fq"]
\\
\Pcal_q(\R)
  \arrow[r,"\GCKq"']
&
\AM_{q,\mathrm{pol}}^{\mathrm{tr}},
\end{tikzcd}
\qquad\text{i.e.}\qquad
\Fq\,S_{q,m}^{\mathrm{tr}}=\GCKq\,\mathcal D_{q,m}.
\]
\end{theorem}
\begin{proof}
By \cref{thm:transmuted-q-Fueter,def:GCKq}, both compositions send
$\xi_{q,n}$ to $\gamma_m([n]_q!/[d]_q!)P_{q,d}^{(m)}$, $d:=n-m+1$, for
$n\ge m-1$, and to $0$ for $n<m-1$, since $\Dxoinvq\xi_{q,n}=[n]_q\xi_{q,n-1}$
iterates to the same coefficient on both sides.
\end{proof}

Since $S_{q,m}^{\mathrm{tr}}$ is an isomorphism, the factorization is
equivalently
\[
  \boxed{\ \GCKq^{-1}\Fq S_{q,m}^{\mathrm{tr}}=\mathcal D_{q,m}.\ }
\]
This is the \emph{reduction principle}: once source and target are
identified with their real-axis data, the coefficient transformation is
governed entirely by the one-variable operator $\mathcal D_{q,m}$ —
reconstructing the actual polynomial in $\R^{m+1}$ is a separate step,
still performed by the dimension-dependent $\GCKq$, which retains the
full Clifford structure of the target.

\begin{remark}\label{rem:q-diagram-transmutation}
The square is the $(1/q,q)$-transmutation of the classical Fueter--GCK
factorization $\Delta_{m+1}^{(m-1)/2}\Cyl=\GCK\,\gamma_m\partial_{x_0}^{m-1}$
of \cref{thm:classical-Fueter-Sce}
\cite{DeMartinoDikiGuzmanGCK,DeMartinoDikiGuzmanAppell}: ordinary
factorials become $q$-factorials via $\Uq$, while $\gamma_m$ is unchanged
and no new $q$-constant appears.
\end{remark}

Combining with $\Cylq=S^{\mathrm{tr}}_{q,m}\rho_q$ gives the domain-level identity
\[
  \Ftq=\Fq\circ\Cylq=\GCKq\,\mathcal D_{q,m}\,\rho_q
\]
(see Definition~\ref{def:Ftq}), recording $q$-cylindrization, real-axis restriction, the transported
Fueter coefficient, and the generalized $q$-CK extension in one composition.

\subsection{Kernel, range, and the distinguished polynomial right inverse}
\label{subsec:q-Fueter-kernel-range}

Recall the polynomial transported $q$-Fueter map $\Ftq$ of Definition~\ref{def:Ftq}.

\begin{corollary}\label{cor:q-Fueter-kernel-range}
On $\Pcal_q^Z(\C;\Cl m)$,
\[
  \ker\Ftq=\Span_{\Cl m}\{Z_{q,0},\ldots,Z_{q,m-2}\},
  \qquad
  \operatorname{ran}\Ftq=\AM_{q,\mathrm{pol}}^{\mathrm{tr}},
\]
i.e.\ there is an exact sequence of right $\Cl m$-modules
\[
  0\to\Span_{\Cl m}\{Z_{q,0},\ldots,Z_{q,m-2}\}\to\Pcal_q^Z(\C;\Cl m)\xrightarrow{\Ftq}\AM_{q,\mathrm{pol}}^{\mathrm{tr}}\to0.
\]
\end{corollary}
\begin{proof}
Since $\rho_q$ is an isomorphism, it suffices to compute kernel and range
of $\mathcal D_{q,m}$ on $\Pcal_q(\R)$ and transport through $\GCKq$, via
$\Ftq=\GCKq\mathcal D_{q,m}\rho_q$. Iterating
$\Dxoinvq\xi_{q,n}=[n]_q\xi_{q,n-1}$ exactly $m-1$ times gives
$\mathcal D_{q,m}\xi_{q,n}=0$ for $n<m-1$ and
$\mathcal D_{q,m}\xi_{q,n}=\gamma_m([n]_q!/[d]_q!)\xi_{q,d}$ ($d=n-m+1$)
for $n\ge m-1$, all nonzero for $0<q<1$, giving
$\ker\mathcal D_{q,m}=\Span_{\Cl m}\{\xi_{q,0},\ldots,\xi_{q,m-2}\}$.
Surjectivity of $\mathcal D_{q,m}$ follows from
$\xi_{q,d}=\mathcal D_{q,m}\bigl[\frac{[d]_q!}{\gamma_m[d+m-1]_q!}\xi_{q,d+m-1}\bigr]$.
Transporting the kernel by $\rho_q^{-1}$ and the range by $\GCKq$ gives
the stated result.
\end{proof}

Let $I_q$ be the Jackson antiderivative on the $q$-power basis with zero
constant term, $I_qZ_{q,d}:=\frac1{[d+1]_q}Z_{q,d+1}$, so
$I_q^{m-1}Z_{q,d}=\frac{[d]_q!}{[d+m-1]_q!}Z_{q,d+m-1}$; and let
$J_q:\AM_{q,\mathrm{pol}}^{\mathrm{tr}}\to\Pcal_q^Z(\C;\Cl m)$,
$J_q(P_{q,d}^{(m)}):=Z_{q,d}$, be the basis identification.

\begin{proposition}\label{prop:q-Fueter-right-inverse}
$\mathcal R_{q,m}:=\gamma_m^{-1}I_q^{m-1}J_q$ is a right inverse of
$\Ftq$: $\Ftq\mathcal R_{q,m}=\Id$, with
\[
  \mathcal R_{q,m}(P_{q,d}^{(m)})=\frac{[d]_q!}{\gamma_m[d+m-1]_q!}Z_{q,d+m-1}.
\]
\end{proposition}
\begin{proof}
$\mathcal R_{q,m}(P_{q,d}^{(m)})=\gamma_m^{-1}I_q^{m-1}(Z_{q,d})
=\frac{[d]_q!}{\gamma_m[d+m-1]_q!}Z_{q,d+m-1}$; applying
\cref{thm:transmuted-q-Fueter} with $n=d+m-1$ gives
$\Ftq\mathcal R_{q,m}(P_{q,d}^{(m)})=P_{q,d}^{(m)}$.
\end{proof}

$\mathcal R_{q,m}$ is defined on $\AM_{q,\mathrm{pol}}^{\mathrm{tr}}$
(basis $\{P_{q,d}^{(m)}\}$), while $I_q$ acts on $\Pcal_q^Z(\C;\Cl m)$
(basis $\{Z_{q,d}\}$); after the coefficient identification
$P_{q,d}^{(m)}\leftrightarrow Z_{q,d}$, $\mathcal R_{q,m}$ is represented
by $\gamma_m^{-1}I_q^{m-1}$, and selects, within each fibre of $\Ftq$ over
$P_{q,d}^{(m)}$, the unique preimage with no component in
$\ker\Ftq=\Span_{\Cl m}\{Z_{q,0},\ldots,Z_{q,m-2}\}$. We call
$\mathcal R_{q,m}$ the \emph{distinguished right inverse} determined by
the $q$-power splitting: canonical relative to this normalization, not in
an absolute sense.

We conclude with an explicit example and remark.

\begin{example}\label{ex:q-Appell-low-degree}
For arbitrary $m$,
\[
  P_{q,0}^{(m)}=1,
  \qquad
  P_{q,1}^{(m)}=x_0+\frac1m\underline x,
  \qquad
  P_{q,2}^{(m)}=qx_0^2+\frac{[2]_q}mx_0\underline x+\frac1m\underline x^2,
\]
and, first exhibiting the Cartesian anisotropy of
\cref{rem:transmuted-not-naive-slice},
\[
  P_{q,3}^{(m)}=q^3x_0^3+\frac{q[3]_q}mx_0^2\underline x+\frac{[3]_q}mx_0\underline x^2
  +\frac3{m(m+2)}\underline{\mathcal U}_{q,3}(\underline x^3).
\]
Their real-axis restrictions are $1,x_0,qx_0^2,q^3x_0^3$, agreeing with $\xi_{q,n}$.
\end{example}

Specializing to $m=3$ makes the Pochhammer coefficients $c_j^{(m)}$ of
\cref{thm:q-Appell-Cartesian-formula} completely explicit:
\[
  P_{q,0}^{(3)}=1,
  \qquad
  P_{q,1}^{(3)}=x_0+\frac13\underline x,
  \qquad
  P_{q,2}^{(3)}=qx_0^2+\frac{[2]_q}3x_0\underline x-\frac13Q,
\]
\[
  P_{q,3}^{(3)}=q^3x_0^3+\frac{q[3]_q}3x_0^2\underline x-\frac{[3]_q}3x_0Q
  -\frac15\sum_{j=1}^3e_jx_j^3
  -\frac{[3]_q}{15}\sum_{\substack{j,k=1\\j\ne k}}^3e_jx_jx_k^2,
\]
with $Q=|\underline x|^2$ as in \cref{ex:qCK-m3-first}.

\begin{example}\label{ex:q-Appell-m3}
The polynomials above satisfy
\[
  \tfrac12\Dbarq P_{q,1}^{(3)}=1,
  \qquad
  \tfrac12\Dbarq P_{q,2}^{(3)}=[2]_qP_{q,1}^{(3)},
  \qquad
  \tfrac12\Dbarq P_{q,3}^{(3)}=[3]_qP_{q,2}^{(3)},
\]
exactly as predicted by \cref{thm:q-Clifford-Appell}. Combined with
\cref{ex:q-Fueter-m3-n2,ex:q-Fueter-m3-n3}, and since $\gamma_3=-2$, the
Fueter images in this dimension satisfy
$\Lq C_{q,n}^{\mathrm{tr}}=-2\frac{[n]_q!}{[n-2]_q!}P_{q,n-2}^{(3)}$ for
$n\ge2$, and vanish for $n=0,1$.
\end{example}

\begin{remark}\label{rem:q-Appell-classical-limit}
As $q\to1^-$, on each fixed degree,
\[
  C_{q,n}^{\mathrm{tr}}\to X^n,
  \quad
  P_{q,n}^{(m)}\to P_n^{(m)},
  \quad
  \xi_{q,n}\to x_0^n,
  \quad
  \GCKq\to\GCK,\]
\[  \mathcal D_{q,m}\to\gamma_m\partial_{x_0}^{m-1},
  \quad
  S_{q,m}^{\mathrm{tr}}\to\Cyl,
  \quad
  \Fq\to\Delta_{m+1}^{(m-1)/2},
\]
since every limit reduces to $\mathcal U_{q,n}\to\Id$ on $\Pcal_n$: the
commutative square of \cref{thm:q-Fueter-GCK-factorization} converges
degreewise to the classical Fueter--GCK diagram of
\cref{thm:classical-Fueter-Sce}.
\end{remark}

\section{Power series and analytic extensions}
\label{sec:power-series}

The analytic extensions considered here are related in spirit to
the extension of umbral and Sheffer operators to spaces of entire
functions \cite{GrabinerUmbral,FinkelshteinEtAlSheffer}, but they
require estimates adapted to the present Jackson calculus.
The Jackson derivatives are not invariant under ordinary
translations, so the classical theory of shift-invariant delta
operators does not apply directly.
Moreover, our initial series may have finite coefficient radius,
and the distinction between the parameters $1/q$ and $q$ leads
to different convergence properties in the distinguished and
spatial variables.
We therefore separate formal conjugation from convergence
preservation, and establish the cylindrical domains of the
extension formulas by explicit coefficient estimates.

The polynomial theory of
\cref{sec:transmutation,sec:transmuted-CK,sec:q-Fueter-Appell} extends to
power series, but the three transmutation levels introduced there behave
very differently once convergence enters the picture. It is essential to
keep the following three statements apart throughout this section.

\begin{center}
\small
\begin{tabular}{@{}p{2.7cm}p{4.5cm}p{4.3cm}@{}}
\toprule
Level & Behavior & Where \\
\midrule
(1) Formal: $\widehat{\Tq}$
& Exact conjugation, coefficientwise on $\Cl m[[x_0,\ldots,x_m]]$, no
convergence hypothesis
& \cref{subsec:formal-transmutation} \\[0.8em]
(2) Analytic: $\widehat{\Uq}$
& Coefficientwise contraction; preserves absolute and normal convergence
& \cref{subsec:analytic-Appell,subsec:analytic-q-Appell-GCK,subsec:analytic-q-Fueter-GCK} \\[0.8em]
(3) Special convergent series
& $q$-power, Clifford--Appell, Fueter--GCK series, and the codimension-one
analytic $q$-CK extension, established directly, \emph{not} deduced
from $\Tq$
& \cref{subsec:analytic-q-CK,subsec:complex-q-power-series,subsec:analytic-q-Appell-GCK,subsec:analytic-q-Fueter-GCK} \\
\bottomrule
\end{tabular}
\end{center}

We use the coefficient $\ell^1$-norm fixed in the preliminaries.

\subsection{Formal completions of the transmutation and the formal \texorpdfstring{$q$}{q}-CK extension}
\label{subsec:formal-transmutation}

Let $\Cl m[[x_0,\ldots,x_m]]$ denote the algebra of formal Clifford-valued
power series, with the $\mathfrak m$-adic topology of the graded ideal
$\mathfrak m=(x_0,\ldots,x_m)$: a basic system of neighborhoods of $0$ is
given by the subspaces $\mathfrak m^N$ of series with only terms of total
degree $\ge N$. We abbreviate $\Cl m[[x]]:=\Cl m[[x_0,\ldots,x_m]]$.

\begin{definition}\label{def:formal-transmutation}
The \emph{formal transmutation} acts coefficientwise:
\[
  \boxed{\ \widehat{\Tq}\Bigl(\sum_\alpha x^\alpha a_\alpha\Bigr)
  :=\sum_\alpha\tau_q(\alpha)\,x^\alpha a_\alpha,\ }
\]
with $\tau_q(\alpha)$ as in \cref{def:anisotropic-transmutation}.
\end{definition}

\begin{proposition}\label{prop:formal-transmutation}
$\widehat{\Tq}$ is a linear automorphism of $\Cl m[[x]]$, continuous
together with its inverse for the $\mathfrak m$-adic topology, but
\emph{not} an algebra automorphism of the ordinary formal product. The
coordinate intertwinings
\[
  \Dxoinvq\widehat{\Tq}=\widehat{\Tq}\partial_{x_0},
  \qquad
  \partial_{x_j}^q\widehat{\Tq}=\widehat{\Tq}\partial_{x_j}\ (j=1,\ldots,m),
\]
hold coefficientwise, with consequences
$\Dq\widehat{\Tq}=\widehat{\Tq}D$, $\Dbarq\widehat{\Tq}=\widehat{\Tq}\overline D$,
$\Lq\widehat{\Tq}=\widehat{\Tq}\Delta_{m+1}$. Extending $\diamondq$
coefficientwise by $F\diamondq G:=\widehat{\Tq}(\widehat{\Tq}^{-1}F\,\widehat{\Tq}^{-1}G)$
turns $\widehat{\Tq}$, tautologically, into an algebra isomorphism onto
$(\Cl m[[x]],\diamondq)$.
\end{proposition}
\begin{proof}
Every $\tau_q(\alpha)$ is a nonzero real number, so $\widehat{\Tq}$ is a
bijection with diagonal inverse $\tau_q(\alpha)^{-1}$; both send
$\mathfrak m^N$ into itself, preserving total degree termwise, hence both
are continuous. It is not an algebra automorphism for the ordinary
product because $\tau_q(\alpha)\tau_q(\beta)\ne\tau_q(\alpha+\beta)$ in
general (\cref{lem:transported-product} with $A=B=1$). The coordinate
intertwinings follow from
$\tau_q(\alpha)[\alpha_\mu]_{p_\mu}=\alpha_\mu\tau_q(\alpha-e_\mu)$ as in
\cref{thm:polynomial-transmutation}; since each coefficient of a formal
derivative depends on only finitely many input coefficients, no
convergence issue arises. The Dirac and Laplace identities follow by the
same fixed Clifford-linear combinations as in the polynomial case, and
the factorization of $\diamondq$ is immediate from its definition.
\end{proof}

\begin{remark}
By \cref{lem:transported-product}, $x^\alpha\diamondq x^\beta
=c_{\alpha,\beta}x^{\alpha+\beta}$ with
$c_{\alpha,\beta}=\tau_q(\alpha+\beta)/(\tau_q(\alpha)\tau_q(\beta))$ a
scalar, so the coefficient of $x^\gamma$ in $F\diamondq G$ is the
\emph{finite} sum $\sum_{\alpha+\beta=\gamma}c_{\alpha,\beta}a_\alpha
b_\beta$: $\diamondq$ extends to $\Cl m[[x]]$ purely formally, as a
coefficientwise finite convolution, with no convergence hypothesis on
$F,G$.
\end{remark}

We record the formal completion of $\CKq$, needed below.

\begin{proposition}\label{prop:formal-q-CK-extension}
For $g\in\Cl m[[x_1,\ldots,x_m]]$,
\[
  \widehat{\CKq}[g]:=\sum_{r\ge0}\frac{(-x_0)^r}{[r]_{1/q}!}\Dulq^rg\ \in\ \Cl m[[x]]
\]
satisfies $\Dq\widehat{\CKq}[g]=0$, $\widehat{\CKq}[g](0,\underline x)=g$,
is the unique formal solution of this initial-value problem, and
\[
  \widehat{\Tq}\circ\CK=\widehat{\CKq}\circ\widehat{\Tqunder}:
\]
\[
\begin{tikzcd}[column sep=large]
\Cl m[[\underline x]] \arrow[r,"\CK"] \arrow[d,"\widehat{\Tqunder}"'] & \Cl m[[x]]\cap\ker D \arrow[d,"\widehat{\Tq}"] \\
\Cl m[[\underline x]] \arrow[r,"\widehat{\CKq}"'] & \Cl m[[x]]\cap\ker\Dq.
\end{tikzcd}
\]
This is exactly \cref{thm:transmuted-CK}, lifted degree by degree to
formal power series.
\end{proposition}
\begin{proof}
Write $g=\sum_ng_n$, $g_n$ spatially homogeneous of degree $n$. Since
$\Dulq^rg_n=0$ for $r>n$, the contribution of $g_n$ is the finite
polynomial $\CKq[g_n]$, so $\widehat{\CKq}[g]=\sum_n\CKq[g_n]$ is well
defined in the adic completion. The polynomial identities
$\Dq\CKq[g_n]=0$, $\CKq[g_n](0,\underline x)=g_n$, and
$\Tq\CK[g_n]=\CKq[\Tqunder g_n]$ pass degree by degree to the formal
completion, giving the first two assertions and the conjugation formula.

For uniqueness, let $F=\sum_rx_0^rf_r(\underline x)\in\Cl m[[x]]$ satisfy
$\Dq F=0$, $f_0=g$. Comparing coefficients of $x_0^r$ gives
$[r+1]_{1/q}f_{r+1}=-\Dulq f_r$; since every $[r+1]_{1/q}\ne0$, this
recursion determines all $f_r=(-1)^r[r]_{1/q}!^{-1}\Dulq^rg$ uniquely, so
$F=\widehat{\CKq}[g]$.
\end{proof}

The formal statements above hold for \emph{every} formal series, with no
control on how $\widehat{\Tq}$ affects convergence. In fact no such
control is possible in general: $\widehat{\Tq}$ can turn a convergent
series into a divergent one in the spatial directions, while remaining
harmless — even regularizing — in the distinguished direction.

\begin{example}\label{ex:pure-transmutation-geometric}
Consider the geometric series in a single
spatial variable, $f(x_1)=\dfrac1{1-x_1}=\sum_{n\ge0}x_1^n$, absolutely
convergent for $|x_1|<1$. Since $\widehat{\Tq}$ acts on $x_1$ with
parameter $p_1=q$ (\cref{def:anisotropic-transmutation}), it sends this
series to
\[
  \widehat{\Tq}f=\sum_{n\ge0}\frac{n!}{[n]_q!}\,x_1^n.
\]
The ratio of consecutive coefficients is
\[
  \frac{(n+1)!/[n+1]_q!}{n!/[n]_q!}=\frac{n+1}{[n+1]_q}
  =\frac{(n+1)(1-q)}{1-q^{n+1}}\xrightarrow[n\to\infty]{}\infty,
\]
since $[n+1]_q\to1/(1-q)$ stays bounded while $n+1\to\infty$: the
coefficients grow essentially like $n!$, and the transported series has
radius of convergence \emph{zero}. Thus $\widehat{\Tq}$ maps a series of radius $1$ to a series of radius $0.$

Now transmute the very same monomials $x_0^n$ in the distinguished
direction, where $\widehat{\Tq}$ acts with parameter $p_0=1/q$ instead:
\[
  \widehat{\Tq}\Bigl(\sum_{n\ge0}x_0^n\Bigr)=\sum_{n\ge0}\frac{n!}{[n]_{1/q}!}x_0^n
  =\sum_{n\ge0}q^{\binom n2}\frac{n!}{[n]_q!}x_0^n,
\]
using \cref{lem:q-inverse-q-factorial}. The extra factor $q^{\binom
n2}\to0$ super-exponentially now dominates the same $n!/[n]_q!$ growth
that caused divergence above: the ratio of consecutive coefficients is
\[
  q^n\frac{n+1}{[n+1]_q}\xrightarrow[n\to\infty]{}0,
\]
so this series has infinite radius and converges for every $x_0\in\R$. 
In the distinguished direction, $\widehat{\Tq}$ maps a series of radius $1$ to an entire one.

The two coordinates thus behave in genuinely opposite ways under the same
operator $\widehat{\Tq}$: the parameter $q$ on spatial directions is
convergence-destroying, while the parameter $1/q$ on the distinguished
direction is convergence-improving, thanks to the regularizing factor
$q^{\binom n2}$ absent from the spatial computation. In particular, the
spatial transmutation $\widehat{\Tqunder}$ cannot be trusted to preserve
analyticity of a function of $\underline x$ alone — a fact we exploit
directly in \cref{subsec:analytic-q-CK} below, where the analytic $q$-CK
extension is built without ever transporting $g(\underline x)$ through
$\widehat{\Tqunder}$.
\end{example}
\subsection{The analytic Appell transmutation}
\label{subsec:analytic-Appell}

We now turn to level (2): unlike $\widehat{\Tq}$, the degreewise Appell
normalization $\widehat{\Uq}$ never destroys convergence — this is the
property used informally in
\cite{BernsteinAltavillaZimmermannConjugate,AltavillaBernsteinZimmermannFock}
and recalled in \cref{rem:Uq-prior-use}. We now establish it rigorously.

For $|\alpha|=n$, let $\binom n\alpha:=n!/\alpha!$ and let
\[
  \qbinom n\alpha:=\frac{[n]_q!}{\prod_{\mu=0}^m[\alpha_\mu]_q!}
\]
be the \emph{Gaussian multinomial coefficient}. Using
$[\alpha_0]_{1/q}!=q^{-\binom{\alpha_0}2}[\alpha_0]_q!$, $\mathcal U_{q,n}$
acts diagonally, $\mathcal U_{q,n}(x^\alpha A)=u_q(\alpha)x^\alpha A$, with
\begin{equation}\label{eq:Appell-multiplier}
  u_q(\alpha)=q^{\binom{\alpha_0}2}\frac{\qbinom n\alpha}{\binom n\alpha}.
\end{equation}

\begin{lemma}\label{lem:Appell-multiplier-contraction}
$0<u_q(\alpha)\le1$ for every multi-index $\alpha$.
\end{lemma}
\begin{proof}
$\qbinom n\alpha$ is the inversion-generating polynomial for words with
$\alpha_\mu$ copies of letter $\mu$: fixing a reference word of content
$\alpha$ and summing $q^{\operatorname{inv}(w)}$ over its $\binom n\alpha$
distinct rearrangements $w$ gives exactly $\qbinom n\alpha$. Since
$0<q<1$ and every inversion number is a nonnegative integer, each summand
lies in $(0,1]$, so $0<\qbinom n\alpha/\binom n\alpha\le1$; the prefactor
$q^{\binom{\alpha_0}2}$ also lies in $(0,1]$.
\end{proof}

Extend $\Uq$ coefficientwise: $$\widehat{\Uq}F:=\sum_\alpha
u_q(\alpha)x^\alpha a_\alpha,$$ for $F=\sum_\alpha x^\alpha a_\alpha$.

\begin{theorem}[Analytic Appell transmutation]\label{thm:analytic-Appell-transmutation}
If $F(x)=\sum_\alpha x^\alpha a_\alpha$ converges absolutely, so does
$\widehat{\Uq}F$, with
\[
  \sum_\alpha\|u_q(\alpha)a_\alpha\||x_0|^{\alpha_0}\cdots|x_m|^{\alpha_m}
  \le\sum_\alpha\|a_\alpha\||x_0|^{\alpha_0}\cdots|x_m|^{\alpha_m}.
\]
In particular, normal convergence on compact subsets of the domain of
convergence of $F$ is preserved.
\end{theorem}
\begin{proof}
Immediate, termwise, from \cref{lem:Appell-multiplier-contraction}.
\end{proof}

This is the precise statement behind \cref{rem:Uq-prior-use}: $\Uq$ never
shrinks a domain of convergence. Its inverse, however, does not preserve
convergent germs in general — $u_q(\alpha)^{-1}$ is unbounded as
$\alpha_0\to\infty$, and can undo the regularizing effect of $u_q$. For
instance, $F(x_0)=\sum_nq^{\binom n2}n!x_0^n$ has infinite radius (ratio
$q^n(n+1)\to0$), while $\widehat{\Uq}^{-1}F=\sum_nn!x_0^n$ has radius of
convergence zero.

\subsection{Complex \texorpdfstring{$q$}{q}-power series}
\label{subsec:complex-q-power-series}

The abstract contraction property of \cref{thm:analytic-Appell-transmutation}
becomes fully concrete in the one-variable complex model of
\cref{subsec:complex-model}: there, $\Uq$ specializes exactly to the
construction already used, without this framework, in
\cite{BernsteinAltavillaZimmermannConjugate,AltavillaBernsteinZimmermannFock}
(\cref{rem:Uq-prior-use}), namely $Z_{q,n}=\mathcal U_{q,n}(z^n)$. We now
make precise what convergent series built on this basis look like.
Throughout, $x_0$ and $r$ are real, as in $z=x_0+\ii r$. For a sequence
$(a_n)_{n\ge0}\subset\Cl m$, define its \emph{coefficient radius} $R_a$ by
$R_a^{-1}:=\limsup_n\|a_n\|^{1/n}$. 
On the scalar complexification of $\Cl m$, our coefficient norm
satisfies $\|\lambda a\|=|\lambda|\,\|a\|$ for complex scalars $\lambda$.
 As everywhere else in the paper,
Clifford coefficients are written on the right.

\begin{theorem}[Complex $q$-power series]\label{thm:complex-series-convergence}
For $0<R_a\le\infty$, $F_q(x_0,r):=\sum_{n\ge0}Z_{q,n}(x_0,r)a_n$
converges normally on compact subsets of the strip $|r|<R_a$, with no
restriction on $x_0$, and
\[
  \Dxoinvq F_q=\sum_{n\ge1}[n]_qZ_{q,n-1}a_n,
  \qquad
  \partial_r^qF_q=\ii\sum_{n\ge1}[n]_qZ_{q,n-1}a_n.
\]
In particular, $\overline\partial_{1/q,q}F_q=0$ on the strip.
For every fixed $(x_0,r)$,
\[
  \lim_{n\to\infty}|Z_{q,n}(x_0,r)|^{1/n}=\begin{cases}|r|,&r\ne0,\\0,&r=0,\end{cases}
\]
and the series diverges for $|r|>R_a$. 
\end{theorem}
\begin{proof}
\emph{Convergence.} Let $K\subset\{|r|<R_a\}$ be compact, $\rho:=\max_K|r|$,
$M:=\max_K|x_0|$, and choose $\rho<s<t<R_a$. For $(x_0,r)\in K$,
\[
  |Z_{q,n}(x_0,r)|\le\prod_{\ell=0}^{n-1}(|r|+q^\ell|x_0|)
  \le s^n\prod_{\ell=0}^{n-1}\Bigl(1+\frac Msq^\ell\Bigr)\le C_{K,s}s^n,
\]
the infinite product converging since $q<1$; with $\|a_n\|\le C_tt^{-n}$,
the Weierstrass test gives normal convergence.

\emph{Root test.} For real $r\ne0$ and $x_0\in\R$,
\[
 \frac{|Z_{q,n}(x_0,r)|}{|r|^n}
 \longrightarrow
 \prod_{\ell\ge0}\left(1+\frac{x_0^2}{r^2}q^{2\ell}\right)^{1/2}
 \in(0,\infty).
\]
Hence $|Z_{q,n}(x_0,r)|^{1/n}\to |r|$. For $r=0$ the same root is
$q^{(n-1)/2}|x_0|\to0$. If $|r|>R_a$, the root test applied to the
norms of the terms gives divergence.

\emph{Termwise Jackson lowering.} The strip $\{|r|<R_a\}$ is invariant
under $x_0\mapsto q^{-1}x_0$ and $r\mapsto qr$. Normal convergence on
the union of a compact set with its two shifted images justifies the
finite-difference quotients away from the coordinate axes. On the axes,
the same identities follow from the normally convergent monomial
expansions and the continuous extensions of the Jackson derivatives.
Using
$\Dxoinvq Z_{q,n}=[n]_qZ_{q,n-1}$ and
$\partial_r^qZ_{q,n}=\ii[n]_qZ_{q,n-1}$ gives the two displayed
formulas and hence $\overline\partial_{1/q,q}F_q=0$.
\end{proof}

Within this class the $q$-Taylor formula
$a_n=(\Dxoinvq)^nF_q(0,0)/[n]_q!$ recovers the coefficients, so the
$q$-power expansion is unique.

\begin{corollary}[Boundary lines]\label{cor:q-power-boundary}
Suppose $0<R_a<\infty$ and $r=\pm R_a$. For every real $x_0$,
\[
 \sum_{n\ge0}Z_{q,n}(x_0,r)a_n\ \text{converges}
 \quad\Longleftrightarrow\quad
 \sum_{n\ge0}(\ii r)^na_n\ \text{converges}.
\]
The same equivalence holds for absolute convergence.
\end{corollary}
\begin{proof}
Write $Z_{q,n}=(\ii r)^n L_n$, where
$L_n=\prod_{\ell=0}^{n-1}(1+q^\ell x_0/(\ii r))$.
All factors are nonzero. Since $\sum_{\ell\ge n}|q^\ell x_0/r|=O(q^n)$,
the infinite product has a nonzero limit $L$, and its tail differs from
$1$ by $O(q^n)$ (use $\prod_\ell(1+|u_\ell|)\le
\exp(\sum_\ell|u_\ell|)$ in the tail estimate).
Thus $L_n-L=O(q^n)$. On the boundary,
$\limsup_n\|(\ii r)^na_n\|^{1/n}=1$, so that
$\sum_n(L_n-L)(\ii r)^na_n$ converges absolutely by the root test.
The two series therefore differ, after multiplication of the second
by $L$, by an absolutely convergent series.
\end{proof}

\subsection{The analytic codimension-one \texorpdfstring{$q$}{q}-CK extension}
\label{subsec:analytic-q-CK}

Unlike the $q$-power series just discussed, the codimension-one extension
$\CKq$ cannot be reached this way: by \cref{ex:pure-transmutation-geometric},
the spatial transmutation $\widehat{\Tqunder}$ can destroy spatial
analyticity, so it cannot be used to transport analyticity of $g$ to
analyticity of $\CKq[g]$. We therefore establish convergence directly
from the defining series.

Let $g$ be an $\Cl m$-valued function on the spatial box
$\mathbb D_R=\prod_{j=1}^m(-R_j,R_j)\subset\R^m$, represented there by an
absolutely convergent power series $g(\underline x)=\sum_{\beta\in\N_0^m}\underline
x^\beta a_\beta$. Our goal is simply to check that the defining series of
$\CKq[g]$ from \cref{def:transmuted-CK},
\[
  \CKq[g](x_0,\underline x):=\sum_{r\ge0}\frac{(-x_0)^r}{[r]_{1/q}!}\,\Dulq^rg(\underline x),
\]
converges for every real $x_0$ throughout the spatial box.
We use the coefficient $\ell^1$-norm fixed in the preliminaries.

The series defining $\CKq[g]$ involves arbitrarily high Jackson
derivatives $\Dulq^rg$, so before estimating the full series we isolate a
single fact about these derivatives: no matter how large $r$ is, taking
$r$ Jackson derivatives of $g$ can only make it grow \emph{geometrically}
in $r$, not faster. This is the only input the proof of
\cref{thm:analytic-q-CK} needs from the spatial data $g$.

\begin{lemma}[Geometric growth of $q$-derivatives]\label{lem:analytic-q-CK-estimate}
Fix $0<\rho_j<s_j<R_j$ and set $M_s:=\sum_\beta\|a_\beta\|s^\beta<\infty$.
Then, for every $r\ge0$,
\[
  \sup_{|x_j|\le\rho_j\ (1\le j\le m)}\|\Dulq^rg(\underline x)\|
  \le M_s\Bigl(\frac1{1-q}\sum_{j=1}^m\frac1{s_j}\Bigr)^{\!r}.
\]
\end{lemma}
\begin{proof}
Expand $\Dulq^r$ over words $(j_1,\ldots,j_r)\in\{1,\ldots,m\}^r$, with
content $\gamma\in\N_0^m$; each Jackson differentiation of a monomial
contributes a $q$-number bounded by $(1-q)^{-1}$, so
$\|\Dulq^rg(\underline x)\|\le(1-q)^{-r}\sum_{(j_1,\ldots,j_r)}\sum_{\beta\ge\gamma}\|a_\beta\|\rho^{\beta-\gamma}$.
For fixed $\gamma$, $\sum_{\beta\ge\gamma}\|a_\beta\|\rho^{\beta-\gamma}
=s^{-\gamma}\sum_{\beta\ge\gamma}\|a_\beta\|s^\beta(\rho/s)^{\beta-\gamma}\le M_ss^{-\gamma}$.
Summing over the $r!/\gamma!$ words of content $\gamma$, $|\gamma|=r$,
and using the multinomial theorem gives the claim.
\end{proof}

\begin{theorem}[Analytic codimension-one $q$-CK extension]\label{thm:analytic-q-CK}
Let $g$ be an $\Cl m$-valued function represented on
$\mathbb D_R=\prod_{j=1}^m(-R_j,R_j)$ by a power series
$g(\underline x)=\sum_{\beta\in\N_0^m}\underline x^\beta a_\beta$
centered at the origin and absolutely convergent throughout this box.
Then:
\begin{enumerate}
\item[(1)] $\CKq[g]$ converges normally on compact subsets of $\R\times\mathbb D_R$.
For each fixed $\underline x\in\mathbb D_R$ the series in $x_0$ has infinite radius;
\item[(2)] $D_q\CKq[g]=0$;
\item[(3)] $\CKq[g](0,\underline x)=g(\underline x)$;
\item[(4)] within functions admitting a normally convergent expansion
$F=\sum_rx_0^rf_r(\underline x)$ on $\R\times\mathbb D_R$ with
spatially analytic $f_r$, the conditions $D_qF=0$,
$F(0,\underline x)=g(\underline x)$ determine $F=\CKq[g]$ uniquely.
\end{enumerate}
In particular, the whole spatial box is available for every $x_0\in\R$.
\end{theorem}
\begin{proof}
\emph{(1).} Fix $0<\rho_j<s_j<R_j$ for $1\le j\le m$,
let $M_s$ be as above, and put $B_s:=\sum_j1/s_j$.
For $|x_0|\le T$ and $|x_j|\le\rho_j$ for all $j$, we have
\[
  \Bigl\|\frac{(-x_0)^r}{[r]_{1/q}!}\Dulq^rg(\underline x)\Bigr\|
  \le\frac{T^r}{[r]_{1/q}!}M_s\Bigl(\frac{B_s}{1-q}\Bigr)^r.
\]
Using
\[
 [r]_{1/q}!^{-1}
 =\frac{q^{\binom r2}(1-q)^r}{(q;q)_r}
 \le\frac{q^{\binom r2}(1-q)^r}{(q;q)_\infty},
\]
this is bounded by
$M_s(TB_s)^rq^{\binom r2}/(q;q)_\infty$, and $\sum_rq^{\binom r2}K^r$
converges for every $K>0$ (ratio $q^rK\to0$). The Weierstrass test gives
normal convergence on $\{|x_0|\le T\}\times\prod_{j=1}^m[-\rho_j,\rho_j]$ for
every $T>0$ and every $\rho_j<R_j$, proving both (1) and the final claim.

\emph{(2), (3).} Spatial shifts $x_j\mapsto qx_j$ preserve $\mathbb D_R$,
and the distinguished shift $x_0\mapsto q^{-1}x_0$ is harmless by (1), so
$D_q$ may be applied termwise away from the coordinate hyperplanes. On
those hyperplanes the same conclusion follows by applying the Jackson
derivatives to the normally convergent monomial expansions and taking
their continuous extensions. Using
$\Dxoinvq\frac{(-x_0)^r}{[r]_{1/q}!}=-\frac{(-x_0)^{r-1}}{[r-1]_{1/q}!}$,
the distinguished part cancels the spatial part after reindexing, giving
$D_q\CKq[g]=0$; setting $x_0=0$ leaves the $r=0$ term, giving (3).

\emph{(4).}
Let $F=\sum_{r\ge0}x_0^r f_r(\underline x)$ belong to the stated
class. First fix $\underline x\in\mathbb D_R$ with all spatial
coordinates nonzero. Normal convergence, also at the spatially
shifted points and after the dilation $x_0\mapsto q^{-1}x_0$,
allows the Jackson difference quotients to be computed termwise.
Comparing coefficients in the resulting power series in $x_0$
gives
\[
 [r+1]_{1/q}f_{r+1}(\underline x)
 =-\Dulq f_r(\underline x),
 \qquad r\ge0.
\]
Since each $f_r$ is spatially analytic, its Jackson derivatives
extend continuously across the spatial coordinate hyperplanes.
The same recurrence therefore holds throughout $\mathbb D_R$.
The initial condition gives $f_0=g$, and
$[r+1]_{1/q}\ne0$ yields
\[
 f_r=\frac{(-1)^r}{[r]_{1/q}!}\Dulq^r g
 \qquad(r\ge0).
\]
Thus the coefficients agree with those of $\CKq[g]$, and the
assumed expansions give $F=\CKq[g]$ on the whole cylinder.
This proves uniqueness within the stated class.
\end{proof}

\begin{example}[Infinite radius in the distinguished variable]
\label{ex:q-CK-regularization}
Let $m=1$ and $g(x_1)=(1-x_1)^{-1}$ on $(-1,1)$.
The classical CK series is
\[
 \CK[g](x_0,x_1)
 =\sum_{r\ge0}\frac{(-x_0e_1)^r}{(1-x_1)^{r+1}},
\]
since $\underline D^{\,r}g=e_1^r r!/(1-x_1)^{r+1}$.
For each fixed $x_1\in(-1,1)$, this series has radius
$|1-x_1|$ in $x_0$. In contrast, \cref{thm:analytic-q-CK} shows that
\[
 \CKq[g](x_0,x_1)
 =\sum_{r\ge0}\frac{(-x_0)^r}{[r]_{1/q}!}
 e_1^r(\partial_{x_1}^q)^r g(x_1)
\]
converges for every real $x_0$, normally on compact subsets of
$\R\times(-1,1)$. 
\end{example}

This should be compared with the earlier Jackson--Clifford CK theorem of
Zimmermann, Bernstein, and Schneider \cite{ZimmermannBernsteinSchneider},
where the initial data are $q$-analytic, expressed in $q$-shifted powers,
with the extension obtained on a local $x_0$-normal neighborhood. Here
the spatial data are ordinary power series on $\mathbb D_R$, and the
factorial $[r]_{1/q}!$ gives convergence throughout $\R\times\mathbb D_R$. General linear
$q$-difference--differential Cauchy problems raise related questions of
convergence and $q$-Gevrey behavior in other, non-Clifford settings; see
\cite{IchinobeMichalik,CaceresLastraMichalikSuwinska}.

\subsection{Analytic \texorpdfstring{$q$}{q}-Clifford--Appell and \texorpdfstring{$q$}{q}-GCK series}
\label{subsec:analytic-q-Appell-GCK}

The multiplier in \cref{eq:Appell-multiplier} contains the factor
$q^{\binom{\alpha_0}2}$. Keeping this factor in the coefficient
estimate allows us to sum over the distinguished and spatial indices
separately. With the coefficient norm fixed in the preliminaries, we use the real cylinder

\[
 \mathcal C(R):=\R\times(-R,R)^m,\qquad 0<R\le\infty,
 \qquad \mathcal C(\infty):=\R^{m+1}.
\]

\begin{lemma}[Coefficient estimate for the transported powers]
\label{lem:transmuted-power-majorants}
Let $H_n=X^n$ or $H_n=P_n^{(m)}$, and let $[x^\alpha]$ denote
coefficient extraction. For $|\alpha|=n$,
\[
 \bigl\|[x^\alpha]\mathcal U_{q,n}H_n\bigr\|_1
 \le q^{\binom{\alpha_0}2}\qbinom n\alpha
 \le (q;q)_\infty^{-(m+1)}q^{\binom{\alpha_0}2}.
\]
\end{lemma}
\begin{proof}
In the word expansion of $X^n$, exactly $\binom n\alpha$ words have
content $\alpha$, each with Clifford coefficient of norm one. The same
count holds for $X^{n-s}\overline X^s$, since conjugation changes only
the signs of the spatial letters. For the Clifford--Appell polynomial
use the classical expansion
\[
 P_n^{(m)}=\sum_{s=0}^n w_{n,s}^{(m)}X^{n-s}\overline X^s,\qquad
 w_{n,s}^{(m)}=\binom ns
 \frac{(\frac{m+1}{2})_{n-s}(\frac{m-1}{2})_s}{(m)_n}
\]
of \cite{FalcaoMalonekTriangles,DeMartinoDikiGuzmanAppell}.
The weights are nonnegative and sum to one by Chu--Vandermonde.
Thus $\|[x^\alpha]H_n\|_1\le\binom n\alpha$ in both cases.
Multiplication by $u_q(\alpha)$ gives the first inequality.
For the second, use
\[
 \qbinom n\alpha=\frac{(q;q)_n}{\prod_{\mu=0}^m(q;q)_{\alpha_\mu}},
 \qquad 0<(q;q)_\infty\le(q;q)_k\le1\quad(k\ge0).
\]
\end{proof}

\begin{definition}\label{def:analytic-q-GCK}
For $g_q(x_0)=\sum_{n\ge0}\xi_{q,n}(x_0)a_n$ with coefficient radius
$R_a>0$, the \emph{analytic generalized $q$-CK extension} is
\[
  \boxed{\ \GCKq^{\mathrm{an}}[g_q]:=\sum_{n\ge0}P_{q,n}^{(m)}a_n.\ }
\]
Once normal convergence is established below, we write $\GCKq$ both for
the polynomial map of \cref{def:GCKq} and for this analytic extension.
\end{definition}

\begin{theorem}[Analytic $q$-GCK extension]\label{thm:analytic-q-GCK}
Let $(a_n)_{n\ge0}\subset\Cl m$ have coefficient radius $R_a\in(0,\infty]$.
The series $\sum_nC_{q,n}^{\mathrm{tr}}(x)a_n$ and
$G_q(x):=\sum_nP_{q,n}^{(m)}(x)a_n$ converge normally on compact subsets
of $\mathcal C(R_a)$. The function $G_q$ is $q$-monogenic throughout
the cylinder. Its restriction to the real axis is the $q$-Appell series of infinite radius

$g_q(x_0):=\sum_n\xi_{q,n}(x_0)a_n$, and $G_q=\GCKq^{\mathrm{an}}[g_q]$.
Moreover,
\[
  a_n=\frac{(\Dxoinvq)^ng_q(0)}{[n]_q!}=\frac{(\tfrac12\Dbarq)^nG_q(0)}{[n]_q!}.
\]
\end{theorem}
\begin{proof}
Let $K\Subset\mathcal C(R_a)$. Choose $T,\rho,t$ with
$|x_0|\le T$, $\max_j|x_j|\le\rho<t<R_a$ on $K$, and let
$\|a_n\|_1\le M_t t^{-n}$. For either choice of $H_n$ in
\cref{lem:transmuted-power-majorants}, sum first over $\alpha_0=k$ and
the spatial multi-index $\beta$. The sum of the norms of all monomial
terms on $K$ is bounded by
\[
 \frac{M_t}{(q;q)_\infty^{m+1}}
 \left(\sum_{k\ge0}q^{\binom k2}(T/t)^k\right)
 \left(\sum_{\ell\ge0}(\rho/t)^\ell\right)^m.
\]
The first series converges for every $T$ by the ratio test. The second
is geometric. This proves normal convergence of both polynomial series
and their monomial expansions on the cylinder.

Every Jackson shift maps the real cylinder into itself. To justify
termwise differentiation also on the coordinate hyperplanes, recall that
a power series converging absolutely on real boxes can be differentiated
termwise on smaller boxes. Indeed, enlarging each side of a compact box
slightly within the cylinder absorbs the polynomial factors in the
exponents introduced by any fixed number of ordinary derivatives.
For a coordinate $u$ and $p\in\{q,q^{-1}\}$ the real identity
\[
  \partial_u^p f(u)=\int_0^1 f'\bigl((1+s(p-1))u\bigr)\,ds
\]
holds also at $u=0$. For the distinguished coordinate the enlarged
box may be taken arbitrarily long, while all spatial shifts are
contractive. Applying this identity on the compact boxes swept out by
the intervening segments therefore justifies termwise Jackson
differentiation, including every fixed finite iterate.
Consequently $\Dq G_q=\sum_n(\Dq P_{q,n}^{(m)})a_n=0$ by
\cref{thm:q-Clifford-Appell}.

The real-axis restriction follows from
$P_{q,n}^{(m)}(x_0,0)=\xi_{q,n}(x_0)$. Since $R_a>0$, for every
$0<t<R_a$ there is $C_t>0$ such that $\|a_n\|\le C_tt^{-n}$; hence, for
fixed $x_0$,
\[
  \|\xi_{q,n}(x_0)a_n\|^{1/n}
  \le C_t^{1/n}t^{-1}q^{(n-1)/2}|x_0|\longrightarrow0.
\]
Thus the power series defining $g_q$ has infinite radius.

On the distinguished axis the first coefficient formula follows by
iterating the lowering law for $\xi_{q,k}$ and evaluating at zero.
For the second, apply the termwise differentiation argument above to
the fixed iterate $(\tfrac12\Dbarq)^n$. Using the polynomial law
$(\tfrac12\Dbarq)^nP_{q,k}^{(m)}=\frac{[k]_q!}{[k-n]_q!}P_{q,k-n}^{(m)}$
($k\ge n$) and evaluating at the origin leaves only $k=n$, giving
$(\tfrac12\Dbarq)^nG_q(0)=[n]_q!a_n$.
\end{proof}

\begin{remark}
$R_a$ is the coefficient radius in the $q$-Appell basis $\{\xi_{q,n}\}$,
not the ordinary radius of convergence of $g_q$, which is always $\infty$
because of the regularizing factor $q^{\binom n2}$.
\end{remark}

\begin{remark}[Sharpness on the spatial coordinate axes]\label{rem:cylinder-axis}
Suppose $0<R_a<\infty$. At $x_0=0$ and $\underline x=s e_j$,
all terms in $X^n$ except $x_j^ne_j^n$ vanish, and $\mathcal U_{q,n}$
fixes this monomial. Thus $C_{q,n}^{\mathrm{tr}}(0,se_j)=s^ne_j^n$.
Left multiplication by $e_j^n$ permutes the Clifford coefficients up
to signs, so
\[
 \limsup_{n\to\infty}
 \|C_{q,n}^{\mathrm{tr}}(0,se_j)a_n\|_1^{1/n}=|s|/R_a.
\]
For $|s|>R_a$ the terms fail to tend to zero. This proves sharpness of
the spatial radius along each coordinate axis for the transported slice
series.
\end{remark}

\subsection{The analytic \texorpdfstring{$q$}{q}-Fueter--GCK reduction}
\label{subsec:analytic-q-Fueter-GCK}
We now extend the factorization of \cref{thm:q-Fueter-GCK-factorization} from polynomials to convergent series.

Let $m\ge3$ be odd, and let $(a_n)_{n\ge0}\subset\Cl m$ have coefficient
radius $R_a>0$. Form the two series obtained from $(a_n)$ on either side
of the classical square: the slice-power series
$S_q(x):=\sum_{n\ge0}C_{q,n}^{\mathrm{tr}}(x)a_n$, already shown
convergent in \cref{thm:analytic-q-GCK}, and its real-axis restriction
$g_q(x_0):=\sum_{n\ge0}\xi_{q,n}(x_0)a_n$. Recall
$\Fq=\Lq^{(m-1)/2}$ and $\mathcal D_{q,m}=\gamma_m(\Dxoinvq)^{m-1}$
from \cref{subsec:unified-diagram}.

\begin{theorem}[Analytic $q$-Fueter--GCK theorem]\label{thm:analytic-q-Fueter-GCK}
Throughout $\mathcal C(R_a)$ one has
\[
 \Fq S_q(x)=\gamma_m\sum_{d\ge0}
 \frac{[d+m-1]_q!}{[d]_q!}\,P_{q,d}^{(m)}(x)a_{d+m-1}
 =\GCKq^{\mathrm{an}}\bigl[\mathcal D_{q,m}g_q\bigr](x).
\]
The middle series converges normally on compact subsets of the cylinder.
\end{theorem}
\begin{proof}
A finite index shift preserves the coefficient radius. Since
\[
 1\le\frac{[d+m-1]_q!}{[d]_q!}
 =\prod_{j=1}^{m-1}[d+j]_q\le(1-q)^{-(m-1)},
\]
the middle series has coefficient radius $R_a$ and converges normally
by \cref{thm:analytic-q-GCK}. The cylinder is stable under all the
coordinate shifts occurring in $\Lq^{(m-1)/2}$. The termwise Jackson
differentiation argument in the proof of \cref{thm:analytic-q-GCK} thus
applies to this finite iterate as well. Applying
\cref{thm:transmuted-q-Fueter} term by term gives the first equality.
Finally, iterating $\Dxoinvq\xi_{q,n}=[n]_q\xi_{q,n-1}$ on the
distinguished axis gives precisely the coefficients in the middle
series. The definition of $\GCKq^{\mathrm{an}}$ gives the second equality.
\end{proof}

\begin{remark}[Complexification of the real-coordinate results]
\label{rem:analytic-complexification}
The coordinatewise estimates in
\cref{thm:analytic-q-CK,thm:analytic-q-GCK,thm:analytic-q-Fueter-GCK}
depend only on the absolute values of the coordinates. They give the
following complex extensions, with values in
$\Cl m\otimes_{\R}\C$. Write $z=(z_0,z_1,\ldots,z_m)$ and put
\[
 \mathbb D_R^{\C}:=\{\underline z\in\C^m:|z_j|<R_j,\ 1\le j\le m\},
 \qquad
 \mathcal C_{\C}(r):=\{z\in\C^{m+1}:\max_{1\le j\le m}|z_j|<r\}.
\]
For the codimension-one CK extension, the power series of the initial
datum defines its holomorphic extension to $\mathbb D_R^{\C}$. The CK
series then converges normally on $\C\times\mathbb D_R^{\C}$.
For the transported slice and Clifford--Appell families the coefficient
majorant in the proof of \cref{thm:analytic-q-GCK} applies on
$\mathcal C_{\C}(R_a)$. In both cases the sums are jointly holomorphic
and, with the spatial coordinates fixed, entire in $z_0$. All the
Jackson shifts preserve their respective domains. Applying the
complex-linear extensions of the operators termwise gives the same
CK identities and Fueter--GCK factorization there. The strip and
boundary assertions of
\cref{thm:complex-series-convergence,cor:q-power-boundary} concern the
original planar model $z=x_0+\ii r$ with $x_0,r\in\R$.
\end{remark}

\subsection{Examples and the three normalizations, revisited}
\label{subsec:power-series-examples}

We illustrate the coefficient radius and the boundary criterion of
\cref{thm:complex-series-convergence,cor:q-power-boundary} in the
complex model $m=1$.

\begin{example}\label{ex:q-exponential-series}
The most natural thing to try is transporting the classical exponential
$e^z=\sum_nz^n/n!$ through the Appell normalization $\widehat{\Uq}$,
which simply replaces each $z^n$ by $Z_{q,n}$:
\[
  \widehat{\Uq}(e^z)=\sum_{n\ge0}\frac{Z_{q,n}}{n!}.
\]
Since the coefficients $a_n=1/n!$ have coefficient radius $R_a=\infty$,
\cref{thm:complex-series-convergence} guarantees normal convergence on
the whole real $(x_0,r)$-plane, with no restriction whatsoever — exactly
mirroring the fact that $e^z$ itself is entire.

This should not be confused with a second, equally natural candidate for
a ``$q$-exponential'' in this setting: the \emph{$q$-Appell
eigenfunction}
\[
  E_q^{\mathrm{App}}:=\sum_{n\ge0}\frac{Z_{q,n}}{[n]_q!},
\]
built from $q$-factorials instead of ordinary ones, and satisfying the
eigenvalue equation $\Dxoinvq E_q^{\mathrm{App}}=E_q^{\mathrm{App}}$ (the
direct analogue of $\partial_ze^z=e^z$). Its coefficients $a_n=1/[n]_q!$
have coefficient radius $R_a=1/(1-q)$, because
\[
  ([n]_q!)^{1/n}
  =\frac{(q;q)_n^{1/n}}{1-q}\longrightarrow\frac1{1-q}
\]
as $(q;q)_n\to(q;q)_\infty>0$. On either boundary line
$|r|=1/(1-q)$ the norms $|(\ii r)^n|/[n]_q!=1/(q;q)_n$
tend to a positive limit. By \cref{cor:q-power-boundary} the
$q$-Appell eigenfunction series diverges at every point of both lines.
\end{example}

\begin{example}[Two series with the same coefficient radius]\label{ex:q-geometric-series}
Fix $0<R<\infty$ and take $a_n=R^{-n}$. The resulting $q$-power
series converges on $|r|<R$. At $r=\pm R$ the terms of
$\sum_n(\ii r)^na_n$ have modulus one, so \cref{cor:q-power-boundary}
gives divergence on both boundary lines. Now replace $a_n$ by
$R^{-n}/(n+1)^2$. The coefficient radius is still $R$, but this time
the ordinary boundary series converges absolutely since its terms
have modulus $(n+1)^{-2}$. The $q$-power series therefore converges
absolutely on both boundary lines, for every real $x_0$.
\end{example}

We close by revisiting, in light of everything proved in this section,
the three normalizations first distinguished in
\cref{rem:three-normalizations}.

\begin{remark}[Three normalizations, once more]
The \emph{pure} transmutation $\Tq$ gives exact formal conjugation with
no convergence hypothesis at all, but it has no general analytic
preservation property: in the spatial directions it can introduce
factorial coefficient growth and destroy convergence outright, as
\cref{ex:pure-transmutation-geometric} showed. The \emph{Appell}
normalization $\Uq$ is exactly the opposite: a coefficientwise
contraction that never destroys convergence, and is the normalization
underlying every analytic construction of
\cref{subsec:analytic-Appell,subsec:complex-q-power-series,subsec:analytic-q-Appell-GCK,subsec:analytic-q-Fueter-GCK}
— including both examples above. The analytic codimension-one $q$-CK
extension of \cref{subsec:analytic-q-CK} is the one exception to this
picture: it is proved directly from its Jackson series, without
appealing to $\Tq$ or $\Uq$ at all, precisely because $\widehat{\Tqunder}$
cannot be relied on to preserve spatial analyticity. The
\emph{Hilbert/Fock} normalization $\Wq$, finally, is mentioned only in
passing throughout this paper, as a Hilbert-space normalization whose
$q$-Fock development is deferred to future work.
\end{remark}

\section{Conclusions}
\label{sec:conclusions}

We have shown that the whole classical apparatus of Clifford 
analysis (the Cauchy--Kovalevskaya extension, the Fueter symmetrization
of homogeneous monogenics, the Fueter--Sce map, the Clifford--Appell
polynomials, and the generalized CK extension) admits a single
anisotropic $(1/q,q)$-deformation, obtained not by deforming each
construction separately but by combining the exact conjugation supplied
by the transmutation $\Tq$ with its degreewise Appell normalization
$\Uq$. The former intertwines classical and Jackson operators exactly;
the latter converts the ordinary Appell coefficient $n$ into $[n]_q$.
Together they transport the homogeneous classical identities in
\cref{sec:transmuted-CK,sec:q-Fueter-Appell}: ordinary factorials become
$q$-factorials, while dimension-dependent constants such as $\gamma_m$
survive unchanged.

The transported axial module $\AM^{\mathrm{tr}}_{q,\mathrm{pol}}$ and the
$q$-Clifford--Appell family $P^{(m)}_{q,n}$ are defined by transport, not by
intrinsic conditions. Classically, the Clifford--Appell polynomials are
characterized among all homogeneous monogenic families by axial symmetry
together with the Appell law and the real-axis normalization. On the
transported side the Appell law and the real-axis normalization survive,
but they do not determine the family (Remark~\ref{rem:q-Appell-nonuniqueness}), 
and ordinary rotational symmetry is lost (Remark~\ref{rem:transported-axiality}).
It is therefore natural to ask whether $\AM^{\mathrm{tr}}_{q,\mathrm{pol}}$
admits an intrinsic description inside $\mathcal M_q$, for instance through
invariance under a suitable $q$-analogue of the rotation group action or of
the associated angular (Gamma) operator, or through a characterization in
terms of the transported product~$\diamond_q$. Such a description would
single out $P^{(m)}_{q,n}$ among all $q$-monogenic Appell families without
reference to the classical theory.

The technical backbone of the paper is the distinction, made precise in
\cref{sec:power-series}, between two very different roles played by
these maps. The pure transmutation $\Tq$ is an exact algebraic
conjugation with no analytic content at all: it can just as easily
destroy convergence (\cref{ex:pure-transmutation-geometric}) as improve
it, depending on which coordinate it acts on. For the Appell
normalization, retaining the full multiplier $u_q(\alpha)$ gives
more than preservation of absolute convergence: the transported slice
and Clifford--Appell series converge throughout $\mathcal C(R_a)$,
and the analytic Fueter--GCK factorization holds on that same cylinder.
The codimension-one extension $\CKq$ is obtained directly from its
Jackson series, since $\widehat{\Tqunder}$ can destroy spatial
analyticity.

Structurally, the paper identifies two complementary levels of the
$q$-monogenic theory. The codimension-one extension $\CKq$ parametrizes
the whole module $\Mcal_q$ of $q$-monogenic
polynomials by hyperplane data at $x_0=0$
(\cref{sec:transmuted-CK}). The codimension-$m$ extension $\GCKq$
parametrizes instead the transported rank-one-per-degree submodule
$\AM_{q,\mathrm{pol}}^{\mathrm{tr}}\subseteq\Mcal_q$ (strictly for
$m>1$) — equivalently,
the $q$-Clifford--Appell family $P_{q,n}^{(m)}$ — by data on the real axis
(\cref{sec:q-Fueter-Appell}). The two constructions meet exactly on
$P_{q,n}^{(m)}$ (\cref{thm:q-Appell-Cartesian-formula}), and the
Fueter--GCK--Appell reduction principle
(\cref{thm:q-Fueter-GCK-factorization}) shows that the passage between
them is governed, on the real-axis level, entirely by the one-variable
operator $\mathcal D_{q,m}$. \cref{tab:global-dictionary} collects every
classical object used in the paper alongside its anisotropic
$q$-analogue and the section where it is introduced.

The Fueter--Sce results above concern odd spatial dimensions
$m\ge3$, for which the required Laplacian power is an integer.
The polynomial intertwining identities do not by themselves provide
an analytic realization of a fractional power of $\Lq$ with the
properties required for an even-dimensional analogue of Qian's theorem.
Such an extension would require a choice of function spaces and an
appropriate fractional operator, together with new analytic arguments.

The framework developed here is deliberately restricted to the Cartesian
$(1/q,q)$ deformation and to $0<q<1$; extending the transmutation
approach to the $q$-Fock structures of
\cite{AltavillaBernsteinZimmermannFock}, to discrete or umbral Clifford
frameworks in the spirit of Faustino and Faustino--Ren
\cite{Faustino,FaustinoRen}, or to other ranges of the deformation
parameter, are natural directions left for future work.

\begin{center}
\begin{tabular}{@{}p{5.8cm}p{5.8cm}c@{}}
\toprule
Classical object & Anisotropic $q$-analogue & \S \\
\midrule
\multicolumn{3}{@{}l}{\textit{Transmutation and bialgebra structure}} \\
\midrule
ordinary derivative $\partial_x$ & $\Tq$-conjugated Jackson derivative $A_\mu=\partial_{x_\mu}^{p_\mu}$ & \S\ref{subsec:transmutation-onevar}, \S\ref{subsec:transmutation-anisotropic} \\[0.3em]
ordinary product & transported product $\diamondq$ & \S\ref{subsec:transmutation-product}, \S\ref{subsec:transmutation-clifford-product} \\[0.3em]
ordinary coproduct $\Delta$ & transported coproduct $\Delta_q^{\mathrm{tr}}$ & \S\ref{subsec:transmutation-coproduct}, \S\ref{subsec:transmutation-clifford-product} \\[0.3em]
multiplication $M_{x_\mu}$ & creation operator $X_{\mu,q}$ & \S\ref{subsec:transmutation-operators} \\[0.3em]
Appell law, coefficient $n$ & Appell law, coefficient $[n]_q$ (via $\Uq$) & \S\ref{subsec:transmutation-normalizations} \\
\midrule
\multicolumn{3}{@{}l}{\textit{Cauchy--Kovalevskaya and homogeneous monogenics}} \\
\midrule
CK extension $\CK$ & $q$-CK extension $\CKq$ & \S\ref{subsec:qCK-definition} \\[0.3em]
Fueter polynomial $V_\alpha$ & $q$-CK basis element $V_{\alpha,q}$ & \S\ref{subsec:qCK-definition}--\ref{subsec:qCK-symmetrization} \\[0.3em]
symmetrization $\operatorname{Sym}(\zeta^\alpha)$ & $\diamondq$-symmetrization $\operatorname{Sym}_{\diamondq}(\zeta^\alpha)$ & \S\ref{subsec:qCK-symmetrization} \\
\midrule
\multicolumn{3}{@{}l}{\textit{Fueter--Sce and Clifford--Appell theory}} \\
\midrule
cylindrization $\Cyl$, power $X^n$ & $\Cylq$, transported power $C_{q,n}^{\mathrm{tr}}$ & \S\ref{subsec:q-slice-Appell-family} \\[0.3em]
Clifford--Appell $P_n^{(m)}$ & $q$-Clifford--Appell $P_{q,n}^{(m)}$ & \S\ref{subsec:q-slice-Appell-family} \\[0.3em]
Fueter--Sce operator $\Delta_{m+1}^{(m-1)/2}$ & $\Fq=\Lq^{(m-1)/2}$ & \S\ref{subsec:q-Fueter} \\[0.3em]
generalized CK $\GCK$ & generalized $q$-CK $\GCKq$ & \S\ref{subsec:q-GCK} \\[0.3em]
one-variable reduction $\gamma_m\partial_{x_0}^{m-1}$ & $\mathcal D_{q,m}=\gamma_m(\Dxoinvq)^{m-1}$ & \S\ref{subsec:unified-diagram} \\
\midrule
\multicolumn{3}{@{}l}{\textit{Power series and analytic extensions}} \\
\midrule
$\Tq$ (formal, exact) & $\widehat{\Tq}$, coefficientwise on $\Cl m[[x]]$ & \S\ref{subsec:formal-transmutation} \\[0.3em]
$\Uq$ (analytic contraction) & $\widehat{\Uq}$, preserves convergence & \S\ref{subsec:analytic-Appell} \\[0.3em]
Coefficient radius $R_a$ & Real Jackson-invariant cylinder $\mathcal C(R_a)$ & \S\ref{subsec:analytic-q-Appell-GCK} \\
\bottomrule
\end{tabular}
\captionof{table}{Every classical object used in this paper, alongside its
anisotropic $(1/q,q)$-analogue and the (sub)section introducing it.}
\label{tab:global-dictionary}
\end{center}

\section*{Funding}
A.~Altavilla is a member of GNSAGA of INdAM (Istituto Nazionale di
Alta Matematica ``F.~Severi'') and was partially supported by the
INdAM research project ``Teoria delle funzioni ipercomplesse e
applicazioni''.

\section*{Declaration of AI use}
During the preparation of this work the authors used two AI tools.

ChatGPT (OpenAI) was used to revise the exposition and the \LaTeX{}
source, to assist with bibliographic searches and reference formatting,
and to provide critical feedback on successive versions of the
manuscript. Its mathematical assistance included identifying potential
gaps, proposing corrections and revised proof passages, and clarifying
hypotheses and domains of validity. Particular attention was given to
the uniqueness of the $q$-Cauchy--Kovalevskaya extension and the role of
$q$-periodic functions; to the distinction between polynomial,
formal-power-series and convergent-power-series statements; and to the
convergence arguments and domain claims for the analytic extensions of
the transmutation maps.

Claude (Anthropic) was used for an internal review of an earlier version
of the manuscript. In this review, central identities and explicit
examples of the polynomial theory were verified by computer algebra in
exact rational arithmetic at sample values of~$q$. These include the
transported Fueter--Sce formula for $m=3,5,7$, the $q$-Cauchy--Kovalevskaya
polynomial $V_{(2,3),q}$, the $\diamond_q$-symmetrization identity and
the explicit low-degree $q$-Clifford--Appell polynomials. The review also
checked notation and cross-references. It suggested the example showing
that real-axis data and the $q$-Appell law do not determine the
$q$-Clifford--Appell family, and the comparison of the $q$-CK extension
with the classical CK extension for $g(x_1)=(1-x_1)^{-1}$. It also
proposed relating the transported coproduct to the braided line; this
comparison was subsequently discussed and revised with ChatGPT.

All suggestions were verified and adapted by the authors. The authors
have checked all mathematical content, including every statement, proof
and example, and take full responsibility for the manuscript.

\end{document}